\documentclass[11pt, reqno]{amsart}

\usepackage[a4paper,
            top=30mm,bottom=30mm,
            left=28mm,right=28mm]{geometry}

\usepackage{amsmath, amsthm, amsfonts, amssymb, amscd, mathtools, bm}
\usepackage{mathrsfs}
\usepackage{xcolor}
\usepackage[unicode=true]{hyperref}
\usepackage[shortlabels]{enumitem}
\usepackage[T1]{fontenc}
\usepackage{empheq}
\usepackage{placeins}

\usepackage{tikz}
\usepackage{graphicx}
\usepackage{subcaption, wrapfig}

\theoremstyle{plain}
\newtheorem{theorem}{Theorem}[section]
\newtheorem{lemma}[theorem]{Lemma}
\newtheorem{corollary}[theorem]{Corollary}
\newtheorem{proposition}[theorem]{Proposition}

\theoremstyle{definition}

\theoremstyle{remark}
\newtheorem{remark}[theorem]{Remark}

\numberwithin{equation}{section}
\allowdisplaybreaks

\newcommand{\rd}{\mathrm{d}}
\newcommand{\R}{\mathbb{R}}
\newcommand{\Z}{\mathbb{Z}}
\newcommand{\N}{\mathbb{N}}
\newcommand{\av}[2]{\langle #1\rangle_{#2}}
\DeclareMathOperator{\dist}{dist}
\DeclareMathOperator{\sgn}{sgn}
\DeclareMathOperator{\supp}{supp}

\begin{document}

\title[]{The bilinear Hilbert transform \\ in the full range of exponents}

%%%%%AUTHORS%%%%%%%%%%%%%%%%%%%%%%%%%%%%%%%%%%%%%%%%%%%%%%%%
\author[]{Nuno J. Alves}
\author[]{Loukas Grafakos}

\address[Nuno J. Alves]{
      King Abdullah University of Science and Technology, CEMSE Division, Thuwal, Saudi Arabia, 23955-6900.}
\email{nuno.januarioalves@kaust.edu.sa}

\address[Loukas Grafakos]{
      University of Missouri, Department of Mathematics, Columbia MO 65211, USA.}
\email{grafakosl@umsystem.edu}

%%%%%%%%%%%%%%%%%%%%%%%%%%%%%%%%%%%%%%%%%%%%%%%%%%%%%%%%%%%

\begin{abstract}
We prove that the bilinear Hilbert transform maps $L^{p_1}(\mathbb R)\times L^{p_2}(\mathbb R)$ to $L^p(\mathbb R)$ whenever $1<p_1,p_2\le\infty$, $1/2<p<\infty$, and $1/p=1/p_1+1/p_2$. Our approach is based on estimates for functions dominated in absolute value by characteristic functions of sets of finite measure. In the set supporting the first input function, we select pairs of subsets with large normalized convolution energy and remove a portion of one of the two subsets. For functions supported on the remaining sets, estimates for the moments of their autocorrelations yield improved bounds for their Fourier coefficients. By restricting the lengths of the intervals on which we test the Fourier coefficients and combining the resulting estimates with wave packet analysis, we obtain a bound for the contribution of the remaining sets. We repeat the selection on the removed sets with increasing thresholds. The resulting estimates are summable. The desired strong-type bounds are then obtained by multilinear Marcinkiewicz interpolation.
\end{abstract}


\maketitle
\thispagestyle{empty}

\begingroup
\section{Introduction}
For Schwartz functions $f$ and $g$ on $\R$, we define the bilinear Hilbert transform (BHT)~by
\begin{equation} \label{definition}
H(f,g)(x) = \frac{1}{\pi}\, \mathrm{p.v.}\int_{\R} f(x-y)\, g(x+y)\, \frac{\rd y}{y}, \qquad x\in\R .
\end{equation}
The purpose of this work is to prove that $H$ satisfies the estimate
\begin{equation} \label{normbound}
\big\| H(f,g)\big\|_{L^p(\R)} \leq C_{p_1,p_2}\, \|f\|_{L^{p_1}(\R)}\, \|g\|_{L^{p_2}(\R)}, \qquad \frac{1}{p} = \frac{1}{p_1}+\frac{1}{p_2},
\end{equation}
in the full range $1<p_1,p_2\leq\infty$ and $1/2<p<\infty$, with the convention $1/\infty=0$.
\par

The family of bilinear Hilbert transforms arose in A.~P.~Calderón's study of commutators of singular integral operators \cite{calderon1965commutators} and of the Cauchy integral on Lipschitz curves \cite{calderon1977cauchy}. The representation of the first commutator as an average of bilinear singular integrals led to the question of their boundedness from $L^2\times L^\infty$ to $L^2$, or, by duality, of the corresponding adjoint transforms from $L^2\times L^2$ to $L^1$. The Cauchy integral was subsequently shown to be bounded by Calderón \cite{calderon1977cauchy} for small Lipschitz constants and by Coifman, McIntosh and Meyer \cite{coifman1982integrale} in general. The bilinear boundedness question remained open until the work of Lacey and Thiele.
 
\par
The difficulty is that the multiplier of $H$, namely $-i\sgn(\xi_1-\xi_2)$ in the frequency variables $(\xi_1,\xi_2)$ of $f$ and $g$, is singular along a line in the frequency plane.   The Coifman--Meyer theory \cite{coifman1978dela}, which treats multipliers singular only at the origin, therefore does not apply. 

  The multiplier $-i\sgn(\xi_1-\xi_2)$ is invariant under simultaneous frequency translation. 
A related modulation symmetry occurs in the Carleson operator, which controls the pointwise convergence of Fourier series \cite{carleson1966convergence, fefferman1973pointwise}. Building on the ideas of Carleson and Fefferman, Lacey and Thiele \cite{lacey1997p, lacey1999calderon} proved in 1997 and 1999 that \eqref{normbound} holds whenever $1<p_1,p_2\leq\infty$ and $2/3<p<\infty$. See also the announcement of the first of these results \cite{lacey1997announce} and the proof of Carleson's theorem by the same method \cite{lacey2000proof}. This settled Calderón's conjecture for each fixed nondegenerate pair of slopes and initiated a large body of work in time-frequency analysis. For the uniform bound needed to estimate the commutator by averaging, see \cite{grafakos2004uniform}.

We mention the extension to general bilinear multipliers with singularities along nondegenerate lines by Gilbert and Nahmod \cite{gilbert2001bilinear} and by Muscalu, Tao and Thiele \cite{muscalu2002multi}. For uniform estimates for the family of bilinear Hilbert transforms, see Thiele \cite{thiele2002uniform}, Grafakos and Li \cite{grafakos2004uniform}, Li \cite{li2006uniform}, and Uraltsev and Warchalski \cite{uraltsev2022full}. We also mention the bilinear maximal function \cite{lacey2000bilinear}, the distributional estimates on characteristic functions of Bilyk and Grafakos \cite{bilykgrafakos2006distributional}, the two-dimensional bilinear Hilbert transform of Demeter and Thiele \cite{demeter2010two}, bilinear Hilbert transforms along curves \cite{li2013bilinear, lie2015boundedness}, and the outer measure formalism of Do and Thiele \cite{do2015lp}. Expositions of the theory can be found in the monographs \cite{muscalu2013classical,thiele2006wave}. For an introduction to time-frequency analysis, see \cite[Chapter~6]{grafakos2014modern}.
\par
 
Further developments include vector-valued and bi-parameter estimates by Silva \cite{silva2012vector} and Benea and Muscalu \cite{benea2016multiple}, and sparse domination with applications to weighted and vector-valued estimates by Culiuc, Di Plinio and Ou \cite{culiuc2016domination}. At the critical exponent $p=2/3$, Demeter and Di Plinio \cite{demeter2012endpoint} obtained endpoint estimates for the quartile operator, the Walsh model of the BHT, while Di Plinio and Thiele \cite{diplinio2016endpoint} established endpoint estimates with logarithmic refinements for the Fourier model. On the open critical line $1<p_1,p_2<2$, $1/p_1+1/p_2=3/2$, Di Plinio \cite{diplinio2026critical} reports weak $L^{2/3}$ estimates for the class of modulation invariant bilinear multipliers considered in \cite{muscalu2002multi}, and Hu \cite{hu2026weak} reports such estimates for the BHT. We also mention recent preprints of Zeng and Fan \cite{zeng2026variational} on variational estimates of order $q>2$ for finite input exponents in the classical range $p>2/3$ and of Fragkos, Krause, Lacey, Miheisi and Sun \cite{fragkos2026primes} on the discrete bilinear Hilbert transform along the primes. The latter operator has kernel $\Lambda(|n|)/n$, where $\Lambda$ is the von Mangoldt function, and thus also involves prime powers.

The strong-type estimate \eqref{normbound} in the range $1/2<p\leq 2/3$ has remained an open question in multilinear harmonic analysis.
In \cite[Section~2.2]{lacey2000bilinear}, Lacey showed that uniform estimates for certain signed wave packet sums fail when $p<2/3$. Adapting this example, Culiuc, Di Plinio and Ou \cite[Remark~1.2]{culiuc2016domination} established the failure of uniform estimates in this range for a larger class of multipliers singular along a line. Their construction uses independently signed frequency bumps centered on a line parallel to the singular line. The resulting multipliers depend on both frequency variables and cannot be expressed as functions of $\xi_1-\xi_2$ alone. Consequently, the corresponding kernels need not be supported on $y+z=2x$, a relation which is essential in the proof of \eqref{nestedidentity}. Dai and Lu \cite[Theorem~1.2]{dai2014counterexample} obtained counterexamples involving Fourier--Lebesgue input spaces for $1/2<p<2/3$. Neither obstruction excludes \eqref{normbound}.

The lower limit $1/2$ is dictated by the Hölder relation when both input exponents exceed one. For symbols satisfying the Coifman--Meyer differential estimates away from the origin, the bilinear multiplier theorem extends to $p>1/2$ \cite{coifman1978dela,grafakos2002multilinear,kenig1999multilinear}. For related estimates for bilinear fractional integrals, where the relation between the exponents is different, see \cite{alves2025bilinear,grafakos1992multilinear,kenig1999multilinear}.

The paper is organized as follows. In Section~\ref{section_results} we state the main theorem and the principal estimate, describe the strategy of the proof and fix our notation. Section~\ref{sec:local} localizes the kernels in space and groups the dyadic intervals by density. In Section~\ref{sec:selection} we describe the selection by convolution averages and prove the moment estimate. In Section~\ref{sec:cumulative} we approximate the residual functions by sums of functions from a fixed family and estimate the resulting error. Sections~\ref{sec:mart} and~\ref{sec:freq} contain the estimates for Fourier coefficients on intervals of different lengths. In Sections~\ref{sec:packets}--\ref{sec:residual} we estimate the remaining sum through a wave packet decomposition and a tree summation lemma. In Section~\ref{sec:iteration} we iterate the selection on the removed sets. Section~\ref{sec:end} contains the summation over densities and the interpolation argument. Section~\ref{sec:applications} develops applications to singular ergodic sums, weighted arithmetic progressions, analytic Hardy spaces, and ordered Dirichlet products. Section~\ref{sec:concluding} discusses difference multipliers, other slopes, boundary results, and a quantitative endpoint question.

\endgroup

\begingroup
\section{Results and structure of the proof}\label{section_results}

\subsection{The main estimate}

\begin{theorem}\label{main}
Let $1<p_1,p_2\le\infty$ and $1/2<p<\infty$, with
$1/p=1/p_1+1/p_2$. Then the bilinear Hilbert
transform extends to a bounded bilinear map from 
$L^{p_1}(\R)\times L^{p_2}(\R)$ to $ L^p(\R)$ that satisfies 
\eqref{normbound}.
\end{theorem}

The theorem concerns the symmetric transform \eqref{definition}. The extension to arbitrary nondegenerate slopes requires further estimates, as discussed in Section~\ref{sec:concluding}.   The cases in which either $p_1$ or $p_2$ is infinite  already follow from the classical theorem of Lacey and Thiele \cite{lacey1997p,lacey1999calderon}.
 
Let $M$ denote the uncentered Hardy--Littlewood maximal operator,
\[
 Mu(x)=\sup_{V\ni x}\frac1{|V|}\int_V |u(y)|\,\rd y,
\]
where $V$ ranges over bounded intervals. On bounded functions supported on sets of finite measure, $H$ denotes its classical $L^2\times L^2\to L^1$ extension. We deduce Theorem~\ref{main} from Proposition~\ref{major} by multilinear interpolation.

\begin{proposition}\label{major}
There exists an absolute constant $C_0$ such that for all measurable sets $A,B,E$ with $|E|=1$ and $0<|A|,|B|\le1$, the set
\[
 E'=E\cap\bigg\{M\Big( \frac{\chi_A}{|A|}+ \frac{\chi_B}{|B|}\Big)\le C_0\bigg\}
\]
satisfies $|E'|\ge\tfrac12$ and, for every $\varepsilon>0$ and all measurable $f,g$ with $|f|\le\chi_A$ and $|g|\le\chi_B$, we have
\begin{equation}\label{majorbound}
 \int_{E'}|H(f,g)|\, \rd x\le C_\varepsilon(|A||B|)^{1-\varepsilon}.
\end{equation}
 The same bound holds for the finite truncations $H_{\bm S}$ in \eqref{finite}, with $C_\varepsilon$ independent of $\bm S$. 
\end{proposition}

For $0<\varepsilon<1/2$, this is the normalized generalized
restricted-type estimate with exponents
$(1-\varepsilon,1-\varepsilon,-1+2\varepsilon)$ when the input sets
are no larger than the output set. In Section~\ref{sec:end} we treat the other relative sizes and apply
multilinear Marcinkiewicz interpolation
\cite{grafakos2001some,grafakos2012multilinear}.

\subsection{The local estimate and the iteration procedure}

The principal step in the proof of Proposition~\ref{major}
is the local estimate established in Proposition~\ref{localprop}.
In Section~\ref{sec:local} we decompose the truncated operator into localized trilinear forms $\Lambda_J$ (defined in \eqref{lambda}) and group their dyadic intervals into spatial trees. For a finite spatial tree $\mathcal B$ with top $I$, the estimate to be proved is
\[
 \bigg|\sum_{J\in\mathcal B}\Lambda_J(f,g,h)\bigg|
 \le C_\varepsilon |I| \, (a\,b)^{1-\varepsilon},
\]
where $f,g,h$ are supported on $I$, $|f|\le\chi_F$,
$|F|\le a|I|$, $|g|,|h|\le1$, $0<a,b\le1$, and the averages of $|g|$
over intervals containing a member of $\mathcal B$
are bounded by $b$.

Set $N_*=2+(ab)^{-1}$. The proof is based on a
decomposition of the set $F$ supporting the first input function,
followed by an iteration of two estimates, which we
describe below.

\smallskip
\noindent\emph{Estimate for the remaining contribution.}
Fix a threshold $v\in[a,1]$. On each interval $K$ of
the tree, consider admissible pairs of measurable
subsets $X,Y$ of the portion of $F$ remaining in $K$,
with $N_*^{-B_*}|K|\le |Y|\le|X|$, where $B_*$ is the cutoff exponent, and define their normalized
convolution energy by
\[
 \bm e=\frac{\|\chi_X*\chi_Y\|_2^2}{|X||Y|^2}.
\]
Whenever $\bm e>v$, a suitable subset $W\subseteq X$
is removed. The selection terminates on $K$ when every admissible pair has energy at most $v$.  The remaining set $S_K$ is then restricted to each dyadic child $L$ of $K$; the selection is repeated on $S_K\cap L$ if $L$ belongs to the tree. The removed sets are pairwise disjoint. For each $J$, let $f^J$ be obtained from $f$ by deleting the sets removed at $J$ and its ancestors. By linearity, we obtain the decomposition \eqref{splitres} into the residual forms $\Lambda_J(f^J,g,h)$ and the contributions of the removed sets on their respective subtrees.

The resulting convolution inequalities yield improved
estimates for the Fourier coefficients of the first
input function. Proposition~\ref{prop:residual}, together with
the decomposition and density estimates of
Sections~\ref{sec:cumulative} and
\ref{sec:iteration_local}, bounds the remaining
contribution, up to a small power of $N_*$ and
controlled error terms, by
\[
 b\sqrt{v\, a}\,|I|.
\]
In particular, the choice $v=a$ gives the desired
quantity $ab|I|$.

\smallskip
\noindent\emph{Estimate for the removed contributions.}
It remains to estimate the contributions of the sets
$W$ removed during the preceding selection. For each
such set, we perform a new selection with
threshold $v'\in[v,1]$. The remaining contribution of
this new selection is bounded, up to a small power
of $N_*$, by
\[
 b\, |W|\left(1+\sqrt{\frac{v'}{\bm e}}\right),
\]
where $\bm e>v$ is the normalized convolution energy
associated with the pair that gave rise to $W$;
see \eqref{relative}.

The essential ingredient in this estimate is the
averaging identity \eqref{nestedidentity}, which
exploits the relation $y+z=2x$ between the spatial
variables of the symmetric bilinear Hilbert transform.
This identity allows us to use the large convolution
energy responsible for the removal of $W$ in
estimating its subsequent contribution.

\smallskip
\noindent\emph{Iteration.}
Choose $\sigma>0$ sufficiently small in terms of
$\varepsilon$, let $m_*=\lceil1/\sigma\rceil$,
and define
\[
 v_i=a^{1-i/m_*},\qquad 0\le i\le m_*.
\]
Then
\[
 v_0=a,\qquad v_{m_*}=1,\qquad
 \frac{v_i}{v_{i-1}}\le N_*^\sigma\quad (1\le i\le m_*).
\]
Since every set removed at threshold $v_{i-1}$
is associated with an energy $\bm e>v_{i-1}$,
we have
\[
 \sqrt{\frac{v_i}{\bm e}}\le N_*^{\sigma/2}.
\]
Moreover, the sets removed at each threshold are
pairwise disjoint and their total measure does
not exceed $a|I|$. Thus the contribution at each
threshold is bounded by $ab|I|$, up to a sufficiently
small power of $N_*$.

By Young's inequality, $\bm e\le1$, so no further
removal occurs at the final threshold $v_{m_*}=1$.
By \eqref{allres} it therefore suffices to add the estimates
for $0\le i\le m_*$.

Since the number of thresholds depends only on
$\varepsilon$, choosing $\sigma$ sufficiently small
yields
\[
 \bigg|\sum_{J\in\mathcal B}\Lambda_J(f,g,h)\bigg|
 \le C_\varepsilon\,  N_*^\varepsilon a\,b\, |I|
 \le C'_\varepsilon\,(a\, b)^{1-\varepsilon}\, |I|,
\]
as required.

\subsection{The improved Fourier estimate}

The convolution estimates for the remaining sets imply bounds for high moments of autocorrelations on the
circle (Lemma~\ref{lem:mixedmoment}). Proposition~\ref{prop:freq}
uses these bounds to control Fourier coefficients tested on intervals
chosen separately for each frequency. This is the main Fourier estimate:
ordinary density bounds and Parseval's identity would lose the factor
$v$ on its right-hand side.

Using relative entropy, we construct bounded functions of finitely many characters whose modulated averages approximate those of $g$.
The frequency structure of these functions reduces the choice of testing
intervals to a fixed finite list of lengths. We then apply Lemma~\ref{lem:mart} at these lengths.
The Rademacher--Menshov decomposition \cite{rademacher1922einige,menshov1923series} is used only on a number of levels
bounded by a fixed power of $N_*$, independently of the depth of
the original spatial tree.

In the wave packet argument, we group together packets for which the modulated averages of the second input function are of size $\gamma \, b$. Up to small powers of $N_*$, the size of the second function is then bounded by $\gamma \,b$, the squared energy of the corresponding projection of the first function by $v\, a\, |I|/\gamma^2$, and the energy of the third function by $|I|^{1/2}$. Thus, apart from these small powers, the product of the size and the two energies is bounded by
\[
 (\gamma \,b)\,\frac{\sqrt{v\,a\, |I|}}{\gamma}\,|I|^{1/2}
 = b\,\sqrt{v\,a}\,|I|.
\]
The interpolation and density summations needed to obtain this bound are carried out in Sections~\ref{sec:project} and~\ref{sec:iteration_local}.

\subsection{Notation and parameter choices}\label{sec:notation}

All functions and sets in selections are measurable. Spatial trees are finite and contain
every dyadic interval between any member and its top. Bounds are
uniform in their depth and in the truncation.
The constant $C$ may change from line to line, and subscripts indicate
its permitted dependence. The quantity  $N_*\ge2$ denotes a large parameter;
$B_*$ denotes a cutoff exponent, $v$ an energy threshold,
and $R=N_*^\sigma$ a separation factor.  
We choose the exponent $q$ in the autocorrelation moment estimate \eqref{moment} to be even. In Proposition~\ref{prop:freq} it is fixed in terms of $\ell_0$ and $\sigma$, independently of $N_*$ and before choosing $B_*$. In the local estimate we take $N_*=2+(ab)^{-1}$; until then it is an auxiliary parameter.  
The order in which the parameters are chosen is specified at the end of the proof of Proposition~\ref{prop:residual}.
In the iteration, the finite sequence of cutoff exponents depends only
on $\varepsilon$.

\endgroup

\begingroup
\section{Kernels and spatial localization}\label{sec:local}
In this section we decompose the bilinear Hilbert transform into smooth pieces localized in frequency and in space, and we reduce Proposition~\ref{major} to estimates over trees of dyadic intervals $J$ for which $r\le\bm{D}^*(J)<2r$, where $r$ is dyadic and $\bm{D}^*(J)$ is defined in Section~\ref{sec:local_density}. The individual input densities need only satisfy upper bounds.
\par

\subsection{Notation} \label{sec:local_conventions}
 For $z\in\mathbb C$ set $\sgn z=z/|z|$ if $z\ne0$ and $\sgn 0=0$. We write $e_\xi(x)=\exp(2\pi i x\xi)$ and $\widehat F(\xi)=\int_\R F(x)e_{-\xi}(x)\, \rd x$ for integrable functions $F$ on the line. We denote the inverse Fourier transform of $F$ by $\check F$. Unless another grid is specified, dyadic intervals are the half-open intervals $[2^i l,2^i(l+1))$ with $i,l\in\Z$. The center of an interval $J$ is denoted by $o_J$. For $\lambda>0$ we write $\lambda J$ for the interval with center $o_J$ and length $\lambda|J|$. We denote the average of an integrable function $F$ over an interval $J$ by
\[
\av{F}{J}=\frac{1}{|J|}\int_J F(x)\, \rd x .
\]
\par

\subsection{Smooth truncations} \label{sec:local_truncations}
Let $\varphi$ be real, even and smooth, supported in $\{\xi\in\R:1/2\le|\xi|\le2\}$, and chosen so that
\[
\sum_{j\in \Z}\varphi(2^{-j}\xi)=1\qquad\text{for }\xi\ne0 .
\]
Define $\psi$ by $\widehat\psi(\xi)=-i\sgn(\xi)\varphi(\xi)$; since $\widehat\psi$ is smooth and compactly supported away from the origin, $\psi$ is a Schwartz function. For $j\in \Z$ put
\[
H_{2^j}(f,g)(x)=\int_\R f(x-y)\,g(x+y)\,\psi( 2^{-j} y)\,2^{-j}\, \rd y.
\]
Fourier inversion shows that $H_{2^j}$ has multiplier
$\widehat\psi(2^j(\xi_1-\xi_2))$. The sum of these multipliers over
all $j$ is $-i\sgn(\xi_1-\xi_2)$ away from the diagonal.
We work first with the finite smooth truncations
\begin{equation}\label{finite}
H_{\bm{S}}=\sum_{2^{j}\in\bm{S}}H_{2^{j}},\qquad
\bm{S}=\{2^j:j_0\le j\le j_1\},\quad j_0,j_1\in\Z , \quad  j_0\le j_1.
\end{equation}
All the bounds below are independent of $j_0$ and $j_1$.
\par
We choose a nonnegative Schwartz function $\rho$ with $\supp\widehat\rho\subseteq[-10^{-5},10^{-5}]$ and
\begin{equation}\label{iden9999}
\sum_{l\in\Z}\rho(x-l)=1\qquad (x\in\R).
\end{equation}
To construct it, take a Schwartz function $\rho_0$ with $\supp\widehat{\rho_0}\subseteq[-10^{-5}/2,10^{-5}/2]$ and $\|\rho_0\|_2=1$ and put $\rho=|\rho_0|^2$. Then $\widehat\rho$ is the convolution of $\widehat{\rho_0}$ with $\xi\mapsto\overline{\widehat{\rho_0}(-\xi)}$, so it is supported in $[-10^{-5},10^{-5}]$. The periodization $\sum_l\rho(x-l)$ is a smooth function of period one whose $n$-th Fourier coefficient equals $\widehat\rho(n)$. Only the coefficient with $n=0$ can be nonzero, and it equals $\int\rho(x) \, \rd x=\|\rho_0\|_2^2=1$. This proves \eqref{iden9999}.
\par
 For every dyadic interval $J$ with center $o_J$ and length $s=|J|$, define  
\begin{equation}\label{lambda}
\rho_J(x)=\rho\Big(\frac{x-o_J}s\Big),\qquad
\Lambda_J(f,g,h)=\int_\R \rho_J(x)\,H_s(f,g)(x)\,h(x)\, \rd x .
\end{equation}
For fixed $s$ the centers of the dyadic intervals of length $s$ are the points $s(l+1/2)$, $l\in\Z$, so 
\begin{equation}\label{rho88}
\sum_{|J|=s}\rho_J(x)=\sum_l\rho(x/s-l-1/2)=1 .
\end{equation}
 Hence the sum of $\Lambda_J$ over all dyadic $J$ with $|J|\in\bm{S}$ is the pairing of \eqref{finite} with $h$. Indeed, for each fixed $s$, by the nonnegativity of $\rho$,
 \eqref{lambda} and \eqref{rho88} we have 
\[
\sum_{|J|=s}\big|\Lambda_J(f,g,h)\big|\le \|h\|_\infty\int_\R |H_s(f,g)(x)|\, \rd x
\le \|\psi\|_1\,\|h\|_\infty\,\|f\|_2\,\|g\|_2 ,
\]
where we used the Cauchy--Schwarz inequality $\int_\R|f(x-y)||g(x+y)|\, \rd x\le\|f\|_2\|g\|_2$ for each $y$. Thus the spatial regrouping below is legitimate for every finite $\bm{S}$.
\par

\subsection{The kernel of the localized forms} \label{sec:local_kernel}
With $y,z$ denoting the two input variables, the output variable is $(y+z)/2$. Indeed, substituting $y'=x-y$ and $z=x+y$ in \eqref{lambda}, so that $x=(y'+z)/2$, $y=(z-y')/2$ and $\rd x\, \rd y=\frac12\, \rd y'\, \rd z$, we find, renaming $y'$ as $y$,
\begin{equation}\label{kernel99}
\Lambda_J(f,g,h)=\int_\R\int_\R f(y)\,g(z)\,h\Big(\frac{y+z}{2}\Big)\,
\frac{1}{2s}\,\rho_J\Big(\frac{y+z}{2}\Big)\,\psi\Big(\frac{z-y}{2s}\Big)\, \rd y\, \rd z .
\end{equation}
For a dyadic interval $J$ with center $o_J$ and $N>0$ we introduce the weight
\[
\bm{w}_{J,N}(y)=\left(1+\frac{|y-o_J|}{|J|}\right)^{-N}.
\]
We claim that the absolute value of the kernel in \eqref{kernel99} is bounded, for every $N>0$, by
\begin{equation}\label{kernel}
\frac{C_N}{s}\, \bm{w}_{J,N}(y)\,\bm{w}_{J,N}(z).
\end{equation}
Indeed, put $x=(y+z)/2$. Since $\rho$ and $\psi$ are rapidly decreasing,
\[
\Big|\rho_J(x)\,\psi\Big(\frac{z-y}{2s}\Big)\Big|
\le C_N\Big(1+\frac{|x-o_J|}{s}\Big)^{-N}\Big(1+\frac{|z-y|}{2s}\Big)^{-N}.
\]
On the other hand, $|y-o_J|\le|x-o_J|+|z-y|/2$ and $|z-o_J|\le|x-o_J|+|z-y|/2$, whence
\[
\Big(1+\frac{|y-o_J|}{s}\Big)\Big(1+\frac{|z-o_J|}{s}\Big)
\le\Big(1+\frac{|x-o_J|}{s}\Big)^2\Big(1+\frac{|z-y|}{2s}\Big)^2 .
\]
Raising this inequality to the power $-N$ and comparing with the previous display, applied with $2N$ in place of $N$, gives \eqref{kernel}.
\par

\subsection{An interval covering lemma} \label{sec:local_covering}
We use the following standard covering fact: from a family of bounded
intervals of uniformly bounded length one can select disjoint members
whose fivefold dilates cover the original union. To see this, consider the dyadic length classes in decreasing order. In each class choose a maximal disjoint family among the intervals disjoint from all those already selected. Every omitted interval meets a selected interval
of at least half its length and is contained in its fivefold dilate.
Applied to intervals on which the average of $|u|$ exceeds $\lambda$,
it gives
\begin{equation}\label{weak11}
 |\{Mu>\lambda\}|\le \frac{5\|u\|_1}{\lambda},
 \qquad u\in L^1(\R),\quad\lambda>0.
\end{equation}
The relevant lengths are bounded by $\|u\|_1/\lambda$; inner
regularity gives the estimate for the full level set. See also
\cite[Chapter~2]{grafakos2014classical}.

\subsection{Intervals of comparable density} \label{sec:local_density}
It suffices for now to take $A,B,E$ bounded and $|h|\le\chi_{E'}$; the passage to unbounded sets is made in Section~\ref{sec:end}. Take $C_0=20$ in Proposition~\ref{major}. Since $\|\chi_A/|A|+\chi_B/|B|\|_1\le 2$, the weak-type $(1,1)$ inequality gives 
$$
  \left|\left\{x\in\R:M\left(\frac{\chi_A}{|A|}+\frac{\chi_B}{|B|}\right)(x)>C_0\right\}\right|\le\frac{10}{C_0}=\frac12, 
$$
 and hence $|E'|\ge1/2$. Define the {\it normalized combined density} of $A$ and $B$ by 
\[
\bm{D}=\frac{ \chi_A}{|A|}+\frac{\chi_B}{|B|}
\]
and the {\it maximal average} of $\bm{D}$ with respect to a dyadic interval $J$ by
\[
\bm{D}^*(J)=\sup_{V\supseteq J}\av{\bm{D}}{V},
\]
where $V$ ranges over all bounded intervals containing $J$. Note that $\bm{D}^*$ is monotone: if $J\subseteq J'$ then every interval containing $J'$ contains $J$, so $\bm{D}^*(J')\le\bm{D}^*(J)$.
\par
For each $j\in \Z$ and $r=2^j>0$ consider the maximal dyadic intervals $I$, $|I|\in\bm{S}$, for which $\bm{D}^*(I)\ge r$. They are disjoint and each of them is contained in $\{M\bm{D}>r/2\}$, so by the weak-type $(1,1)$ inequality \eqref{weak11} and the fact that $\|\chi_A/|A|+\chi_B/|B|\|_1\le 2$ we obtain 
\begin{equation}\label{toplength_spatial}
\sum_{I: \textup{$I$ maximal dyadic with $\bm{D}^*(I)\ge r$ and $| I | \in \bm S$}} |I|\le \frac{20}{r }.
\end{equation}
Omit those $I$ for which $\bm{D}^*(I)\ge 2r$. Then subdivide each remaining \(I\) dyadically, stopping at the first proper dyadic subintervals \(Q\) for which   $\bm{D}^*(Q)\ge2r$ or $|Q|<\min\bm{S}$. Write $\mathcal Q_I$ for the collection of these stopping intervals
and define the spatial tree $\mathcal B_I$  by
\begin{eqnarray*}
\mathcal B_I & =& \{J\subseteq I:\,\  J\text{ dyadic},\ J\not\subseteq Q \,\,\,\,
\textup{for all}\,\, Q\in\mathcal Q_I\}\\
& =&
\big\{J\subseteq I:\,  J\text{ dyadic},\ |J|\in\bm S,\ r\le D^*(J)<2r\big\}, 
\end{eqnarray*}
where the equality is due to the fact that 
  $\bm{S}$ consists of consecutive dyadic scales. The tree $\mathcal B_I$ is finite and contains every dyadic interval between any of its members and $I$. In the sequel $\mathcal B_I$ will also be denoted by $\mathcal B$ when $I$ is fixed. By monotonicity,  every interval $J$ with $r\le \bm{D}^*(J)<2r$ and $|J|\in\bm{S}$  lies in a unique maximal $I$ with $\bm{D}^*(I)\geq r$, this $I$ satisfies $\bm{D}^*(I)\le\bm{D}^*(J)<2r$, and all intervals between $J$ and $I$ satisfy the same bound.
\par
Set
\begin{equation*}
d_1=2r|A|,\qquad d_2=2r|B| .
\end{equation*}
We claim that each  $J\in\mathcal B$ satisfies
\begin{align}\begin{split}\label{caps}
|A\cap V|\le d_1|V|,\quad |B\cap V|\le d_2|V|\quad(V\supseteq J) \\
|A\cap Q|\le2d_1|Q|,\quad |B\cap Q|\le 2d_2|Q|, 
\end{split}\end{align}
where the second pair holds for every stopping interval $Q\in\mathcal Q_I$. The first pair in \eqref{caps} follows from $\av{\chi_A}{V}\le |A|\,\bm{D}^*(J)<2r|A|$, and similarly for $B$. For the second pair of assertions in \eqref{caps}, note that the parent $\widehat Q$ of a stopping interval $Q$ belongs to $\mathcal B$, so $|A\cap Q|\le|A\cap \widehat Q|\le d_1|\widehat Q|=2d_1|Q|$.  The same argument with $B$ gives the other stopping bound. Consequently, by summing over the concentric dilates $2^iJ$, $i\ge0$, we obtain 
\[
\int_A \bm{w}_{J,N}(y)\, \rd y\le C_N\sum_{i\ge0}2^{-Ni}|A\cap 2^iJ| \le C_N d_1|J|\qquad(N>1),
\]
and likewise for $B$. In particular, by \eqref{kernel}, 
$$
|\Lambda_J(f,g,h)|\le C d_1d_2 |J|  \quad \textup{for $|f|\le\chi_A$, $|g|\le\chi_B$ and $|h|\leq 1$.}
$$
\par

Suppose $r>4C_0$. Take an interval $V\supseteq I$ with $\av{\bm{D}}{V}>r/2$. Let $x\in E'$ and let $V_x$ be the smallest interval containing $V$ and $x$. Then $\av{\bm{D}}{V_x}\ge(|V|/|V_x|)\,r/2$ and, since $M\bm{D}(x)\le C_0$, we get $|V_x|\ge r|V|/(2C_0)$. Hence every point of $E'$ has distance at least $(r/(2C_0)-1)|V|\ge r|I|/(4C_0)$ from $V$, and a fortiori from every $J\subseteq I$.  Thus $|x-o_J|\ge r|I|/(4C_0)$ whenever $h(x)\ne0$. With $s=|J|$, we apply the argument giving \eqref{kernel}, using the rapid decay of $\rho$ and $\psi$ with exponents $N+12$ and $12$, respectively. For such $x$ the kernel in \eqref{kernel99} is bounded by
\[
 C_N (1+r|I|/s)^{-N}s^{-1}\bm w_{J,6}(y)\bm w_{J,6}(z).
\]
Integrating against the two inputs and using \eqref{caps}, we obtain $|\Lambda_J|\le C_Nd_1d_2s(s/(r|I|))^N$. At length $s$ there are at most $|I|/s$ intervals in $I$. Thus for $N>2$ the total at this $r$ is bounded, using \eqref{toplength_spatial}, by
\[
C_N d_1d_2 \sum_I |I|\sum_{s\le |I|}\Big(\frac{s}{r|I|}\Big)^N\le C_N r^2|A||B|\cdot\frac{1}{r}\cdot r^{-N}= C_N |A||B|\, r^{1-N}.
\]
This sums over dyadic $r>4C_0$ to at most $C|A||B|$.
\par

Next we turn to the case where $r\le4C_0$. Here we may replace all three entries by their restrictions to $I$ with error at most $C d_1d_2 |I|$ per $I$. Indeed, if an entry is evaluated outside $I$, then at least one of $y,z$ is outside $I$, because $x=(y+z)/2$ lies between $y$ and $z$.  Thus the difference of the original and restricted integrands is supported where $y\notin I$ or $z\notin I$.  Apply \eqref{kernel} with exponent $N+2$, $N>1$. On either of these two regions the corresponding weight of order $N+2$ is bounded by the weight of order $N$ times $(1+\dist(o_J,\partial I)/|J|)^{-2}$. Integrating the remaining weights using \eqref{caps} gives a bound $C_N d_1d_2|J|(1+\dist(o_J,\partial I)/|J|)^{-2}$ for the difference of the two forms. For each fixed length $s$, the sum of $(1+\dist(o_J,\partial I)/s)^{-2}$ over all $J\subseteq I$ of length $s$ is at most $2\sum_{m\ge0}(1+m)^{-2}$, since the centers are spaced $s$ apart. The dyadic lengths sum to at most $2|I|$. Using \eqref{toplength_spatial}, the total error at level $r$ is at most $C r^2 |A||B|/r=Cr|A||B|$, and the sum over dyadic $r\le 4C_0$ is at most $C|A||B|$.

\subsection{Reduction to a local estimate}
For bounded $A,B,E$ as in Proposition~\ref{major}, $|h|\le\chi_{E'}$, and every finite consecutive scale set $\bm{S}$, the preceding estimates give
\[
\int_{\R} H_{\bm{S}}(f,g)h\, \rd x
=\sum_{\substack{r\in 2^{\Z}\\r\le4C_0}}\ \sum_I\ \sum_{J\in\mathcal B_I}
\Lambda_J(f\chi_I,g\chi_I,h\chi_I)+\mathcal E,
\qquad |\mathcal E|\le C|A||B|.
\]
Here the tops at each $r$ are disjoint and satisfy \eqref{toplength_spatial}; the trees satisfy \eqref{caps}. All error bounds are independent of the truncation.

It remains to prove the following local assertion, stated later as Proposition~\ref{localprop}: for a finite spatial tree $\mathcal B$  with top $I$, measurable functions $f,g,h$ supported on $I$  with $|f|\le\chi_F$, $|g|,|h|\le1$, and $0<a,b\le1$ such that $|F|\le a|I|$ and $\av{|g|}{V}\le b$ for every interval $V$ containing a member of $\mathcal B$, one has
\[
\bigg|\sum_{J\in\mathcal B}\Lambda_J(f,g,h)\bigg|
\le C_\varepsilon |I|(ab)^{1-\varepsilon}.
\]
Indeed, if this assertion is proved, we may take $a=\min(1,2r|A|)$ and $b=\min(1,2r|B|)$ on each tree. For $0<\varepsilon<1/2$, the sum of the resulting bounds at level $r$ is at most
\[
 C_\varepsilon r^{1-2\varepsilon}(|A||B|)^{1-\varepsilon}.
\]
Summation over $r\le4C_0$ converges, and the error is absorbed by the main term since $|A||B|\le1$. Taking $h$ to be the conjugate phase of $H_{\bm{S}}(f,g)$ on $E'$ then gives \eqref{majorbound} for finite truncations and bounded sets. The limiting and interpolation arguments are deferred to Section~\ref{sec:end}.

\endgroup

\begingroup
\section{Selection by convolution averages}\label{sec:selection}
We select subsets of the set $F$ supporting the first input function by testing the convolution of two characteristic functions. We shall use \eqref{weights} and \eqref{selection} to estimate the contributions of the removed sets in Section~\ref{sec:iteration}, and the moment estimate \eqref{moment} to bound Fourier coefficients in Section~\ref{sec:project}.

Let $\mathcal B$ be a finite collection of dyadic subintervals of $I$, containing $I$ and every dyadic interval between one of its members and $I$.  For a dyadic interval $L$, write $\widehat L$ for its dyadic parent. The collection of stopping intervals is
\[
\mathcal Q=\{L\text{ dyadic}:L\notin\mathcal B,\ \widehat L\in\mathcal B\}.
\]
The stopping intervals are pairwise disjoint and partition $I$.  Fix a measurable set $F\subseteq I$, a function $f$ satisfying $|f|\le\chi_F$, and parameters
\[
N_*\ge2,\qquad N_*^{-1}\le v\le1,\qquad
B_*\in\N,\quad B_*\ge2.
\]
All the sets below are measurable. No regularity of $f$ is required.

In this section and Section~\ref{sec:cumulative}, the spatial grid is fixed. In Sections~\ref{sec:mart}, \ref{sec:freq} and \ref{sec:project_localized}, we also use dyadic grids obtained by successive bisections of a given interval. Ancestors and descendants are taken in the corresponding grid.

\subsection{The removed sets}\label{sec:selection_removed}
We consider the intervals in $\mathcal B$ in decreasing order of length. Set $\Omega_I=F$. Once we have determined the set $S_K$ remaining in $K\in\mathcal B$, we define
\[
\Omega_L=S_K\cap L\qquad(\widehat L=K).
\]
In particular $\Omega_K\subseteq F\cap K$ for every $K\in\mathcal B\cup\mathcal Q$. If $L\in\mathcal Q$, we retain $\Omega_L$ and make no further selection on $L$.

Fix $K\in\mathcal B$, write $k=|K|$, and set $\Omega_K^{(0)}=\Omega_K$. After $j$ removals at $K$, we consider admissible pairs $(X,Y)$ and their normalized convolution energy
\begin{equation*}
X,Y\subseteq\Omega_K^{(j)},\qquad
N_*^{-B_*}k\le |Y|\le |X|,
\qquad
\bm e=\frac{\|\chi_X*\chi_Y\|_2^2}{|X|\,|Y|^2}.
\end{equation*}
If $\bm e\le v$ for every admissible pair, we stop at $K$. Otherwise we choose a pair with $\bm e>v$. It suffices to consider pairs with $|Y|\le|X|$, since for $|X|<|Y|$ interchanging $X$ and $Y$ multiplies the displayed ratio by $|Y|/|X|$ and leaves the lower bound on the smaller measure unchanged.

For the chosen pair $(X,Y)$ set
\begin{equation}\label{weights}
\Xi_X=\frac{\chi_X*\chi_Y}{|Y|},\qquad
\Gamma_X(y)=\frac1{|Y|}\int_Y\Xi_X(y+w)\, \rd w.
\end{equation}
The dependence of these functions on the chosen set $Y$ is understood. We have $0\le\Xi_X,\Gamma_X\le1$. Moreover, $\Xi_X$ has integral $|X|$ and is supported in $K+K$, an interval of length $2k$. Hence
\[
\frac{|X|}{2k}\le\bm e=\frac{\|\Xi_X\|_2^2}{|X|}\le1.
\]
In particular, the threshold $v=1$ never produces a removal. Tonelli's theorem gives
\[
\int_X\Gamma_X(y)\, \rd y
=\frac1{|Y|}\int_{\R}\Xi_X(u)
       \left(\int_Y\chi_X(u-w)\, \rd w\right)\, \rd u
=\|\Xi_X\|_2^2=\bm e\,  |X|.
\]
Choose $\alpha\in[\bm e/2,1]$ such that
\begin{equation}\label{selection}
W=X\cap\{\Gamma_X\ge\alpha\},\qquad
\alpha^2|W|\ge\frac{\bm e^2\, |X|}{8},\qquad
|W|\ge N_*^{-B_*-6}k.
\end{equation}
To justify this choice, suppose that the middle inequality in \eqref{selection} fails for every $t\in[\bm e/2,1]$ in place of $\alpha$. Integrating the distribution function of $\Gamma_X$ on $X$ gives
\[
\bm e\,  |X|
=\int_0^1|X\cap\{\Gamma_X\ge t\}|\, \rd t
\le\frac{\bm e\, |X|}{2}
 +\frac{\bm e^2\,|X|}{8}\int_{\bm e/2}^1t^{-2}\, \rd t
\le\frac{3\,\bm e \, |X|}{4},
\]
a contradiction. The last inequality in \eqref{selection} follows from
\[
|W|\ge\frac{\bm e^2\,|X|}{8}
\ge\frac{N_*^{-B_*-2}}8\,k
\ge N_*^{-B_*-6}k.
\]
Only the lower bound $\Gamma_X\ge\alpha$ is needed on $W$.

Set $W_{j+1}=W$, retain the corresponding $X,Y,\alpha$, and put
\[
\Omega_K^{(j+1)}=\Omega_K^{(j)}\setminus W_{j+1}.
\]
We repeat the selection on $\Omega_K^{(j+1)}$. Each removal has measure at least $N_*^{-B_*-6}k$, so there are at most $N_*^{B_*+6}$ removals at $K$. If their number is $n_K$, set
\[
\mathcal W(K)=\{W_1,\ldots,W_{n_K}\},\qquad
S_K=\Omega_K^{(n_K)}.
\]
The terminal condition tests all pairs of sufficiently large subsets of $S_K$. We now pass $S_K\cap L$ to each child $L$ and repeat the procedure on children in $\mathcal B$.

The construction terminates because the tree is finite. All removed sets are pairwise disjoint: incomparable spatial intervals are disjoint, and descendants receive only points surviving the removals at their ancestors.

 For $J\in\mathcal B$ define the {\it residual function} of $f$ by deleting the removed pieces at $J$ and all its ancestors, including the top $I$: 
\[
f^J=f\chi_{\R\setminus
 (\displaystyle\cup_{ K\in\mathcal B, K\supseteq J}
\, \displaystyle \cup_{W\in\mathcal W(K)}W )}.
\]
Thus $f^J\chi_J=f\chi_{S_J}$, although $f^J$ need not be supported in $J$. Linearity gives the exact identity
\begin{equation}\label{splitres}
\begin{split}
\sum_{J\in\mathcal B}\Lambda_J(f,g,h)
= \sum_{J\in\mathcal B}\Lambda_J(f^J,g,h) 
 +\sum_{K\in\mathcal B}\ \sum_{W\in\mathcal W(K)}
\ \sum_{\substack{J\in\mathcal B\\J\subseteq K}}
\Lambda_J(f\chi_W,g,h).
\end{split}
\end{equation}
For each fixed $J$, the sets subtracted from $f$ are precisely the sets removed on its chain of ancestors, and each is restored once in the second sum. The second and third inputs are unchanged.

\subsection{The hereditary bound}\label{sec:selection_hereditary}
Let $K\in(\mathcal B\cup\mathcal Q)\setminus\{I\}$ and let $\widehat K$ be its parent. The incoming set $\Omega_K=S_{\widehat K}\cap K$ satisfies
\begin{equation}\label{hered}
\begin{gathered}
\|\chi_X*\chi_Y\|_2^2\le v\, |X||Y|^2,\\
X,Y\subseteq\Omega_K,\qquad
|X|,|Y|\ge2\, N_*^{-B_*}|K|.
\end{gathered}
\end{equation}
Indeed,   since the dyadic parent $\widehat K$ of $K$ has length $2|K|$,
both sets satisfy the measure requirements of the
parent's terminal test. If $|Y|\leq |X|$, applying
this test directly yields \eqref{hered}. If $|X|<|Y|$,
interchanging the roles of $X$ and $Y$ gives the
stronger bound $v|Y||X|^2\leq v|X||Y|^2$.
Consequently, at any proper interval $K$, an admissible
pair $(X,Y)$, with $|Y|\leq |X|$, can violate the energy
bound $\bm e\leq v$ only if
\[
 N_*^{-B_*}|K|\leq |Y|<2N_*^{-B_*}|K|.
\]
This observation remains valid throughout the selection
procedure at $K$, since successive removals only
decrease the surviving set.  

\subsection{Autocorrelations}\label{sec:selection_autocorrelation}
We use autocorrelations to deduce estimates for Fourier coefficients from \eqref{hered}. Indeed, on the circle the Fourier coefficients of the autocorrelation of a function are the squared moduli of the Fourier coefficients of the function itself. In the proof of Lemma~\ref{lem:project} we shall use the following moment estimate to bound a weighted sum of squares of Fourier coefficients.

\begin{lemma}\label{lem:mixedmoment}
Let $K$ have length $k$, and suppose that $\Omega_K$ satisfies \eqref{hered}. For $|\Upsilon|\le\chi_{\Omega_K}$ put
\[
\mu=\av{|\Upsilon|}{K},\qquad
\bm a_n=\av{\Upsilon e_{-n/k}}{K},\qquad
w_n=|\bm a_n|^2\quad(n\in\Z).
\]
If $q\ge2$ is an integer, $B_*\ge4q+10$, and $\mu\ge N_*^{-B_*/2}$, then
\begin{equation}\label{moment}
\Big\|\sum_{n\in\Z}w_ne_n\Big\|_{L^q([0,1])}
\le4\, v\, \mu.
\end{equation}
\end{lemma}

\begin{proof}
Translation and dilation reduce to $K=[0,1)$. The ratios in \eqref{hered} and the numbers $w_n$ are unchanged. We continue to denote the rescaled function by $\Upsilon$. Write $\Omega=\Omega_K$, $G=|\Upsilon|$, and $\eta=2N_*^{-B_*}$. We use the circle $\mathbb T=\R/\Z$ with its normalized Lebesgue measure, and denote circular convolution by $*_{\mathbb T}$.

We have $\mu=\int_{\mathbb T}G(x)\, \rd x$ and $|\Omega|\ge\mu\ge\eta$, so \eqref{hered} applied to $X=Y=\Omega$, together with Cauchy--Schwarz on $[0,2)$, gives
\[
\frac{|\Omega|^4}{2}
\le\|\chi_\Omega*\chi_\Omega\|_2^2
\le v\, |\Omega|^3.
\]
Consequently $\mu\le2v$. The parameter assumptions also give
\[
\eta\le v\,\mu,\qquad \eta\le v^q.
\]

\medskip
We first extend the convolution estimate \eqref{hered} from characteristic functions to bounded functions.
For sets $X,Y\subseteq[0,1)$, circular convolution is the periodization of real-line convolution. The latter is supported in $[0,2)$, so at most two translates overlap and
\[
\big\|\chi_X*_{\mathbb T}\chi_Y\big\|_2^2
\le 2\, \big\|\chi_X*\chi_Y\big\|_2^2.
\]
For $Y\subseteq\Omega$ with $|Y|\ge\eta$, we apply this inequality to the level sets $X_s=\{G>s\}$. Here it is essential that \eqref{hered} holds for all measurable subsets of $\Omega$ of measure at least $\eta$, since $X_s$ need not be an interval. Jensen's inequality for the layer-cake representation of $G$ yields
\[
\left\|G*_{\mathbb T}\frac{\chi_Y}{|Y|}\right\|_2^2
\le\int_0^1
\left\|\chi_{X_s}*_{\mathbb T}\frac{\chi_Y}{|Y|}\right\|_2^2\, \rd s \le2\, v\,\mu+\eta.
\]
For the level sets with $|X_s|<\eta$ we used Young's inequality, which bounds the squared norm by $|X_s|$.

Now let $0\le P\le\chi_\Omega$, set $\bar p=\int_{\mathbb T}P \, \rd x $, and write $Y_t=\{P>t\}$. If $\bar p=0$ the next estimate is immediate. Otherwise, using the identity
\[
P=\int_{\{t\in[0,1]:\,|Y_t|>0\}}|Y_t|\frac{\chi_{Y_t}}{|Y_t|}\, \rd t
\qquad\text{a.e.}
\]
and Jensen's inequality with weights $|Y_t|/\bar p$, we obtain
\[
\big\|G*_{\mathbb T}P\big\|_2^2
\le\bar p\int_{\{t\in[0,1]:\,|Y_t|>0\}}|Y_t|
\left\|G*_{\mathbb T}\frac{\chi_{Y_t}}{|Y_t|}\right\|_2^2\,\rd t.
\]
When $0<|Y_t|<\eta$, Young's inequality gives
$$
\bigg\|G*_{\mathbb T} \frac{\chi_{Y_t}}{|Y_t|}  \bigg\|_2^2\le\|G\|_2^2\le\mu .
$$
Since $\int_{\{t\in[0,1]:\,|Y_t|<\eta\}}|Y_t|\, \rd t\le\eta$, we obtain
\begin{equation}\label{boundedmixed}
\big\|G*_{\mathbb T}P\big\|_2^2
\le(2\, v\, \mu+\eta)\, \bar p^2+\mu\, \eta\,  \bar p.
\end{equation}

\medskip
We next derive a recurrence for the moments of the autocorrelation of $G$.
For a nonnegative bounded function $H$ on $\mathbb T$ put
\[
\mathcal A_H(t)=\int_{\mathbb T}H(x)H(x+t)\, \rd x.
\]
Plancherel's theorem gives
\begin{equation}\label{autoplancherel}
\int_{\mathbb T}\mathcal A_{H_1}(t)\mathcal A_{H_2}(t)\, \rd t
=\big\|H_1*_{\mathbb T}H_2\big\|_2^2.
\end{equation}
Set $\bm M_j=\int_{\mathbb T}\mathcal A_G(t)^j\, \rd t$. For
$\mathbf t=(t_2,\ldots,t_j)\in\mathbb T^{j-1}$, with $t_1=0$, define
\[
\bm P_{\mathbf t}(x)=\prod_{i=1}^jG(x+t_i),\qquad
p_{\mathbf t}=\int_{\mathbb T}\bm P_{\mathbf t}\, \rd x.
\]
All translations here are on $\mathbb T$ (mod $1$). The factor with $t_1=0$ ensures
$0\le\bm P_{\mathbf t}\le G\le\chi_\Omega$, so \eqref{boundedmixed} applies. Fubini's theorem gives
\begin{align*}
\int_{\mathbb T^{j-1}}p_{\mathbf t}\, \rd \mathbf t&=\mu^j,\\
\int_{\mathbb T^{j-1}}p_{\mathbf t}^2\, \rd \mathbf t&=\bm M_j,\\
\int_{\mathbb T^{j-1}}\mathcal A_{\bm P_{\mathbf t}}(u)\, \rd \mathbf t
&=\mathcal A_G(u)^j.
\end{align*}
For the second identity, integrate the products in $p_{\mathbf t}^2$ first in $t_2,\ldots,t_j$; the result is
\[
\int_{\mathbb T^2}G(x)G(y)\mathcal A_G(y-x)^{j-1}\, \rd x\, \rd y=\bm M_j.
\]
The other two identities follow by integrating each translate separately. At $j=1$ there is no $\mathbf t$ variable and $\bm P_{\mathbf t}=G$.

Using the third identity, we obtain
\[
\bm M_{j+1}=\int_{\mathbb T^{j-1}}\int_{\mathbb T}
\mathcal A_G(u)\mathcal A_{\bm P_{\mathbf t}}(u)\,\rd u\,\rd\mathbf t.
\]
By \eqref{autoplancherel} and \eqref{boundedmixed} it follows that
\[
\begin{split}
\bm M_{j+1}
 =\int_{\mathbb T^{j-1}}
       \big\|G*_{\mathbb T}\bm P_{\mathbf t} \big\|_2^2\, \rd \mathbf t 
 \le(2\,v\, \mu+\eta)\bm M_j+\eta\,\mu^{j+1}.
\end{split}
\]
Here $\bm M_1=\mu^2\le2\,v\,\mu$. For $j+1\le q$, the two bounds on $\eta$ give
\[
\bm M_{j+1}\le3\,v\,\mu\,\bm M_j+(v\,\mu)^{j+1}.
\]
Induction therefore yields $\bm M_j\le(4\,v\,\mu)^j$ for $1\le j\le q$.

\medskip
We now identify the Fourier series.
On the circle $\mathbb T$, the autocorrelation 
\begin{equation}\label{9385}
\int_{\mathbb T}\Upsilon(x+t)\overline{\Upsilon(x)}\, \rd x
\end{equation}
has Fourier coefficients $w_n$ and absolute value at most $\mathcal A_G(t)$. Since $\sum_nw_n=\|\Upsilon\|_2^2<\infty$, its Fourier series converges uniformly; continuity of translations in $L^2(\mathbb T)$ identifies this series with \eqref{9385}. Thus its $L^q$ norm is at most $\bm M_q^{1/q}\le4\, v\, \mu$, proving \eqref{moment}.
\end{proof}

\endgroup

\begingroup
\section{Cumulative densities}\label{sec:cumulative}
 The purpose of this section is to reorganize the first sum on the right-hand side of \eqref{splitres}. Although the residual function $f^J$ depends on the entire chain of intervals from $I$ to $J$, we shall approximate it by a sum of functions from a single family $\{F_U\}$. To this end, we add the successive rounded densities along each chain and use these sums to associate a half-line $[\varkappa_J,\infty)$ with each $J$. We first estimate the error in replacing $f^J$ by $F_{[\varkappa_J,\infty)}$ and then decompose this half-line into dyadic intervals $U$.
\par

\subsection{The parameter intervals} \label{sec:cumulative_parameter}
\par
 Recall that the selection in Section~\ref{sec:selection} starts with $F\subseteq I$ and the remaining subset of $F$ on each interval is restricted to its dyadic children, on which the selection procedure is repeated.  Also recall that $\mathcal B$ is a finite collection of dyadic subintervals of $I$, containing $I$ and every dyadic interval between one of its members and $I$. 
 
 We first decompose $F$ into disjoint sets.
 For each stopping interval $K\in\mathcal Q$, set $S_K=\varnothing$. For $K\in\mathcal B\cup\mathcal Q$ define
\[
\mathcal R_K=\Omega_K\setminus S_K  ,
\qquad
\mathcal K=\{K\in\mathcal B\cup\mathcal Q:|\mathcal R_K|>0\}.
\]
Thus $\mathcal R_K$ consists of the points reaching $K$ that do not pass to its children. For $K\in\mathcal B$ it equals $\bigcup_{W\in\mathcal W(K)}W$, and for $K\in\mathcal Q$ it equals $\Omega_K$. If $L_-,L_+$ are the two children of $K\in\mathcal B$, then
\[
\Omega_K=\mathcal R_K\sqcup\Omega_{L_-}\sqcup\Omega_{L_+}.
\]
(Here $\sqcup$ denotes disjoint union.) Iterating this disjoint decomposition on the finite tree gives
\[
F=\bigsqcup_{K\in\mathcal B\cup\mathcal Q}\mathcal R_K,
\qquad f=\sum_{K\in\mathcal K}f\chi_{\mathcal R_K}\quad\text{a.e.}
\]
Discarding the null sets does not affect the second identity. The stopping intervals are disjoint, and by \eqref{selection} every $K\in\mathcal K\cap\mathcal B$ satisfies $|K|\le N_*^{B_*+6}|\mathcal R_K|$. Hence
\begin{equation}\label{packing}
\sum_{K\in\mathcal K}|\mathcal R_K|=|F|,\qquad
\sum_{K\in\mathcal K}|K|\le |I|+N_*^{B_*+6}|F|.
\end{equation}
For $K\in\mathcal K$ we round the density $|\mathcal R_K|/|K|$ upwards using a common dyadic mesh.

More precisely, let $\omega_0$ be a power of two with $N_*^{-2B_*-10}/2<\omega_0\le N_*^{-2B_*-10}$ and define
\[
\tau_K=\omega_0\left\lceil\frac{|\mathcal R_K|}{\omega_0 |K|}\right\rceil,\qquad
\ell_K=1+\sum_{\substack{V\in\mathcal K\\V\supsetneq K}}\tau_V,\qquad
\bm{C}_K=[\ell_K,\ell_K+\tau_K).
\]
The parameter interval $\bm{C}_K$ has length $\tau_K$, the least multiple of $\omega_0$ greater than or equal to $|\mathcal R_K|/|K|$. Its left endpoint is one plus the sum of the lengths $\tau_V$ over the strict ancestors $V$ of $K$ in $\mathcal K$. For example, if the first three members of $\mathcal K$ on a chain are $K_1\supsetneq K_2\supsetneq K_3$, their parameter intervals are 
$$
[1,1+\tau_{K_1}) , \quad  [1+\tau_{K_1},1+\tau_{K_1}+\tau_{K_2}) , \quad \textup{and} \quad  [1+\tau_{K_1}+\tau_{K_2},1+\tau_{K_1}+\tau_{K_2}+\tau_{K_3}) .
$$
Parameter intervals on different spatial branches need not be disjoint. We start at one since $[0,\infty)$ has no maximal dyadic subintervals.  Since $|\mathcal R_K|\le|K|$ and $1/\omega_0$ is an integer, we have $\tau_K\le1$. Along each full chain the intervals $\bm{C}_K$ are consecutive and disjoint, beginning at one. For $K\in\mathcal K\cap\mathcal B$ we have $\tau_K|K|\le2|\mathcal R_K|$,  by \eqref{selection}, since there $|\mathcal R_K|\ge N_*^{-B_*-6}|K|\ge\omega_0|K|$ and $\tau_K\le|\mathcal R_K|/|K|+\omega_0$. For $K\in\mathcal K\cap\mathcal Q$ we only have $\tau_K|K|\le|\mathcal R_K|+\omega_0|K|$. Hence, for every dyadic interval $D$,
\begin{equation}\label{carleson}
\sum_{\substack{K\in\mathcal K\\K\subseteq D}}\tau_K|K|
\le 2|F\cap D|+\omega_0 |D|\le 3|D| ,
\end{equation}
where we used that the stopping intervals inside $D$ are disjoint. In particular the sum for $D=I$ is at most $3|F|$ whenever $|F|\ge N_*^{-B_*}|I|$, because then $\omega_0|I|\le|F|$.
\par
 The estimate \eqref{carleson} controls the total parameter length integrated over spatial chains. We next choose, for each $J$, a cutoff on the parameter axis that accounts not only for its ancestors but also for nearby intervals of length at least $|J|$. This extra condition is needed for the separation property \eqref{far} below. 

Let $\sigma>0$ and $R=N_*^\sigma$. For $J\in\mathcal B$ with $s=|J|$ define the cutoff
\begin{equation}\label{cut}
\varkappa_J=\max\Big(\{\ell_K+\tau_K: K\in\mathcal K,\ |K|\ge s,\
\dist(K,J)\le Rs\}\cup\{1\}\Big).
\end{equation}
The maximum also takes into account the stopping intervals $K\in\mathcal K$ for which $|K|\ge s$ and $\dist(K,J)\le Rs$. For a Lebesgue measurable subset $U$ of $[1,\infty)$, define
\begin{equation}\label{FU}
F_U=\sum_{K\in\mathcal K}\frac{|\bm{C}_K\cap U|}{\tau_K}\,f\chi_{\mathcal R_K},
\qquad \widetilde f^J=F_{[\varkappa_J,\infty)}.
\end{equation}
 The coefficient of $f\chi_{\mathcal R_K}$ in $F_U$ is the fraction of the interval $\bm{C}_K$ lying in $U$. In particular it lies in $[0,1]$. Because the sets $\mathcal R_K$ partition $F$, we have $|F_U|\le\chi_F$, and $F_{[1,\infty)}=f$ almost everywhere. The function $\widetilde f^J$ retains only the portion of each parameter interval lying to the right of the cutoff. It is not generally equal to $f^J$.

The intervals in \eqref{cut} that contain $J$ ensure that $\widetilde f^J$ vanishes on the pieces already removed from $f^J$: if $K\supseteq J$ belongs to $\mathcal K$, then $\varkappa_J\ge\ell_K+\tau_K$ and so $\bm{C}_K\cap[\varkappa_J,\infty)=\varnothing$. Once the sets have been selected, \eqref{FU} commutes with multiplication of $f$ by any fixed measurable function of modulus at most one. All the bounds below apply also after such a multiplication.

 The following lemma bounds the total error introduced by this replacement, uniformly in the number of scales. 

\begin{lemma}\label{mismatch}
Assume $|F|\ge N_*^{-B_*}|I|$, $|g|,|h|\le1$ and $\av{|g|}{V}\le b$ whenever $V$ is an interval containing some $J\in\mathcal B$. Then
\begin{equation*}
\sum_{J\in\mathcal B}
\big|\Lambda_J(f^J,g,h)-\Lambda_J(\widetilde f^J,g,h)\big|
\le C_{B_*}\big(R+\log(2N_*)\big)\, b\, |F|.
\end{equation*}
\end{lemma}

\begin{proof}
By summing over concentric dilates we have $\int |g|\, \bm{w}_{J,6} \, \rd x \le C\, b\,  |J|$. Thus, by \eqref{kernel} with $N=6$, it suffices to show
\begin{equation}\label{oneerror}
\sum_{J\in\mathcal B}\int_\R |f^J-\widetilde f^J|\,\bm{w}_{J,6} \, \rd x
\le C_{B_*}\big(R+\log(2N_*)\big)|F|.
\end{equation}
On each set $\mathcal R_K$ the difference $f^J-\widetilde f^J$ is a multiple of $f$ by a number between $-1$ and $1$. We distinguish the lengths $k=|K|\geq s$ and $k<s$, where $s=|J|$. For long intervals the error is controlled by decay across spatial boundaries. For short intervals it is controlled by the overlap of the parameter intervals, followed by the packing estimate \eqref{carleson}. 
\par
We first consider the terms with $k\ge s$. If $K\supseteq J$ there is no difference, since both functions vanish on $\mathcal R_K$. Otherwise $J$ and $K$ are disjoint, being dyadic with $k\geq s$. For $y\in K$ the sum of $\bm{w}_{J,6}(y)$ over dyadic $J$ of length $s$ disjoint from $K$ is at most $C(1+\dist(y,\partial K)/s)^{-4}$. Integration over $\mathcal R_K$ gives at most $C\min(|\mathcal R_K|,s)$. Summing over dyadic $s\le k$ gives at most $C|\mathcal R_K|\log(2k/|\mathcal R_K|)$. By concavity of the logarithm (Jensen's inequality with the weights $|\mathcal R_K|/|F|$),
\[
\sum_{K\in\mathcal K}|\mathcal R_K|\log\frac{2|K|}{|\mathcal R_K|}
\le |F|\log\Big(\frac{2}{|F|}\sum_{K\in\mathcal K}|K|\Big)
\le C_{B_*} |F|\log(2N_*),
\]
where the last estimate follows from \eqref{packing} and $|I|\le N_*^{B_*}|F|$.
\par
Suppose now that $k<s$. Then the interval $K$ is not on the chain from $I$ to $J$, so $f^J=f$ on $\mathcal R_K$, and the difference on $\mathcal R_K$ is bounded by the proportion $|\bm{C}_K\cap[1,\varkappa_J)|/\tau_K$. For each $J$ with $\varkappa_J>1$, fix one interval $K^\sharp$ attaining the maximum in \eqref{cut}. Its ancestors in $\mathcal K$, including itself, give a partition of $[1,\varkappa_J)$ by the parameter intervals $\bm{C}_V$, and these intervals $V$ satisfy $|V|\ge s$ and $\dist(V,J)\le\dist(K^\sharp,J)\le Rs$. A nonempty intersection $\bm{C}_K\cap \bm{C}_V$ requires $K\cap V=\varnothing$: if $K\cap V\ne\varnothing$, then $K\subsetneq V$ since $k<s\le|V|$, and then $\bm{C}_K$ lies to the right of $\bm{C}_V$. For each dyadic $D$ of length $s$ disjoint from $V$, we have
\begin{equation}\label{clockoverlap}
\sum_{\substack{K\in\mathcal K\\K\subsetneq D}}
|\mathcal R_K|\frac{|\bm{C}_K\cap \bm{C}_V|}{\tau_K}
\le \int_D\sum_{\substack{K\in\mathcal K\\K\subsetneq D,\ x\in K}}
|\bm{C}_K\cap \bm{C}_V|\, \rd x
\le s\, \tau_V.
\end{equation}
The first inequality uses $|\mathcal R_K|\le\tau_K |K|=\tau_K\int_D\chi_K \, \rd x$. The second uses that for fixed $x$ the intervals $K\ni x$ form a chain, so that their parameter intervals are disjoint and their intersections with $\bm{C}_V$ have total length at most $\tau_V$. Every $K\in\mathcal K$ with $k<s$ and $K\cap V=\varnothing$ lies in a unique dyadic $D$ of length $s$, and this $D$ is disjoint from $V$ (otherwise $D\subseteq V$ and $K\subseteq V$). For a point $y\in D$ we have $\bm{w}_{J,6}(y)\le C(1+\dist(J,D)/s)^{-6}$.
\par
For fixed $V$ and dyadic $s\le |V|$, the geometric sum
\[
\sum_{\substack{|J|=s\\ \dist(J,V)\le Rs}}
\ \sum_{\substack{|D|=s\\D\cap V=\varnothing}}
\Big(1+\frac{\dist(J,D)}{s}\Big)^{-6}
\le C(1+R)
\]
follows by counting the $O(1+R)$ intervals $J$ outside $V$ at distance at most $Rs$, for each of which the sum over $D$ is bounded, and by summing the decay from the two endpoints of $V$ for the intervals $J$ inside $V$. By \eqref{clockoverlap} the contribution is at most $C(1+R)s\tau_V$ for each $V$ and each $s\le|V|$. Since we have fixed a single $K^\sharp$ for each $J$ with $\varkappa_J>1$, each pair $(J,V)$ occurs at most once in the decomposition of $[1,\varkappa_J)$. The sum over $D$ accounts for all shorter intervals $K$ associated with that pair. Summing in dyadic $s\le |V|$ gives $C(1+R)|V|\tau_V$, and summing over $V\in\mathcal K$ and applying \eqref{carleson} with $D=I$ gives $C(1+R)|F|$. Together with the bound for the long intervals this proves \eqref{oneerror}.
\end{proof}

\subsection{Dyadic decomposition of the half-line} \label{sec:cumulative_decomposition}
\par
For each $J$, partition $[\varkappa_J,\infty)$ into its maximal dyadic intervals. Since $\varkappa_J\ge1$ is a multiple of $\omega_0$, this is the ordinary dyadic decomposition of a positive half-line, and every interval has length $\Delta\ge\omega_0$. Each is a right child: its left endpoint is at least $\varkappa_J$, whereas its parent's left endpoint is smaller. At each length there is at most one such interval.  Retain precisely those maximal dyadic intervals $U$ for which $|U\cap\bm C_K|>0$ for some $K\in\mathcal K$; all discarded intervals give $F_U=0$.  There are finitely many retained intervals. We say that these retained intervals are assigned to $J$. By \eqref{FU},
\[
 \widetilde f^J=\sum_{U\text{ assigned to }J}F_U.
\]
 Fix a dyadic length $\Delta\ge\omega_0$. Let
\[
\mathcal U=\{U: |U|=\Delta,\ U\text{ is assigned to some }J\in\mathcal B\}.
\]
For each $J\in\mathcal B$ let $U(J)$ be its unique assigned interval of length $\Delta$, if such an interval exists; otherwise $U(J)$ is undefined and $J$ is omitted from sums at this length.  Put $\delta=\min(1,\Delta)$.

Distinct members of $\mathcal U$ are disjoint, even when they are assigned to different spatial intervals $J$.

For $U\in\mathcal U$ set
\[
\mathcal K(U)=\{K\in\mathcal K:\inf U\in \bm{C}_K\}.
\]
The intervals in $\mathcal K(U)$ are pairwise disjoint, since the parameter intervals of two nested members of $\mathcal K$ are disjoint. The function $F_U$ vanishes almost everywhere outside their union. Indeed, if $F_U$ does not vanish on $\mathcal R_K$, then $\bm{C}_K\cap U\ne\varnothing$, so $\inf U<\ell_K+\tau_K$, and the parameter intervals on the chain leading to $K$ are consecutive, beginning at one. Hence $\inf U\in\bm C_{K'}$ for some $K'\supseteq K$. Moreover, whenever $U$ is assigned to $J$,
\begin{equation}\label{far}
K\in\mathcal K(U),\quad |K|\ge s=|J|
\quad\Longrightarrow\quad \dist(K,J)>R\, s .
\end{equation}
Otherwise $\inf U<\ell_K+\tau_K\le\varkappa_J\le\inf U$, a contradiction. In particular $I$ does not belong to any $\mathcal K(U)$ used here.

We now estimate the lengths of the intervals in $\mathcal K(U)$ and the integrals of $|F_U|$ and $|F_U|^2$.

\begin{lemma}\label{counts}
For each fixed $\Delta$ we have
\begin{align}
\sum_{U\in\mathcal U}\ \sum_{K\in\mathcal K(U)} |K|
&\le C\, \frac{ |I|}{\Delta},\label{globalcount}\\
\sum_{U\in\mathcal U}\ \sum_{\substack{K\in\mathcal K(U)\\K\subseteq D}} |K|
&\le C\, \frac{|D|}{\delta}\qquad(D\text{ dyadic}).\label{localcount}
\end{align}
For $K\in\mathcal K(U)$ we have
\begin{equation}\label{massdelta}
\int_K |F_U| \, \rd x \le \delta |K|,\qquad |F_U|\chi_K\le\chi_{\Omega_K}.
\end{equation}
Also,
\begin{equation}\label{envelope}
\sum_{U\in\mathcal U}|F_U|\le\chi_F,\qquad
\sum_{U\in\mathcal U}\|F_U\|_2^2\le\min\Big(|F|,C \frac{ |I|}{\Delta}\Big).
\end{equation}
\end{lemma}

\begin{proof}
Fix $x\in D$. The intervals $K\in\mathcal K$ with $x\in K\subseteq D$ form a chain, and the union of their parameter intervals is a single interval of length $\sum_{K\subseteq D,\,x\in K}\tau_K$. Each $U$ counted at $x$ has its left endpoint in this interval, and these left endpoints are distinct multiples of $\Delta$. Their number is therefore at most one plus this length divided by $\Delta$. Integrating over $x\in D$ and using \eqref{carleson} we get at most $|D|+3|D|/\Delta\le C|D|/\delta$, which is \eqref{localcount}. For $D=I$ the parameter intervals on a chain fill $[1,1+T(x))$, where $T(x)=\sum_{K\ni x}\tau_K$. When $\Delta\le1$, the preceding local estimate gives \eqref{globalcount}. When $\Delta>1$, let $n(x)$ count the relevant left endpoints. They are positive multiples of $\Delta$, so $n(x)\le(1+T(x))/\Delta$. If $n(x)>0$, then $T(x)>\Delta-1\ge1$, and hence $n(x)\le2T(x)/\Delta$; the same bound holds when $n(x)=0$. Integrating and using \eqref{carleson} yields \eqref{globalcount}.
\par
On $K\in\mathcal K(U)$ the summands of \eqref{FU} come only from $K$ and its descendants, because the parameter intervals of strict ancestors of $K$ lie to the left of $\inf U$. Hence $|F_U|\chi_K\le\chi_{\Omega_K}$. More explicitly, the bound $|\mathcal R_L|\le\tau_L|L|$ and the disjointness of the parameter intervals on the chain through a point give
\[
\int_K |F_U(x)|\,\rd x
\le \sum_{L\subseteq K}|L|\,|\bm C_L\cap U|
\le\int_K |U|\,\rd x=\Delta|K|,
\]
where the sum is over $L\in\mathcal K$ and includes $K$ itself; since also $|F_U|\leq 1$, this proves \eqref{massdelta}. The disjointness of the intervals $U$ gives the first inequality of \eqref{envelope} by \eqref{FU}, since $\sum_U|\bm{C}_K\cap U|\le\tau_K$. The second 
inequality in \eqref{envelope} follows from the first and from the 
fact that 
$$
\|F_U\|_2^2\le\int|F_U| \, \rd x\le\sum_{K\in\mathcal K(U)}\delta|K|
$$
 together with \eqref{globalcount}.
\end{proof}

\subsection{Decomposition of the remaining sum} Under the hypotheses of Lemma~\ref{mismatch}, the residual sum in \eqref{splitres} can be written as
\[
\sum_{J\in\mathcal B}\Lambda_J(f^J,g,h)
 =\sum_{\substack{\Delta\in2^{\Z}\\\Delta\ge\omega_0}}
\sum_{\substack{J\in\mathcal B\\ U(J)\text{ exists}}}
\Lambda_J(F_{U(J)},g,h)+\mathcal E_5,
\]
where
\[
|\mathcal E_5| \le C_{B_*}(R+\log(2N_*))\, b\, |F|.
\]
Only finitely many nonzero terms occur. For each fixed length $\Delta$ the functions $F_U$ are independent of $J$, and only the assignment $J\mapsto U(J)$ varies.

\endgroup

\begingroup
\section{Conditional autocorrelations}\label{sec:mart}
The estimate of this section concerns Fourier averages taken over different ancestors of the same interval. We assume that the lengths of these ancestors belong to a fixed finite list. Section~\ref{sec:freq_lengths} will show that this is sufficient for our purposes. We may therefore sample the martingales below at the corresponding fixed levels.
\par
The controlling function in Lemma~\ref{lem:mart} is chosen before the Fourier weights, the frequencies, and the testing intervals. This allows us to use the same function for many intervals $K$ at once.

\subsection{An exponential estimate for nonnegative increments}\label{sec:mart_increments}
We first record the elementary dyadic estimate used to control the square functions in the proof.
\begin{lemma}\label{lem:increments}
Let $Y$ be a dyadic interval, and assign a number $\bm{i}(J)\in[0,\bm{i}_0]$ to every dyadic $J\subseteq Y$, where $\bm{i}_0>0$. Suppose that
\[
\frac1{|D'|}\int_{D'}\sum_{x\in J\subseteq D'}\bm{i}(J)\, \rd x
\le \bm{i}_0
\qquad(D'\subseteq Y\text{ dyadic}).
\]
Then, for every $\vartheta>0$,
\[
\bigg|\bigg\{x\in Y:\sum_{x\in J\subseteq Y}\bm{i}(J)>\vartheta\bigg\}\bigg|
\le 2\cdot 2^{-\vartheta/(3\bm{i}_0)}|Y|.
\]
\end{lemma}

\begin{proof}
It suffices to consider finitely many dyadic generations, by monotone convergence. For a dyadic interval $D\subseteq Y$, let
\[
 S_D(x)=\sum_{x\in J\subseteq D}\bm i(J).
\]
Let $\mathcal E(D)$ consist of the maximal dyadic subintervals $L$ of $D$ for which
$\sum_{L\subseteq J\subseteq D}\bm i(J)>2\bm i_0$.
These intervals are disjoint, and their union is contained in $\{S_D>2\bm i_0\}$. Hence the hypothesis gives
\[
 \sum_{L\in\mathcal E(D)}|L|\le
 \frac{1}{2\bm i_0}\int_D S_D(x)\,\rd x\le\frac{|D|}{2}.
\]
By maximality and the bound on each increment, the sum from $D$ to $L$, inclusive, is at most $3\bm i_0$. Repeat the construction separately on the two dyadic children of each selected interval, so that no increment is counted twice. Let $E_j$ be the union of the intervals selected at the $j$-th repetition, with $E_0=Y$. Induction gives $|E_j|\le 2^{-j}|Y|$. Outside $E_j$, at most $j-1$ selected intervals have been encountered, and the remaining sum is at most $2\bm i_0$. Consequently
\[
 \{S_Y>3j\bm i_0\}\subseteq E_j\qquad(j\ge1).
\]
Taking $j=\lfloor\vartheta/(3\bm i_0)\rfloor$ (and using the trivial estimate if $j=0$) yields the assertion, since $2^{-j}\le 2\cdot2^{-\vartheta/(3\bm i_0)}$.
\end{proof}

\subsection{A simultaneous estimate for Fourier averages}\label{sec:mart_main}
\begin{lemma}\label{lem:mart}
Let $Y$ be {a dyadic interval in a fixed dyadic grid on the real line} and let $h_1,h_2$ be measurable on $Y$, with
\[
|h_1|\le h_2\le2,\qquad
{X_0}=\frac{|h_1|^2}{h_2},
\]
where the quotient is zero when $h_2=0$. Fix $N_1\ge2$, an integer $A_*\ge2$, and $0<\sigma_\star<1$. Let $\mathcal H$ be a finite list of dyadic lengths, containing $|Y|$, with
\[
\mathcal H\subseteq(0,|Y|],\qquad \#\mathcal H\le N_1^{A_*}.
\]
{Then there exist nonnegative numbers $\bm Z(D)$, indexed by the dyadic subintervals $D$ of $Y$ (including $Y$ itself), nondecreasing with respect to reverse inclusion, i.e., $D'\subseteq D$ implies $\bm Z(D')\geq\bm Z(D)$, such that}
\begin{equation}\label{martint}
\int_Y\sup_{x\in D\subseteq Y}\bm Z(D)\, \rd x
\le C_{A_*}\log(2N_1)
\left(\int_Y{X_0}(x)\, \rd x+N_1^{-A_*}|Y|\right).
\end{equation}
Their choice depends only on $h_1,h_2,Y,\mathcal H,N_1,A_*$.

 Let $q$ be an even integer with $q\ge q_0(A_*,\sigma_\star) =\lceil 2(3A_*+2)/\sigma_\star\rceil$. Let $w_n\ge0$ for $n\in\Z$, with $\sum_nw_n<\infty$, and define 
\[
\Sigma_q=\Big\|\sum_nw_ne_n\Big\|_{L^q([0,1])}.
\]
Fix a dyadic $D\subseteq Y$, $0<k\le|Y|$, and $0\le\beta_\star\le2$. For every $n$ with $w_n>0$, choose $\xi_n\in\R$ and {a dyadic interval $J_n$ in the same grid as $Y$ and $D$} satisfying
\[
D\subseteq J_n\subseteq Y,\qquad
|J_n|\in\mathcal H,\qquad |J_n|\ge k,\qquad
\av{h_2}{J_n}\le\beta_\star,\qquad
|k\xi_n-n|\le N_1^{A_*}.
\]
 Then, for this $q$ we have 
\begin{equation}\label{martineq}
\sum_nw_n\left|\av{h_1 e_{-\xi_n}}{J_n}\right|^2
\le C_{q,A_*,\sigma_\star}\,
\beta_\star\, N_1^{\sigma_\star}\,\Sigma_q\,\bm Z(D).
\end{equation}
\end{lemma}

The exponent $q$ in the norm of the Fourier series of the weights may be chosen independently of $N_1$, the number of dyadic generations and the testing intervals.

\begin{proof}
We first construct $\bm Z$ and prove its integral estimate \eqref{martint}, without using the weights or the testing intervals. We then prove \eqref{martineq} by grouping the Fourier averages according to dyadic blocks of the listed levels.
Write $\delta_\star=N_1^{-A_*}$, $m_0=\#\mathcal H$, and let $\bm T$ be the smallest power of two at least $m_0$. Thus
\[
\bm T\le2N_1^{A_*}.
\]

\emph{Step 1.} We first reduce Fourier averages to conditional autocorrelations. 
Fix $\bm\ell\in\mathcal H$ and partition $Y$ into dyadic intervals $Z=[z_Z,z_Z+\bm\ell)$. Set
\[
h_{1,Z}(y)=h_1(z_Z+\bm\ell y)\chi_{[0,1)}(y),
\]
extended by zero, and define
\[
P_{\bm\ell,Z}(y)=
\frac{\displaystyle\int_{\mathbb R}
h_{1,Z}(z+y)\overline{h_{1,Z}(z)}\, \rd z}
{\av{h_2}{Z}},
\qquad
V_{\bm\ell,Z}(y)=
\frac{\displaystyle\int_{\mathbb R}
|h_{1,Z}(z+y)h_{1,Z}(z)|\, \rd z}
{\av{h_2}{Z}}.
\]
Both are zero if the denominator vanishes. For a dyadic $J\subseteq Y$ with $|J|\ge\bm\ell$, let $P_{\bm\ell,J},V_{\bm\ell,J}$ be their averages over the intervals $Z\subseteq J$. These functions are supported in $[-1,1]$, and
\begin{equation}\label{martenv}
|P_{\bm\ell,J}|\le V_{\bm\ell,J}\le2,\qquad
\|V_{\bm\ell,J}\|_1\le\av{{X_0}}{J}.
\end{equation}
Indeed, $\|h_{1,Z}\|_1\le\av{h_2}{Z}$ and $\|h_{1,Z}\|_\infty\le2$, while
\[
\|V_{\bm\ell,Z}\|_1
=\frac{\av{|h_1|}{Z}^2}{\av{h_2}{Z}}
\le\av{{X_0}}{Z}
\]
by the Cauchy--Schwarz inequality. Averaging proves \eqref{martenv}.

For $\xi\in\R$ we have
\[
\av{h_1e_{-\xi}}{J}
=\frac{\bm\ell}{|J|}
 \sum_{\substack{Z\subseteq J\\|Z|=\bm\ell}}
 e_{-\xi}(z_Z)\widehat{h_{1,Z}}(\bm\ell\xi).
\]
Using the Cauchy--Schwarz inequality with weights $\av{h_2}{Z}$ and the autocorrelation identity, we obtain
\begin{equation}\label{martcs}
\left|\av{h_1 e_{-\xi}}{J}\right|^2
\le\av{h_2}{J}\,\widehat{P_{\bm\ell,J}}(\bm\ell\xi),
\qquad
\widehat{P_{\bm\ell,J}}(\bm\ell\xi)
=\frac{\bm\ell}{|J|}
\sum_{Z\subseteq J}
\frac{|\widehat{h_{1,Z}}(\bm\ell\xi)|^2}{\av{h_2}{Z}}
\ge0.
\end{equation}
Terms with zero denominator are omitted.

List the members of $\mathcal H$ at least $\bm\ell$ in decreasing order:
\[
r_0=|Y|>r_1>\cdots>r_{m_{\bm\ell}}=\bm\ell,
\qquad m_{\bm\ell}<m_0.
\]
For $x\in Y$, let $J_i(x)$ be its dyadic interval of length $r_i$, and put
$P_{\bm\ell}^i(x,y)=P_{\bm\ell,J_i(x)}(y)$.
For each fixed $y$, these are conditional averages of the terminal function $x\mapsto P_{\bm\ell,J_{m_{\bm\ell}}(x)}(y)$ on nested partitions. In particular, their successive differences, or differences over disjoint consecutive blocks of indices, are orthogonal in $L^2(\rd x)$.

\par
\emph{Step 2.} We estimate the increments of the integrated square functions. 
For a dyadic $D\subseteq Y$, put
\[
j_{\bm\ell}(D)=\max\{i:r_i\ge|D|\},\qquad
\bm t(D)=
\max\bigg(\delta_\star,
\sup_{D\subseteq J\subseteq Y}\av{{X_0}}{J}\bigg).
\]
The values $P_{\bm\ell}^i(x,\cdot)$ are constant for $x\in D$ when $i\le j_{\bm\ell}(D)$. For a power of two $1\le l\le\bm T$, define on $D$
\[
\Delta P_{l,j}=P_{\bm\ell}^{jl}-P_{\bm\ell}^{(j-1)l},
\qquad
\mathcal{S}_{\bm\ell,l}(D)=
\int_{-1}^1
\bigg(\sum_{1\le j\le j_{\bm\ell}(D)/l}
|\Delta P_{l,j}(y)|^2\bigg)^{1/2}\rd y.
\]
Both $\bm t(D)$ and $\mathcal{S}_{\bm\ell,l}(D)$ are nondecreasing as $D$ decreases, and $\mathcal{S}_{\bm\ell,l}(Y)=0$.

Fix $\delta_\star\le\vartheta\le4$. For a proper dyadic subinterval $D$ of $Y$, with parent $\widehat D$, set
\[
\bm i(D)=\chi_{\{\bm t(D)\le\vartheta\}}
\big(\mathcal S_{\bm\ell,l}(D)-\mathcal S_{\bm\ell,l}(\widehat D)\big),
\qquad \bm i(Y)=0.
\]
To apply Lemma~\ref{lem:increments}, we first prove that
\begin{equation}\label{mart:packing}
0\le\bm i(D)\le2\vartheta,\qquad
\frac1{|D'|}\int_{D'}\sum_{x\in D\subseteq D'}\bm i(D)\,\rd x
\le C_{A_*}\vartheta\log(2N_1).
\end{equation}

If $\bm t(D')>\vartheta$, all increments on $D'$ and its descendants vanish. If $|D'|<\bm\ell$, there are none below $D'$, and a possible increment at $D'$ is also zero.

Suppose therefore that $|D'|\ge\bm\ell$ and $\bm t(D')\le\vartheta$. A block $[(j-1)l,jl)$ is completed at a dyadic interval $D$ precisely when $|D|=r_{jl}$; its contribution to the increment is the difference of the two integrated square functions before and after adding that block. All other increments are zero. The retained increment is this nonnegative difference multiplied by $\chi_{\{\bm t(D)\le\vartheta\}}$. 
By the monotonicity of 
$\bm t$, once an increment is discarded along a descending chain, all subsequent increments on that chain are also discarded.
Since the blocks have disjoint interiors, at most one of them starts strictly above $D'$ and ends at or below $D'$, that is, satisfies $r_{(j-1)l}>|D'|\ge r_{jl}$. If the increment of this block is retained, both endpoint intervals satisfy $\bm t\le\vartheta$ and hence, by \eqref{martenv}, the $L^1(\rd y)$ norm of the corresponding difference is at most $2\vartheta$.
Let $\mathscr{Q}(x,y)$ be the square function of the differences over all complete blocks with both endpoints at or below $D'$, down to length $\bm\ell$. We include even those blocks whose increments were discarded. By the triangle inequality for square functions, 
\begin{equation}\label{mart:pointwise}
\sum_{x\in D\subseteq D'}\bm i(D)
\le 2\vartheta+\int_{-1}^1\mathscr{Q}(x,y)\, \rd y.
\end{equation}

We claim that for each fixed $y$ and every $\lambda>0$,
\begin{equation}\label{mart:weak}
\frac{|\{x\in D':\mathscr{Q}(x,y)>\lambda\}|}{|D'|}
\le \frac{3V_{\bm\ell,D'}(y)}{\lambda}.
\end{equation}
 
To prove \eqref{mart:weak}, we may assume that $V_{\bm\ell,D'}(y)\le\lambda$, since otherwise the estimate is immediate. For $x\in D'$ and each integer $i\ge0$ with $2^{-i}|D'|\ge\bm\ell$, let $J$ be the dyadic interval of length $2^{-i}|D'|$ containing $x$ and write
\[
 P_i(x)=P_{\bm\ell,J}(y),\qquad V_i(x)=V_{\bm\ell,J}(y).
\]
Thus $i$ runs through all dyadic generations starting with $D'$, including those whose lengths are not in $\mathcal H$. Let $\tau$ be the first $i$ for which $V_i>\lambda$, taking the last generation if there is no such $i$. The intervals on which $V_i$ first exceeds $\lambda$ are disjoint and hence have total length at most
$|D'|V_{\bm\ell,D'}(y)/\lambda$.
Since a nonnegative dyadic average can increase by at most a factor of two upon passing to a child, $|P_\tau|\le V_\tau\le2\lambda$.
The stopped process $P_i^\tau=P_{i\wedge\tau}$ is a martingale for the full dyadic filtration on $D'$. By the tower property, its restriction to the listed levels is also a martingale for the corresponding filtration. Let $a_j,b_j$ denote the generations corresponding to the endpoints of the blocks in $\mathscr Q$, so that $2^{-a_j}|D'|=r_{(j-1)l}$ and $2^{-b_j}|D'|=r_{jl}$. With $\mathbb E_{D'}$ denoting expectation with respect to normalized Lebesgue measure on $D'$, we have
\begin{equation}\label{mart:stoppedenergy}
\sum_j\mathbb E_{D'}|P_{b_j}^\tau-P_{a_j}^\tau|^2
\le \mathbb E_{D'}|P_{\tau}|^2
\le 2\, \lambda\,  V_{\bm\ell,D'}(y).
\end{equation}
The first inequality follows by expanding into disjoint sets of orthogonal stopped martingale differences. For the second, use the pointwise domination $|P_\tau|\le V_\tau\le 2\lambda$ and the finite optional-sampling identity to obtain
\[
\mathbb E_{D'}|P_\tau|^2\le 2\, \lambda\, \mathbb E_{D'}V_\tau
=2\lambda V_{\bm\ell,D'}(y).
\]
Outside the intervals where $V_i$ first exceeds $\lambda$, the stopped square function agrees with $\mathscr Q$. By Chebyshev's inequality and \eqref{mart:stoppedenergy}, the proportion of $D'$ on which the stopped square function exceeds $\lambda$ is at most $2V_{\bm\ell,D'}(y)/\lambda$. Adding the bound for the stopping intervals proves \eqref{mart:weak}.

We now integrate \eqref{mart:weak} to estimate the right-hand side of \eqref{mart:pointwise}. Since $\mathscr{Q}\le4\sqrt{\bm T}$, integration in $\lambda$, using the trivial bound one below $\delta_\star$, gives
\begin{equation}\label{mart:integratedQ}
\frac1{|D'|}\int_{D'}\int_{-1}^1\mathscr{Q}(x,y)\, \rd y\, \rd x
\le 2\delta_\star+
3\log(4\sqrt{\bm T}/\delta_\star)\|V_{\bm\ell,D'}\|_1
\le C_{A_*}\vartheta\log(2N_1).
\end{equation}
Integrating \eqref{mart:pointwise} over $D'$ and using \eqref{mart:integratedQ} proves the integral estimate in \eqref{mart:packing}. Each individual retained increment is at most $2\vartheta$, since it completes at most one block and both endpoints obey the same bound.

\par
\emph{Step 3.} We now define exceptional intervals and construct $\bm Z$. 
Call $D$ exceptional if some dyadic $J$ with $D\subseteq J\subseteq Y$ satisfies
\[
\mathcal{S}_{\bm\ell,l}(J)>
C'_{A_*}\bm t(J)\log^2(2N_1)
\]
for some $\bm\ell\in\mathcal H$ and some power of two $l$ with $1\le l\le\bm T$.
The union $E$ of the exceptional intervals obeys
\begin{equation}\label{mart:exceptional}
|E|\le C_{A_*}N_1^{-3A_*-10}|Y|
\end{equation}
when $C'_{A_*}$ is sufficiently large. To verify this, apply Lemma~\ref{lem:increments} to the retained increments of Step~2, with thresholds $\vartheta=2^i\delta_\star$ up to the first one at least two. Given $J$, the smallest such $\vartheta\ge\bm t(J)$ is at most $2\bm t(J)$; every increment on the chain from $Y$ to $J$, including the one at $J$, is retained for this threshold.  Write $L=\log(2N_1)$ and take $\bm i_0=C_{A_*}\vartheta L$ large enough for both the individual and packing bounds of Step~2. The exceptional condition thus implies that the sum of the retained increments is greater than $(C'_{A_*}/2)\vartheta L^2$. Lemma~\ref{lem:increments} gives a measure bound
\begin{equation}\label{mart:singleexception}
2\exp\left(-\frac{C'_{A_*}\log 2}{6C_{A_*}} L\right)|Y|.
\end{equation}
Choose the coefficient of $L$ in the exponential to be at least $4A_*+14$. There are at most
$C_{A_*}N_1^{A_*}\log^2(2N_1)$
choices of $\bm\ell,l,\vartheta$, so summing \eqref{mart:singleexception} over these choices and using $L^2\le C N_1^2$ proves \eqref{mart:exceptional}, uniformly for $N_1\ge2$.

Define
\begin{equation}\label{mart:Zdef}
\bm Z(D)=\bm t(D)+(1+m_0)
\chi_{\{D\ \mathrm{exceptional}\}}.
\end{equation}
The definition of exceptionality makes $\bm Z$ nondecreasing down the tree. Also ${X_0}\le2$, so the weak $L^1$ estimate for the dyadic maximal function gives
\begin{equation}\label{mart:tint}
\int_Y\sup_{x\in D\subseteq Y}\bm t(D)\, \rd x
\le \delta_\star|Y|+
\log(2/\delta_\star)\int_Y{X_0} \, \rd x .
\end{equation}
The exceptional contribution is at most
$(1+m_0)|E|\le C_{A_*}N_1^{-A_*}|Y|$.
Combining \eqref{mart:tint} with the exceptional contribution from \eqref{mart:exceptional} in the definition \eqref{mart:Zdef} proves \eqref{martint}.

\emph{Step 4.}  We now address the weighted Fourier estimate \eqref{martineq}. 
Fix the data in the second part of the lemma and choose
\[
\bm\ell=\min\{r\in\mathcal H:r\ge k\}.
\]
It exists because $|Y|\in\mathcal H$, and every $J_n$ has a listed length at least $\bm\ell$. First suppose that only finitely many weights are nonzero. For any complex coefficients $|\bm c_n|\le1$ and any even $q\ge2$,
\begin{equation}\label{martkernel}
\left\|\sum_n\bm c_nw_ne_{\bm\ell\xi_n}\right\|_{L^q([-1,1])}
\le C_qN_1^{A_*/q}\Sigma_q.
\end{equation}
Indeed, majorize $\chi_{[-1,1]}$ by a nonnegative integrable function whose Fourier transform is supported in $[-1,1]$, for example a suitable multiple of
$(\sin(\pi y/2)/(\pi y/2))^2$.
In the expansion of the even moment, only terms for which the two sums of $q/2$ frequencies differ by at most one contribute. Since
$|k\xi_n-n|\le N_1^{A_*}$ and $\bm\ell\ge k$, the two sums of integer indices differ by at most $qN_1^{A_*}+k/\bm\ell\le qN_1^{A_*}+1$. Write $r=q/2$ and let $a=w^{*r}$ be the $r$-fold discrete convolution of the nonnegative sequence $w=(w_n)_{n\in\Z}$. For each allowed integer difference $d$, the sum of products of weights is
\[
\sum_{m\in\Z}a_m a_{m+d}\le\sum_m a_m^2
=\int_0^1\Big|\sum_n w_ne_n(y)\Big|^{2r}\,\rd y
=(\Sigma_q)^q.
\]
Here we used the Cauchy--Schwarz inequality and, in the first equality, Parseval's identity. There are at most $C_qN_1^{A_*}$ such differences, and the Fourier transform of the fixed majorant is bounded. Taking the $q$-th root gives \eqref{martkernel}. The same bound holds for the $L^q$ norm of the square function of sums over disjoint groups of indices. Indeed, if $S_j$ denotes the sum over the $j$-th group and $\epsilon_j$ are independent random signs taking the values $\pm1$ with equal probability, then
\[
\Big(\sum_j|S_j|^2\Big)^{q/2}
=\Big(\mathbb E\Big|\sum_j\epsilon_j S_j\Big|^2\Big)^{q/2}
\le\mathbb E\Big|\sum_j\epsilon_j S_j\Big|^q
\]
by Jensen's inequality. We now integrate and apply \eqref{martkernel} for each choice of signs.

Since $|J_n|\in\mathcal H$ and $|J_n|\ge\bm\ell$, we may write $J_n=J_{i_n}$ on the chain through $D$. By \eqref{martcs},
\begin{equation}\label{mart:reduction}
\sum_nw_n\left|\av{h_1 e_{-\xi_n}}{J_n}\right|^2
\le\beta_\star\sum_nw_n\widehat{P_{\bm\ell}^{i_n}}(\bm\ell\xi_n).
\end{equation}
For a nonexceptional $D$, let $\mathcal D(i_n)$ be the maximal dyadic subintervals of $[0,i_n)$. They partition $[0,i_n)$ and there is at most one of each length, as in the proof of the Rademacher--Menshov inequality \cite{rademacher1922einige,menshov1923series}. Telescoping gives
\begin{equation}\label{mart:telescoping}
P_{\bm\ell}^{i_n}=P_{\bm\ell}^{0}+
\sum_{[(j-1)l,jl)\in\mathcal D(i_n)}\Delta P_{l,j}.
\end{equation}
For fixed $l$ put $\mathcal N_{l,j}=\{n:[(j-1)l,jl)\in\mathcal D(i_n)\}$. These sets are disjoint as $j$ varies. We substitute \eqref{mart:telescoping} into the right-hand side of \eqref{mart:reduction}. Apart from the factor $\beta_\star$, the contribution of the blocks of length $l$ is
\begin{equation}\label{mart:block}
\sum_j\int_{-1}^1\Delta P_{l,j}(y)
\sum_{n\in\mathcal N_{l,j}}w_ne_{-\bm\ell\xi_n}(y)\,\rd y.
\end{equation}
By the Cauchy--Schwarz inequality in $j$, H\"older's inequality in $y$ and the square function estimate following \eqref{martkernel}, the absolute value of \eqref{mart:block} is at most
\begin{equation}\label{mart:blockbound}
C_q\, N_1^{A_*/q}\Sigma_q
\bigg\|
\bigg(\sum_{1\le j\le j_{\bm\ell}(D)/l}|\Delta P_{l,j}|^2\bigg)^{1/2}
\bigg\|_{L^{q'}([-1,1])}, \quad q'=\frac{q}{q-1}.
\end{equation}
The square function has supremum at most $4\sqrt{\bm T}$ and integral at most
$C'_{A_*}\bm t(D)\log^2(2N_1)$.

{The initial term $P_{\bm\ell}^0$ has $L^1$ norm at most $\bm t(D)$ by \eqref{martenv}, since its interval is $Y$, and supremum at most two. It can therefore be estimated by the same H\"older argument without a block square function.}

 For the square function $S(y)=\big(\sum_{1\le j\le j_{\bm\ell}(D)/l}|\Delta P_{l,j}(y)|^2\big)^{1/2}$ in \eqref{mart:blockbound}, interpolation between $L^1$ and $L^\infty$ gives 
\begin{equation}\label{mart:interpolation}
\|S\|_{q'}\le \big(C'_{A_*}\bm t(D)\log^2(2N_1)\big)^{1/q'}\big(4\,\sqrt{\bm T}\big)^{1/q}.
\end{equation}
Since $\bm t(D)\ge N_1^{-A_*}$ and $\bm T\le2N_1^{A_*}$, the interpolation bound is at most
\begin{equation}\label{mart:interpolated}
C_{A_*}\bm t(D)N_1^{3A_*/(2q)}\log^2(2N_1).
\end{equation}
We now sum the bounds in \eqref{mart:blockbound} over all dyadic block lengths $l$, and include the initial term in \eqref{mart:telescoping}. More explicitly, the absolute value of the sum on the right-hand side of \eqref{mart:reduction}, without the factor $\beta_\star$, is bounded by 
\begin{equation}\label{mart:allsum}
 C_q\, N_1^{A_*/q}\, \Sigma_q \Bigg[\|P_{\bm\ell}^{0}\|_{L^{q'}([-1,1])} 
  +\sum_{\substack{l\in 2^{\mathbb Z}\\1\le l\le\bm T}}
\bigg\|\bigg(\sum_{1\le j\le j_{\bm\ell}(D)/l}|\Delta P_{l,j}|^2\bigg)^{1/2}\bigg\|_{L^{q'}([-1,1])}\Bigg].
\end{equation}
The first term in the square brackets is at most $2^{1/q}\bm t(D)^{1/q'}\le 2^{1/q}N_1^{A_*/q}\bm t(D)$. For every $l$, the summand in \eqref{mart:allsum} satisfies \eqref{mart:interpolated}. Since there are at most $1+\log_2\bm T\le C_{A_*}\log(2N_1)$ lengths, \eqref{mart:allsum} is at most
\begin{equation}\label{mart:totalbound}
C_{q,A_*}N_1^{5A_*/(2q)}\log^3(2N_1)\Sigma_q\,\bm t(D).
\end{equation}
Thus it is at most
$C_{q,A_*,\sigma_\star}
N_1^{\sigma_\star}\Sigma_q\, \bm t(D)$
since $q\ge2(3A_*+2)/\sigma_\star$.

For exceptional $D$, use the individual differences instead. There are fewer than $m_0$ of them, each bounded by four on $[-1,1]$. Applying \eqref{martkernel} to the subset of frequencies using each difference gives
\begin{equation}\label{mart:exceptionalbound}
C_qN_1^{A_*/q}\Sigma_q(1+m_0)
\le C_qN_1^{\sigma_\star}\Sigma_q\,\bm Z(D).
\end{equation}
Combining the bound following \eqref{mart:totalbound} for nonexceptional intervals with \eqref{mart:exceptionalbound} for exceptional intervals, and restoring the factor $\beta_\star$ in \eqref{mart:reduction}, proves \eqref{martineq}. For general summable weights we truncate the sequence and pass to the limit, using the absolute and uniform convergence of the Fourier series.
\end{proof}

\endgroup

\begingroup
\section{Fourier coefficients on intervals of different lengths}\label{sec:freq}
Here we provide the estimate in which the interval used for one frequency can be chosen independently of those used for all the other frequencies. We write $\mathbb T=\R/\Z$ equipped with normalized Lebesgue measure. In this section a dyadic grid may be translated. We use only finite trees of intervals, and all the estimates are independent of their depth.

\begin{proposition}\label{prop:freq}
Let $\ell_0\ge2$ be an integer, $0<\sigma<1/10$ and $N_*\ge2$. Suppose that $N_*^{-\ell_0}\le c,d\le1$, $N_*^{-1}\le v\le1$, $0\le g\le1$, and that $F$ is a measurable set. In a dyadic interval $O$ let $\mathcal{A}_{\mathrm{tree}}$ be a finite collection of dyadic intervals $V\subseteq O$, closed under passage to ancestors in $O$, such that
\[
\av{g}{V}\le c,\qquad \av{\chi_F}{V}\le d\qquad (V\in\mathcal{A}_{\mathrm{tree}}).
\]
Let $K$ run through a finite list of intervals of lengths $k=|K|$; they need not be dyadic or distinct. Each occurrence of $K$ is counted separately and may have its own function $\Upsilon_K$. Suppose that $\Upsilon_K$ is supported on $K$ and
\[
\sum_K |\Upsilon_K|\le\chi_F,\qquad
\mu_K=\av{|\Upsilon_K|}{K}\ge N_*^{-\ell_0},\qquad
w_{K,n}=\big|\av{\Upsilon_K e_{-n/k}}{K}\big|^2 .
\]
{Then there exists an even integer $q=q(\ell_0,\sigma)$ such that if}
\begin{equation}\label{serieshyp}
\Big\|\sum_n w_{K,n}e_n\Big\|_{L^q(\mathbb T)}
\le C_q \, v\, \mu_K\qquad\text{for all }K,
\end{equation}
then
\begin{equation}\label{freq}
\sum_K k\sum_n w_{K,n}
\sup_{\substack{V\in\mathcal{A}_{\mathrm{tree}},\ V\supseteq K\\
|k\xi-n|\le N_*^{\ell_0}}}
\big|\av{g e_{-\xi}}{V}\big|^2
\le C_{\ell_0,\sigma}\, N_*^\sigma\,  |O|\,d\,  c^2 \, v .
\end{equation}
Here and below an empty supremum of nonnegative quantities is zero.  The constant $C_{\ell_0,\sigma}$ depends on $\ell_0,\sigma$ and the bound $C_q$ in \eqref{serieshyp}. 
\end{proposition}

\begin{remark}
Suppose the list consists of a single interval $K=[0,1)\in\mathcal A_{\mathrm{tree}}$ and regard the restrictions of $\Upsilon_K$ and $g$ to $K$ as functions on $\mathbb T$. If we restrict the supremum in \eqref{freq} to $V=K$ and $\xi=n$, the left-hand side becomes $\sum_n w_{K,n}|\widehat g(n)|^2$, which is the pairing of the periodic autocorrelations of $\Upsilon_K$ and $g$. By H\"older's inequality it is at most $\|\sum w_{K,n}e_n\|_q$ times the $L^{q'}$ norm of the autocorrelation of $g$, and the latter is at most $c^{2-1/q}$, because the autocorrelation of $g$ has integral at most $c^2$ and supremum at most $c$. Proposition~\ref{prop:freq} extends this simple duality bound to the case in which each frequency is tested on its own interval.
\end{remark}

We first replace the testing intervals for bounded trigonometric polynomials by ancestors whose lengths belong to a list of cardinality at most $N_*^C$ for some fixed $C$. We then approximate $g$ on the interval tree by functions of finitely many characters, estimating the differences of successive approximants by relative entropy. Finally, Lemma~\ref{lem:mart} is applied to these differences and the estimates are summed using the density bound for $F$. 
\par

\subsection{Reduction to a finite list of lengths}\label{sec:freq_lengths}
Let $Y$ be {a dyadic interval} and let $|h_1|\le2$ on the line. Suppose that $h_1$ has a uniform approximation, with error at most $N_*^{-\mu_0-5}$, by a trigonometric polynomial $P_0$ whose frequencies belong to
\begin{equation}\label{integercomb}
\bigg\{\sum_{j=1}^{m_0}l_j\bm f_j:
 l_j\in\mathbb Z, |l_j|\le N_*^{\beta_0}\bigg\},
\qquad m_0\le N_*^{\beta_0},
\end{equation}
where $\bm f_j\in\mathbb R$ and $\mu_0,\beta_0\ge2$ are fixed. We shall construct a list $\mathcal H_Y$, containing $|Y|$, of at most $N_*^{C_{\beta_0,\mu_0}}$ dyadic lengths at most $|Y|$, with the following property: for every dyadic $V\subseteq Y$ and every $\xi\in\mathbb R$, there are an ancestor $J$ of $V$ in $Y$ and a frequency $\xi'$ such that
\begin{equation}\label{moveup}
\begin{gathered}
|J|\in\mathcal H_Y,\qquad
|V|\,|\xi'-\xi|\le N_*^{C_{\beta_0,\mu_0}},\\
\left|\av{h_1 e_{-\xi}}{V}\right|
\le \left|\av{h_1 e_{-\xi'}}{J}\right|
+C_{\mu_0}N_*^{-\mu_0}.
\end{gathered}
\end{equation}
In particular, if $K\subseteq V$ and $k=|K|$, the frequency displacement in units of $1/k$ satisfies the same bound. The conclusion that $|J|$ belongs to the list is the hypothesis needed in Lemma~\ref{lem:mart}.

Set $H_0=N_*^{10\mu_0+100}$. Include $|Y|$ in $\mathcal H_Y$. We also include $r$ and $r/2$ for every dyadic length $r\le|Y|$ for which a nonzero difference $\xi''$ of two frequencies of $P_0$ satisfies
\begin{equation}\label{v42:resonance}
H_0^{-1}\le r|\xi''|\le H_0.
\end{equation}
To count these lengths, consider the dyadic annuli meeting the nonzero absolute differences. From every third occupied annulus, in increasing order, select one positive difference. If there are $s_*$ selected differences, successive ones have ratio at least four, so all their subset sums are distinct. By \eqref{integercomb}, every such subset sum has the form $\sum_j l_j\bm f_j$ with $|l_j|\le2s_*N_*^{\beta_0}$. Hence
\begin{equation}\label{v42:subsetcount}
2^{s_*}\le(1+4s_*N_*^{\beta_0})^{m_0}.
\end{equation}
Taking logarithms in \eqref{v42:subsetcount} gives, if $s_*>0$,
\begin{equation}\label{v42:logcount}
s_*\log 2\le C_{\beta_0}N_*^{\beta_0}
 \big(\log(2N_*)+\sqrt{s_*} \big).
\end{equation}
In \eqref{v42:logcount}, Young's inequality absorbs the term proportional to $\sqrt{s_*}$ into half the left side, giving $s_*\le C_{\beta_0}(N_*^{2\beta_0}+N_*^{\beta_0}\log(2N_*))$, and in particular $s_*\le C_{\beta_0}N_*^{2\beta_0+2}$. The case of no occupied annuli requires only the top length.
Thus there are at most $3s_*+2$ occupied annuli, each contributing at most $C\log(2H_0)$ lengths. This proves the asserted bound for $\#\mathcal H_Y$.

We now choose the ancestor $J$ in \eqref{moveup}.
Given $V$, take the smallest listed length $\bm\ell\ge|V|$. If $\bm\ell=|V|$, take $J=V$, $\xi'=\xi$. Otherwise no dyadic length between $|V|$ and $\bm\ell$, including $\bm\ell$, satisfies condition \eqref{v42:resonance}. Indeed, a smaller such length would belong to the list, and if $\bm\ell$ satisfied it then $\bm\ell/2\ge|V|$ would belong to the list. The intervals
\begin{equation}\label{v42:gapcover}
[1/(H_0 r),H_0/r],\qquad |V|\le r\le\bm\ell,\quad r\text{ dyadic},
\end{equation}
cover $[1/(H_0\bm\ell),H_0/|V|]$. Consequently any two frequencies of $P_0$ are either at distance at most $1/(H_0\bm\ell)$ or at distance greater than $H_0/|V|$. Being within the first distance is an equivalence relation:  the sum of two such distances is at most $2/(H_0\bm\ell)<H_0/|V|$, and therefore must again satisfy the first bound.  Call its equivalence classes groups.

We use smooth frequency cutoffs so that the estimates do not depend on the sum of the absolute values of the coefficients of $P_0$. Fix a smooth function $\chi_{\mathrm{cut}}$, supported in $[-2,2]$ and equal to one on $[-1,1]$, and put $U_0=N_*^{2\mu_0+10}$. For any bounded trigonometric polynomial $Q$, interval $V_0$ of length $s_0$, and frequency $\xi_0$, let $Q_0$ be obtained by multiplying its Fourier transform by
\[
\chi_{\mathrm{cut}}\big(s_0(\,\cdot-\xi_0)/U_0\big).
\]
Then
\begin{equation}\label{v42:cutoffaverage}
\left|\av{(Q-Q_0)e_{-\xi_0}}{V_0}\right|
\le C\|Q\|_\infty/U_0.
\end{equation}
To see this, demodulate by $\xi_0$. The multiplier is convolution with a kernel of integral one at length $s_0/U_0$. Setting $\phi=s_0^{-1}\chi_{V_0}$, we have
\[
\|\phi(\cdot-t)-\phi\|_1
=\frac{|(V_0+t)\triangle V_0|}{s_0}\le\frac{2|t|}{s_0}.
\]
Since the first absolute moment of the kernel is $O(s_0/U_0)$, pairing with $Qe_{-\xi_0}$ gives \eqref{v42:cutoffaverage}.

Apply \eqref{v42:cutoffaverage} first with $Q=P_0$, $V_0=V$, and $\xi_0=\xi$; recall that $\|P_0\|_\infty\le3$. If the interval $|\,\cdot-\xi|\le2U_0/|V|$ meets no frequency of $P_0$, the cutoff gives zero and hence $|\av{P_0 e_{-\xi}}{V}|\le C/U_0$. Then \eqref{moveup} follows by taking $J$ to be the ancestor of length $\bm\ell$ and $\xi'=\xi$.

Otherwise choose a frequency $\xi'$ of $P_0$ within $2U_0/|V|$ of $\xi$. Only one group can meet this interval, since $H_0>8U_0$. The cutoff centered at $\xi'$, at scale $|V|$ and with $4U_0$ in place of $U_0$, equals one on that entire group and vanishes on all other groups. Denote the resulting polynomial by $Q$. Its supremum is bounded by a fixed multiple of $\|P_0\|_\infty$. The first cutoff, centered at $\xi$, gives the same polynomial when applied to $Q$ or to $P_0$: its support meets no other group, and the second cutoff is identically one on the selected group. Applying \eqref{v42:cutoffaverage} to both functions therefore gives
\begin{equation}\label{v42:groupapprox}
\left|\av{(P_0-Q)e_{-\xi}}{V}\right|\le C/U_0.
\end{equation}
The frequencies of $P_1=e_{-\xi'}Q$ lie within $1/(H_0\bm\ell)$ of zero. It is unchanged by the multiplier $\chi_{\mathrm{cut}}(H_0\bm\ell\,\cdot)$, whose convolution kernel has derivative of $L^1$ norm $C/(H_0\bm\ell)$. Thus the oscillation of $P_1$ on the ancestor $J$ of length $\bm\ell$ is at most $C/H_0$. The cutoff centered at $\xi'$ at scale $\bm\ell$ retains precisely the same group: its plateau contains the group of diameter at most $1/(H_0\bm\ell)$, while its support has radius $2U_0/\bm\ell\le2U_0/|V|<H_0/|V|$, smaller than the separation from every other group. Since
\[
\sup_J|P_1|\le \left|\av{P_1}{J}\right|+\operatorname{osc}_J P_1
\le \left|\av{P_1}{J}\right|+C/H_0,
\]
it follows from \eqref{v42:groupapprox} and \eqref{v42:cutoffaverage} on $J$ that
\begin{equation}\label{v42:moveaverage}
\left|\av{P_0 e_{-\xi}}{V}\right|
\le \sup_J|P_1|+C/U_0
\le \left|\av{P_0 e_{-\xi'}}{J}\right|
+C/H_0+C/U_0.
\end{equation}
Since $|V|\,|\xi'-\xi|\le2U_0$, the uniform approximation of $h_1$ by $P_0$, together with \eqref{v42:moveaverage}, proves \eqref{moveup}.

\subsection{Approximation on a tree of intervals} \label{sec:freq_tree}
We may assume that $\mathcal{A}_{\mathrm{tree}}\neq \emptyset$, so $O\in\mathcal{A}_{\mathrm{tree}}$. Put $\mu_0=20(\ell_0+1)$, $\tau_{\mathrm{fit}}=N_*^{-\mu_0}$ and $\mathcal L=\log(2N_*)$. All constants and fixed powers of $\mathcal L$ in this proof may depend on $\ell_0$. We construct functions on the line with values in $(0,1)$. A function used on an interval and subsequently restricted to its descendants always has the same extension to the line.
\par
We use the   functions  $\Phi_0$ and  $\Psi_0$ defined by 
\[
\Phi_0(\xi)=\frac{e^\xi}{1+e^\xi},\qquad
\Psi_0(u,t)=u\log\frac{u}{t}
+(1-u)\log\frac{1-u}{1-t}
\quad(0\le u\le1,\ 0<t<1),
\]
with $0\log 0=0$. We shall use the following inequality and identity. First,
\begin{equation}\label{klcs}
\Psi_0(u,t)\ge\frac{(u-t)^2}{2(u+t)} .
\end{equation}
Indeed, as a function of $u$ the left-hand side has minimum zero at $u=t$, with vanishing derivative there. At a point $\xi_0$ between $u$ and $t$ its second derivative is $1/\xi_0+1/(1-\xi_0)\ge 1/(u+t)$, so Taylor's formula with Lagrange remainder gives the claim for $0<u<1$; the cases $u=0,1$ follow by continuity. Second, for real $\xi$,
\begin{equation}\label{v42:entropyidentity}
\Psi_0(u,\Phi_0(\xi))=\log(1+e^\xi)-u\xi+u\log u+(1-u)\log(1-u),
\end{equation}
as follows from $\log\Phi_0(\xi)=\xi-\log(1+e^\xi)$ and $\log(1-\Phi_0(\xi))=-\log(1+e^\xi)$.
\par

We now discuss our recursive approximation.  On each construction top $I_{\mathrm{top}}$ (initially $O$), set $L_{\mathrm{fit},0}=\log(c/(2-c))$ and $p_{\mathrm{fit},0}=\Phi_0(L_{\mathrm{fit},0})=c/2$. Proceed recursively through the dyadic descendants in $\mathcal A_{\mathrm{tree}}$, assigning to each interval the approximant obtained on its parent, subject to the stopping conditions below. At $V\in\mathcal{A}_{\mathrm{tree}}$ write the current function as $p_{\mathrm{fit}}=\Phi_0({L_{\mathrm{fit}}})$. As long as
\begin{equation}\label{v42:fitcriterion}
\sup_{\xi\in\R}\big|\av{(g-p_{\mathrm{fit}})e_{-\xi}}{V}\big|>\tau_{\mathrm{fit}}\,  c,
\end{equation}
replace $L_{\mathrm{fit}}$ by $L_{\mathrm{fit}}+a_{\mathrm{step}}u_*$. Here $u_*(x)=\operatorname{Re}(z_* e_{-\xi}(x))$ with $|z_*|=1$ chosen so that $\av{(g-p_{\mathrm{fit}})u_*}{V}>\tau_{\mathrm{fit}} c$, and $a_{\mathrm{step}}=\tau_{\mathrm{fit}} \,c/2$. Since the second derivative of $\xi\mapsto\log(1+e^\xi)$ is at most $1/4$ and its first derivative is $\Phi_0$, identity \eqref{v42:entropyidentity} gives, pointwise,
\begin{equation}\label{v42:entropychange}
\Psi_0(g,\Phi_0({L_{\mathrm{fit}}}+a_{\mathrm{step}}u_*))-\Psi_0(g,\Phi_0({L_{\mathrm{fit}}}))\le -a_{\mathrm{step}}(g-p_{\mathrm{fit}})u_*+a_{\mathrm{step}}^2u_*^2/8 .
\end{equation}
Integrating \eqref{v42:entropychange} over $V$, we see that each change decreases the integral $\int_V\Psi_0(g,p_{\mathrm{fit}}) \, \rd x $ by at least
\begin{equation}\label{v42:entropydecrease}
a_{\mathrm{step}}\tau_{\mathrm{fit}}c|V|-a_{\mathrm{step}}^2|V|/8\ge(\tau_{\mathrm{fit}} \,c)^2|V|/4 .
\end{equation} 
Since the integral is nonnegative, there are finitely many changes on $V$. The resulting approximant satisfies
\begin{equation}\label{fit}
\sup_{\xi\in\R}\big|\av{(g-p_{\mathrm{fit}})e_{-\xi}}{V}\big|\le\tau_{\mathrm{fit}} \, c,
\qquad \av{p_{\mathrm{fit}}}{V}\le 2c .
\end{equation}
The second assertion follows from the first with $\xi=0$, since $\av{g}{V}\le c$ and $\tau_{\mathrm{fit}}\le1$. If the approximant changes on $V$ and neither stopping condition below applies, we record only the final function on $V$, assigning it the next index on the chain, starting at one. Thus $p_{\mathrm{fit},j}$ on a chain denotes the function at the $j$-th recording, and between recordings it is kept unchanged.
\par
We now introduce stopping conditions. Before working on a proper subinterval $V$ of the top, stop if the average on $V$ of any function recorded on the chain, including $p_{\mathrm{fit},0}$, exceeds $G_0 c$, where $G_0=C_{\ell_0}\mathcal L^6$ will be fixed below. Also stop if the total number of individual changes on the chain, including those needed to finish $V$, would exceed $N_*^{\epsilon_0}$. For the second rule, we determine this number by completing the approximation on $V$ provisionally. In either case terminate the current construction on $V$ and initiate a new construction there with $p_{\mathrm{fit},0}$; the interval $V$ then becomes the top of a new construction. We now show that $\epsilon_0$ and $C_{\ell_0}$ can be chosen so that the total length of the stopping intervals of both kinds in the construction with top $I_{\mathrm{top}}$ is at most $|I_{\mathrm{top}}|/2$.
\par
Let $n_{\mathrm{updates},V}$ be the number of changes on $V$, counting also the provisional ones. Summing the decreases in \eqref{v42:entropydecrease} over the construction gives
\begin{equation}\label{updatecost}
(\tau_{\mathrm{fit}} \, c)^2\sum_V n_{\mathrm{updates},V}|V|
\le4\int_{I_{\mathrm{top}}}\Psi_0(g,p_{\mathrm{fit},0})\, \rd x\le C_{\ell_0}\,  c\, \mathcal L\,
 |I_{\mathrm{top}}| .
\end{equation}
To justify the telescoping sum, terminate the current construction at its first stopping intervals and include missing children as terminal intervals with the inherited approximant. At a stopping interval of the first kind, use the inherited function in the sum. At one of the second kind, use the provisional approximant. The terminal intervals partition the top. For the last inequality in \eqref{updatecost}, use $\Psi_0(u,c/2)\le u\log(2/c)+c$, $\av{g}{I_{\mathrm{top}}}\le c$, and $c\ge N_*^{-\ell_0}$.

Write $p_V^-$ and $p_V^+$ for the functions before and after the changes on $V$, including provisional changes. At a stopping interval of the first kind set $p_V^+=p_V^-$. For each $V\ne I_{\mathrm{top}}$ in this construction we have $p_V^-=p_{\widehat V}^+$, where $\widehat V$ is the dyadic parent of $V$. Thus
\begin{equation}\label{v42:telescoping}
\sum_V\int_V \big[\Psi_0(g,p_V^-)-\Psi_0(g,p_V^+)\big]\, \rd x
=\int_{I_{\mathrm{top}}}\Psi_0(g,p_{\mathrm{fit},0})\, \rd x-\sum_{V\text{ terminal}}\int_V\Psi_0(g,p_V^+)\, \rd x.
\end{equation}
The terminal integrals in \eqref{v42:telescoping} are nonnegative, which justifies the first inequality in \eqref{updatecost}. The procedure terminates since the tree is finite and each new top is a proper subinterval of the preceding top. At each stopping interval of the second kind, the total number of changes on its chain, including the provisional changes, exceeds $N_*^{\epsilon_0}$. Within this construction the stopping intervals contained in any interval on which a change occurs are pairwise disjoint, so the sum of their lengths is at most the length of that interval. 
It follows that
\begin{equation}\label{v42:secondstops}
\sum_{V\text{ second-rule stop}}|V|\le N_*^{-\epsilon_0}\sum_V n_{\mathrm{updates},V}|V|\le C_{\ell_0}\mathcal L\,N_*^{-\epsilon_0}\tau_{\mathrm{fit}}^{-2}c^{-1}|I_{\mathrm{top}}| ,
\end{equation}
where the last inequality follows from \eqref{updatecost}. As $\tau_{\mathrm{fit}}^{-2}/c\le N_*^{2\mu_0+\ell_0}$, we may choose $\epsilon_0=\epsilon_0(\ell_0)$ so large that these intervals have total length at most $|I_{\mathrm{top}}|/4$. Increasing $\epsilon_0$ if necessary also bounds the number of changes at the top itself by $N_*^{\epsilon_0}$, using \eqref{updatecost} with the term $V=I_{\mathrm{top}}$. Thus every completed approximant in this construction uses at most $N_*^{\epsilon_0}$ individual changes.
\par
For each dyadic interval $[i,j)$ of indices, with $j-i=2^{l}$, $l\ge0$, and $i$ a nonnegative multiple of $2^l$, use the dyadic spatial intervals $Y$ where the $j$-th recording takes place. For each such $Y$ form
\begin{equation}\label{pieces}
h_{1,Y}=p_{\mathrm{fit},j}-p_{\mathrm{fit},i},\qquad h_{2,Y}=p_{\mathrm{fit},j}+p_{\mathrm{fit},i},\qquad {X_{0,Y}}=|h_{1,Y}|^2/h_{2,Y} .
\end{equation}
Here the subscript $Y$ also carries $[i,j)$, so an interval can occur more than once. We use $p_{\mathrm{fit},i}$ from the chain leading to $Y$, including all changes through the $i$-th recording, and completed recordings only. For each fixed $l$,
\begin{equation}\label{Dcost}
\sum_Y\int_Y {X_{0,Y}}\, \rd x\le C_{\ell_0} \, c\, \mathcal L \, |I_{\mathrm{top}}|.
\end{equation}
In fact, writing $p_{\mathrm{fit},i}=\Phi_0({L_{\mathrm{fit},i}})$ and $p_{\mathrm{fit},j}=\Phi_0({L_{\mathrm{fit},j}})$, we obtain from \eqref{v42:entropyidentity}
\begin{equation}\label{v42:entropyblock}
\Psi_0(g,p_{\mathrm{fit},i})-\Psi_0(g,p_{\mathrm{fit},j})
=\Psi_0(p_{\mathrm{fit},j},p_{\mathrm{fit},i})+(g-p_{\mathrm{fit},j})({L_{\mathrm{fit},j}}-{L_{\mathrm{fit},i}}).
\end{equation}
Indeed, both sides equal $\log(1+e^{{L_{\mathrm{fit},i}}})-\log(1+e^{{L_{\mathrm{fit},j}}})-g({L_{\mathrm{fit},i}}-{L_{\mathrm{fit},j}})$, as one sees using 
$$
p_{\mathrm{fit},j}\log p_{\mathrm{fit},j}+(1-p_{\mathrm{fit},j})\log(1-p_{\mathrm{fit},j})=p_{\mathrm{fit},j}{L_{\mathrm{fit},j}}-\log(1+e^{{L_{\mathrm{fit},j}}}) . $$
By \eqref{fit}, the absolute value of the integral over $Y$ of the last term in \eqref{v42:entropyblock} is bounded by $a_{\mathrm{step}}\tau_{\mathrm{fit}}\, c\, |Y|$ times the number of individual changes between recordings $i$ and $j$. Indeed, $L_{\mathrm{fit},j}-L_{\mathrm{fit},i}$ is a sum of terms of the form $a_{\mathrm{step}}\operatorname{Re}(z_*e_{-\xi})$.

Fix $l$. At each point of the top the completed index blocks of length $2^l$ are consecutive, beginning at zero. The differences on the left of \eqref{v42:entropyblock} therefore telescope pointwise to a quantity bounded above by $\Psi_0(g,p_{\mathrm{fit},0})$. For an individual change at $V$, the spatial intervals at which its block is completed are pairwise disjoint subsets of $V$, since a recording index occurs at most once on each chain. Thus the sum of the integrated error terms is bounded by
\begin{equation}\label{v42:blockerror}
a_{\mathrm{step}}\, \tau_{\mathrm{fit}}\, c\, \sum_V n_{\mathrm{updates},V}|V|.
\end{equation}
Combining \eqref{v42:entropyblock} and \eqref{v42:blockerror}, and using $X_{0,Y}\le 2\Psi_0(p_{\mathrm{fit},j},p_{\mathrm{fit},i})$ from \eqref{klcs}, and then \eqref{updatecost}, proves \eqref{Dcost}. The number of possible block lengths is at most $C_{\ell_0}\mathcal L$, since the recording indices are bounded by $N_*^{\epsilon_0}$.

\par
We now consider a stopping interval $V$ of the first kind. Some previously recorded function $p_{\mathrm{fit},i}$ has average greater than $G_0 c$ on $V$, whereas the most recent one, $p_{\mathrm{fit},j}$, has average at most $4c$ by \eqref{fit} on the parent. Thus $i<j$ if $G_0\ge8$. All earlier recorded functions have average at most $G_0c$ on the parent by the first rule; any function newly recorded at the parent has average at most $2c$ there by \eqref{fit}. Nonnegativity and $|\widehat V|=2|V|$ give the bound $2G_0\, c$ on $V$ for all these functions, provided $G_0\ge2$.

Decompose $[i,j)$ into maximal dyadic intervals. There are at most two maximal dyadic intervals of each length. In fact, the dyadic parent of each such interval cannot be contained in the index interval and must cross one of its two endpoints; at a fixed length there is at most one such parent per endpoint, and at most one maximal child per parent. Thus there are at most $C'_{\ell_0}\mathcal L$ in all. The difference $p_{\mathrm{fit},j}-p_{\mathrm{fit},i}$ is the sum of the corresponding $h_{1,Y}$, with $Y\supseteq V$. For one of them $\av{|h_{1,Y}|}{V}\ge G_0 \,c/(2C_{\ell_0}'\mathcal L)$ if $G_0\ge8$. Since $\av{h_{2,Y}}{V}\le\, 4\, G_0\, c$, the Cauchy--Schwarz inequality gives $\av{{X_{0,Y}}}{V}\ge G_0 c/(16\,(C_{\ell_0}')^2\mathcal L^2)$. These stopping intervals are disjoint, and $\int_Y{X_{0,Y}}\, \rd x$ dominates the sum of $\int_V{X_{0,Y}}\, \rd x$ over the stopping intervals $V\subseteq Y$.
Choose one such block for each stopping interval. Summation over the disjoint stopping intervals, followed by summation over the blocks, yields
\begin{equation}\label{v42:firststops}
\frac{G_0c}{16(C'_{\ell_0})^2\mathcal L^2}\sum_{V\text{ first-rule stop}}|V|
\le\sum_l\sum_Y\int_Y X_{0,Y}(x)\, \rd x
\le C_{\ell_0}\, c\, \mathcal L^2|I_{\mathrm{top}}|.
\end{equation} 
The last inequality in \eqref{v42:firststops} follows by summing \eqref{Dcost} over $l$. Dividing by the coefficient of the sum on the left of \eqref{v42:firststops}, we see that the total length of these intervals is at most $C\mathcal L^4|I_{\mathrm{top}}|/G_0$, which is at most $|I_{\mathrm{top}}|/4$ upon choosing $C_{\ell_0}$ in $G_0$ sufficiently large.
\par
The two stopping estimates give a total length at most half the top length at each construction. Summing the resulting geometric series, it follows that the sum of $|I_{\mathrm{top}}|$ over all the constructions is at most $2|O|$. Include also $Y=I_{\mathrm{top}}$, $h_{1,Y}=h_{2,Y}=p_{\mathrm{fit},0}$ in each construction. We have proved
\begin{equation}\label{piecesum}
\sum_Y\int_Y {X_{0,Y}}\, \rd x\le C_{\ell_0} \, c\, \mathcal L^2 |O|,\qquad
\sum_Y |Y|\le C_{\ell_0}N_*^{\epsilon_0}\mathcal L |O|.
\end{equation}
For the second estimate, at each point there are at most $N_*^{\epsilon_0}$ completed recordings per construction, each associated with at most $C_{\ell_0}\mathcal L$ dyadic index blocks. Integrate this count and use the bound for the sum of top lengths. On every $V\in\mathcal{A}_{\mathrm{tree}}$ the final function in \eqref{fit} is the sum of $p_{\mathrm{fit},0}$ and at most $C_{\ell_0}\mathcal L$ differences in \eqref{pieces}, by decomposing $[0,j)$ into maximal dyadic intervals, where $j$ is the last recording index on $V$. For every $Y$ used in this sum,
\begin{equation}\label{historical}
\av{h_{2,Y}}{J}\le 2\, G_0 \, c\qquad(V\subseteq J\subseteq Y,\ J\text{ dyadic}).
\end{equation}
For a given $V$, use only the construction starting at the last restart on the chain leading to $V$ (including $V$ itself if it is a restart). Its recording indices start again at zero; only completed recordings of that construction are used in the decomposition of $[0,j)$. In particular, every recording interval $Y$ used for $V$ lies between this top and $V$. There is no intervening restart between $Y$ and $V$. For a difference in \eqref{pieces}, both summands of $h_{2,Y}$ have been recorded by the time the approximation on $Y$ is completed. Thus the first rule bounds their averages by $G_0\, c$ on every dyadic interval $J$ with $V\subseteq J\subsetneq Y$. On $Y$ itself, the final function has average at most $2c$ by \eqref{fit} and the other has average at most $G_0 c$. For the initial term, \eqref{historical} follows from $h_{2,Y}=c/2$.
\par

\subsection{Proof of Proposition~\ref{prop:freq}} \label{sec:freq_proof}
\par
Every $h_{1,Y}$ has the uniform polynomial approximation required in \eqref{integercomb}. Here is a one-variable construction. Each recorded function is $p_{\mathrm{fit},i}=\Phi_0({L_{\mathrm{fit},i}})$, where ${L_{\mathrm{fit},i}}$ is the constant $\log(c/(2-c))$ plus at most $N_*^{\epsilon_0}$ terms $a_{\mathrm{step}}\operatorname{Re}(z_* e_{-\xi})$. Hence $|{L_{\mathrm{fit},i}}|\le R_0$ on the line for $R_0=N_*^{\epsilon_0+\ell_0+3}$.
Set $H(t)=\Phi_0(2R_0t-R_0)$ on $[0,1]$. Its Lipschitz constant is at most $R_0/2$. The degree-$m$ Bernstein polynomial
\[
B_mH(t)=\sum_{j=0}^mH(j/m)\binom mj t^j(1-t)^{m-j}
\]
satisfies
\begin{equation}\label{v42:bernsteinerror}
\|B_mH-H\|_\infty\le\frac{R_0}{4\sqrt m}.
\end{equation}
Indeed, if $X$ has binomial distribution with parameters $m,t$, the difference is at most
$$
(R_0/2)\mathbb E|X/m-t|\le(R_0/2)\sqrt{t(1-t)/m}.
$$
By \eqref{v42:bernsteinerror}, choose $m\ge R_0^2\, N_*^{2\mu_0+12}$, with $m$ bounded by a fixed power of $N_*$. Then
\[
P_i(x)=B_mH\left(\frac{{L_{\mathrm{fit},i}}(x)+R_0}{2R_0}\right)
\]
approximates $p_{\mathrm{fit},i}$ uniformly with error at most $N_*^{-\mu_0-6}/4$. It is a polynomial of degree at most $m$ in the original characters and their complex conjugates. Its frequencies are therefore integer combinations of the at most $N_*^{\epsilon_0}$ frequencies used in ${L_{\mathrm{fit},i}}$, with each coefficient bounded by $m$. Differences $P_j-P_i$, and the constant starting function, give \eqref{integercomb} for every $h_{1,Y}$, with $\beta_0$ depending only on $\ell_0$.
\par
{Here $Y$ is a spatial recording interval, with its associated index block $[i,j)$ (or a construction top for the starting function). The functions $h_{1,Y},h_{2,Y}$ are the difference and sum in \eqref{pieces}, with the separate top convention stated above.}
\par
For each $Y$ use the list $\mathcal H_Y$ from \eqref{moveup}, which contains $|Y|$. {Apply Lemma~\ref{lem:mart} with $N_1=N_*$, the functions $h_{1,Y},h_{2,Y}$, exponent $\sigma_\star=\sigma/4$, and an integer $A_*$ chosen below. The grid in the lemma is the grid of the tree $\mathcal A_{\mathrm{tree}}$.} Take $A_*$ large enough in terms of $\ell_0$ to dominate the list cardinality and both frequency displacements in \eqref{freq} and \eqref{moveup}, in the sense that their sum in units of $1/k$ is at most $N_*^{A_*}$. Take also $A_*\ge 2\mu_0+2\epsilon_0+10$. For \eqref{serieshyp} we now fix an even integer $q=q(\ell_0,\sigma)\ge q_0(A_*,\sigma_\star)$. Let $\bm{Z}_Y(D)$ be the numbers given by Lemma~\ref{lem:mart}. By \eqref{martint} and \eqref{piecesum},
\begin{equation}\label{Zall}
\sum_Y\int_Y\sup_{x\in D\subseteq Y}\bm{Z}_Y(D)\, \rd x
\le C_{\ell_0} \, c\, \mathcal L^3 |O|,
\end{equation}
where we also used $N_*^{-A_*}\sum_Y|Y|\le C_{\ell_0}c|O|$, which follows from \eqref{piecesum} and $c\ge N_*^{-\ell_0}$.
\par
{Recall from Proposition~\ref{prop:freq} that $k=|K|$, $w_{K,n}=|\av{\Upsilon_K e_{-n/k}}{K}|^2$, and $\mu_K=\av{|\Upsilon_K|}{K}$. The testing intervals in \eqref{freq} may vary with $n$.}
\par
Fix $K$ for which the supremum in \eqref{freq} is not empty. Let $\mathcal F\subset\Z$ be finite. For each $n\in\mathcal F$ choose an interval $V_n$ and a frequency $\xi_n$ as in \eqref{freq}. Use \eqref{fit} on each $V_n$, and apply the Cauchy--Schwarz inequality to the at most $C_{\ell_0}\mathcal L$ summands of its approximating function. For a fixed summand $h_{1,Y}$, let $\mathcal N_Y$ be the set of $n\in\mathcal F$ for which it occurs and set the weights outside $\mathcal N_Y$ equal to zero. The bound \eqref{serieshyp} persists under this restriction. Indeed, since $q$ is even,
\[
\Big|\sum_n w_{K,n}e_n\Big|^q
=\Big(\sum_n w_{K,n}e_n\Big)^{q/2}
 \Big(\sum_n w_{K,n}e_{-n}\Big)^{q/2}.
\]
Integrating over $\mathbb T$ gives a sum of nonnegative products of weights, which can only decrease under the restriction. Here the expansion is justified since the weights are summable by Parseval's identity.

If $\mathcal N_Y$ is nonempty, the corresponding $V_n$ are nested, since they are dyadic and contain $K$. Their smallest member $D$ belongs to $\mathcal A_{\mathrm{tree}}$. Applying \eqref{moveup} to each pair $(V_n,\xi_n)$, we obtain an ancestor $J_n$ and a frequency $\xi_n'$ with $K\subseteq D\subseteq V_n\subseteq J_n\subseteq Y$, $|J_n|\in\mathcal H_Y$, and
\begin{equation}\label{v42:displacement}
k|\xi_n'-\xi_n|\le |V_n|\,|\xi_n'-\xi_n|
\le N_*^{C_{\beta_0,\mu_0}},
\end{equation}
hence
\begin{equation}\label{v42:combineddisplacement}
|k\xi_n'-n|\le N_*^{\ell_0}+N_*^{C_{\beta_0,\mu_0}}\le N_*^{A_*}
\end{equation}
by taking $A_*\ge1+\max(\ell_0,C_{\beta_0,\mu_0})$, in addition to the preceding requirements. Since the recorded functions take values in $(0,1)$, we have $|h_{1,Y}|\le h_{2,Y}\le2$. Moreover, $|J_n|\ge k$, and \eqref{historical} gives $\av{h_{2,Y}}{J_n}\le 2G_0c$. We may therefore apply \eqref{martineq} with the restricted weights and $\beta_\star=\min(2,2G_0c)$. The length $\bm\ell=\min\{r\in\mathcal H_Y:r\ge k\}$ used in the proof of Lemma~\ref{lem:mart} is independent of $n$.
\par
Put
\begin{equation}\label{v42:Zdefinition}
\bm{Z}_Y[K]=\sup\{\bm{Z}_Y(V): K\subseteq V\subseteq Y,\ V\in\mathcal{A}_{\mathrm{tree}}\}.
\end{equation}
Since $\sum_n w_{K,n}\le\mu_K$ by Parseval's identity, we obtain
\begin{equation}\label{testK}
\sum_{n\in\mathcal F} w_{K,n}\big|\av{g e_{-\xi_n}}{V_n}\big|^2
\le C_{\ell_0,\sigma}\mathcal L^{C_{\ell_0}}
\Big(N_*^{-2\mu_0}\mu_K+
c\,N_*^{\sigma/4}\, v\, \mu_K\sum_Y \bm{Z}_Y[K]\Big).
\end{equation}
Indeed, for each $Y$ with $\mathcal N_Y\ne\emptyset$ we have
\begin{align}\label{v42:blockfourier}
\sum_{n\in\mathcal N_Y}w_{K,n}
\big|\av{h_{1,Y} e_{-\xi_n}}{V_n}\big|^2
&\le C_{\ell_0,\sigma} G_0 c\,N_*^{\sigma/4} v\mu_K \bm{Z}_Y[K]
+ C_{\ell_0}N_*^{-2\mu_0}\sum_{n\in\mathcal N_Y} w_{K,n}.
\end{align}
The error in \eqref{v42:blockfourier} comes from the approximation in \eqref{moveup}. We also used the bound $\Sigma_q\le C_qv\mu_K$ and $\bm{Z}_Y(D)\le\bm{Z}_Y[K]$, since $D\in\mathcal{A}_{\mathrm{tree}}$ contains $K$. In summing \eqref{v42:blockfourier} over $Y$ to obtain \eqref{testK}, we used $\sum_Y\sum_{n\in\mathcal N_Y}w_{K,n}\le C_{\ell_0}\mathcal L\mu_K$, and the error $(\tau_{\mathrm{fit}}c)^2\mu_K$ from \eqref{fit} is absorbed in the first term. Taking the supremum separately for each $n\in\mathcal F$ and letting $\mathcal F$ increase to $\Z$, we obtain the same bound for the full sum of suprema by monotone convergence.
\par
{Discard any $K$ not contained in at least one interval of $\mathcal A_{\mathrm{tree}}$, since all of its testing suprema vanish. In particular the remaining $K$ are contained in $O$.} Finally, for every $Y$, we obtain 
\begin{equation}\label{v42:densityZ}
 \sum_K k\,\mu_K \bm{Z}_Y[K]\le d\int_Y\sup_{x\in D\subseteq Y}\bm{Z}_Y(D)\, \rd x .
\end{equation}
Indeed, at height $\vartheta>0$ the intervals $K$ on the left with $\bm{Z}_Y[K]>\vartheta$ lie in maximal, mutually disjoint $V\in\mathcal{A}_{\mathrm{tree}}$ inside $Y$ with $\bm{Z}_Y(V)>\vartheta$. On each such $V$ the sum of $k\mu_K$ over $K\subseteq V$ is at most $\int_V\chi_F\, \rd x\le d|V|$, since $\sum_K|\Upsilon_K|\leq\chi_F$. The union of these $V$ is contained in the set where $\sup_{x\in D\subseteq Y}\bm{Z}_Y(D)>\vartheta$. Integrating in $\vartheta$ gives \eqref{v42:densityZ}. Using also $\sum_{K\subseteq O} k\mu_K\le d|O|$, multiply \eqref{testK} by $k$ and sum over $K$. Applying \eqref{v42:densityZ} to each $Y$ and then \eqref{Zall} gives
\begin{equation}\label{v42:finalfreq}
 C_{\ell_0,\sigma}\mathcal L^{C_{\ell_0}}d|O|
 \big(N_*^{-2\mu_0}+c^2 N_*^{\sigma/4}v\mathcal L^3\big)
\end{equation}
as an upper bound for the left side of \eqref{freq}. This proves \eqref{freq}, since $c^2v\ge N_*^{-2\ell_0-1}\geq N_*^{-2\mu_0}$ and any fixed power of $\mathcal L$ is bounded by $C_{\ell_0,\sigma}N_*^{\sigma/2}$.
\hfill$\square$

\endgroup

\begingroup
\section{Wave packets and a summation lemma}\label{sec:packets}
{Recall that $\mathcal B$ is the finite spatial tree with top $I$, and that $\Lambda_J$ is the localized trilinear form defined in \eqref{lambda}.}
\par

We reduce the localized forms to wave packets and prove one size--energy estimate. The estimate allows the function in each slot to depend on a label assigned to the packet; its interpolation parameter will be chosen differently for the crude and localized bounds. The tree summation itself goes back to \cite{lacey1997p, lacey1999calderon}; see also \cite{muscalu2013classical, muscalu2002multi, thiele2006wave}.
\par

\subsection{The wave packet forms} \label{sec:packets_forms}
\par
Write $\kappa_1=\kappa_2=1$ and $\kappa_3=-2$. In each form a wave packet index $P$ consists of a dyadic interval $J\in\mathcal B$ and an integer $n$. Write $J_P=J$ and $s_P=|J|$. For a fixed integer $m$ satisfying $0.49\le|10^{-5} m|\le2.01$, set
\begin{equation}\label{centers}
(\zeta_{P,1},\zeta_{P,2},\zeta_{P,3})
=\frac{10^{-5}}{s_P}\Big(n,\ n+m,\ n+\frac{m}{2}\Big).
\end{equation}
The three wave packets $\phi_{P,i}$ have Fourier supports in
\[
\Big\{\xi\in\R:\Big|\frac{\xi}{\kappa_i}-\zeta_{P,i}\Big|\le\frac{10\cdot10^{-5}}{s_P}\Big\}
\]
and, for every integer $j\ge0$ and any $N$ needed below, satisfy
\begin{equation}\label{packet}
\Big|\Big(\frac{\rd}{\rd x}\Big)^j
\Big(e_{-\kappa_i\zeta_{P,i}}(x)\,\phi_{P,i}(x)\Big)\Big|
\le C_{N,j}\, s_P^{-1/2-j}\,\bm{w}_{J_P,N}(x).
\end{equation}
We split the packets into finitely many classes so that, within a class, distinct lengths have ratio at least $2^{12}$, and distinct integers $n$ at the same length differ by at least $100/10^{-5}$. This is possible with $12\lceil100/10^{-5}\rceil$ classes. All constants in this section may depend on finitely many of the constants in \eqref{packet}.
\par
To see the reduction, use Fourier inversion in \eqref{lambda}. We first note that
\begin{equation}\label{v42:packetfourier}
\int\rho_J(x)e_{\xi_1+\xi_2+\xi_3}(x)\, \rd x=s\,e_{\xi_1+\xi_2+\xi_3}(o_J)\,\widehat\rho(-s(\xi_1+\xi_2+\xi_3)).
\end{equation}
By \eqref{v42:packetfourier}, the form $\Lambda_J(f,g,h)$ equals the integral of $\widehat f(\xi_1)\widehat g(\xi_2)\widehat h(\xi_3)$ against
\begin{equation}\label{v42:packetsymbol}
s\,e_{o_J}(\xi_1+\xi_2+\xi_3)\,
\widehat\rho\big(-s(\xi_1+\xi_2+\xi_3)\big)\,
\widehat\psi\big(s(\xi_1-\xi_2)\big),\qquad s=|J| .
\end{equation}
Insert a smooth partition of unity in each of $s\xi_1$ and $s\xi_2$ by translates, with step $10^{-5}$, of a function supported in $[-10^{-5},10^{-5}]$. For pieces centered at $10^{-5} n$ and $10^{-5}(n+m)$, the inclusion $\supp\widehat\psi\subseteq\{u:1/2\le|u|\le2\}$ implies $0.49\le|10^{-5}m|\le2.01$, and the support of $\widehat\rho$ forces $|s\xi_3+10^{-5}(2n+m)|\le3\cdot10^{-5}$. Factoring out $s\,e_{o_J}(\xi_1+\xi_2+\xi_3)$, we write the remaining smooth factor, including the two cutoffs, in the coordinates $s(\xi_i-\kappa_i\zeta_{P,i})$, $i=1,2,3$. In these coordinates it is independent of $J$ and $n$ and supported in $[-3\cdot10^{-5},3\cdot10^{-5}]^3$. Expand it in a Fourier series on $[-5\cdot10^{-5},5\cdot10^{-5}]^3$, multiplying each factor by a smooth cutoff equal to one on $[-3\cdot10^{-5},3\cdot10^{-5}]$ and supported in $(-5\cdot10^{-5},5\cdot10^{-5})$. The coefficients decrease faster than any power of the three Fourier indices. The conjugates of the individual factors, including the phases $e_{o_J}(\xi_i)$ and a factor $s^{1/2}$ in each slot before conjugation, give the Fourier transforms of packets as in \eqref{packet}. Their constants grow at most polynomially in the Fourier indices for each fixed $N,j$, by integration by parts. With $\langle F,\phi\rangle=\int F\overline\phi\, \rd x$, the resulting terms therefore have the form
\begin{equation}\label{v42:packetform}
\sum_{P}s_P^{-1/2}\prod_{i=1}^3
\big\langle F_{i,P},\phi_{P,i}\big\rangle .
\end{equation}
In \eqref{v42:packetform}, the factor $s^{-1/2}$ comes from $s=s^{-1/2}(s^{1/2})^3$. In this reduction the entries $F_{i,P}$ may depend on $J$ and are independent of $n$. We may first take finite collections. For fixed $J$ the sum of the absolute values of the products over $n$ converges, by the Cauchy--Schwarz inequality in two slots, boundedness in the third, and bounded overlap of the frequency intervals in each slot. This also justifies the reduction for $L^2$ entries by approximation.

To sum the Fourier series, fix the parameters of the eventual estimate, including $\Theta,\sigma,B_*$ when applicable. Only finitely many pairs $(N,j)$ in \eqref{packet} are needed: the tree argument uses fixed decay orders, the estimates of Section~\ref{sec:project_localized} use decay and derivative orders determined by $\Theta,\sigma$, and the crude estimate uses a decay order that may also depend on $B_*$. Take an integer $M$ large enough that all these pairs satisfy $N,j\le M$.

For a Fourier index $\mathbf a\in\Z^3$, let $A_i(\mathbf a)\ge1$ be the maximum of one and the constants in \eqref{packet} for these pairs in slot $i$, uniformly in $P$ in the corresponding class. Integration by parts in the fixed compact frequency cutoffs gives $A_i(\mathbf a)\le C_M(1+|\mathbf a|)^{D_M}$ for some finite $D_M$. Indeed, differentiating the Fourier character introduces only powers of its index, and multiplication by a power of the spatial variable is obtained by differentiating the frequency factor. Normalize each packet in slot $i$ by $A_i(\mathbf a)$. The support conditions are unchanged, and all the required packet constants of the normalized families are at most one. Apply the estimates below to those normalized families and restore the factor $\prod_{i=1}^3 A_i(\mathbf a)$ by homogeneity in the packets (this applies also to estimates with the absolute values of their coefficients). If $b_{\mathbf a}$ denotes the Fourier coefficient of the smooth factor, then $|b_{\mathbf a}|\le C_L(1+|\mathbf a|)^{-L}$ for every $L$. Taking $L>3D_M+3$ gives
\begin{equation}\label{v42:packetseries}
\sum_{\mathbf a\in\Z^3}|b_{\mathbf a}|\prod_{i=1}^3 A_i(\mathbf a)<\infty.
\end{equation}
The sum in \eqref{v42:packetseries} is uniform in the finite collection of packets and in the truncations. The orders $M,D_M,L$ may depend on the fixed parameters but not on the truncations or on $N_*$. In particular, this summation introduces no additional power of $N_*$.
\par

\subsection{Trees} \label{sec:packets_trees}
\par
In a fixed class, a wave packet tree with data $(T,\beta)$, where $T\subseteq I$ is dyadic and $\beta\in\R$, consists of indices satisfying
\begin{equation}\label{tree}
J_P\subseteq T,\qquad
|\zeta_{P,i}-\beta|\le8/s_P\quad(1\le i\le3).
\end{equation}
 For a slot $i\in\{1,2,3\}$ and a sign $\nu\in\{-1,1\}$, its corresponding lacunary part is the subset of the tree satisfying in addition 
\begin{equation}\label{lac}
\nu(\zeta_{P,i}-\beta)\ge 0.06/s_P .
\end{equation}
A tree has at most one index over each $J$, because distinct integers $n$ at the same length give centers differing by at least $100/s_P$. For each index at least two of the slots satisfy \eqref{lac} with suitable signs. Indeed, by \eqref{centers} the three numbers $s_P\zeta_{P,i}$ are spaced by $|10^{-5}m|/2\ge0.245$, so at most one of them lies within $0.06$ of $s_P\beta$. For coefficients $\theta_{P,i}$ on a finite collection $\mathcal P$ we define the sizes
\begin{equation}\label{v42:sizes}
\mathscr S_i=\sup_{T,\beta,\nu}
\Big(\frac1{|T|}\sum_{\substack{P\in\mathcal P\\
\eqref{tree},\,\eqref{lac}}}|\theta_{P,i}|^2\Big)^{1/2}.
\end{equation}
In particular $|\theta_{P,i}|\le \mathscr S_i\sqrt{s_P}$. To see this, take $T=J_P$ and $\beta=\zeta_{P,i}\mp1/s_P$: then $P$ satisfies \eqref{lac} with $\nu=\pm1$ and \eqref{tree}, because $|\zeta_{P,i'}-\beta|\le 2.01/s_P+1/s_P$ for every $i'$.
\par
For fixed $i$ and any function $G\in L^2$, on a part of a tree lacunary in slot $i$ we have
\begin{equation}\label{bessel}
\sum_{P}\big|\langle G,\phi_{P,i}\rangle\big|^2\le C\|G\|_2^2 .
\end{equation}
Indeed, by \eqref{tree} and \eqref{lac} the frequency support of $\phi_{P,i}$ lies in the set
\[
\Big\{\xi\in\R:\Big|\frac{\xi}{\kappa_i}-\beta\Big|\in\Big[\frac{0.0599}{s_P},\frac{8.0001}{s_P}\Big]\Big\},
\]
so the frequency supports for distinct lengths are disjoint by the separation of scales. At one length the Gram matrix has bounded absolute row sums by \eqref{packet}, since the spatial intervals are disjoint, and Schur's test applies. The same proof works for any subcollection.

\begin{lemma}\label{forest}
Suppose that, for each $i$, we have a family of functions $F_{i,\bm{a}}\in L^2$ indexed by labels $\bm{a}$, and for each $P$ an arbitrary choice of a label $\bm{a}_i(P)$. Let
\[
\theta_{P,i}=\big\langle F_{i,\bm{a}_i(P)},\phi_{P,i}\big\rangle,\qquad
\mathscr E_i^2=\sum_{\bm{a}}\|F_{i,\bm{a}}\|_2^2 .
\]
For every $0<\lambda_0<1$ and every permutation $(i,j,l)$ of $(1,2,3)$,
\begin{equation}\label{forestineq}
\sum_{P\in\mathcal P}s_P^{-1/2}\prod_{i'=1}^3|\theta_{P,i'}|
\le C_{\lambda_0}\,
\mathscr S_i^{1-\lambda_0}\mathscr E_i^{\lambda_0}
\mathscr S_j^{\lambda_0}\mathscr E_j^{1-\lambda_0}\mathscr E_l.
\end{equation}
The same inequality holds with arbitrary positive upper bounds for the sizes and energies. In particular, $\lambda_0=1/2$ gives
\[
\sum_{P\in\mathcal P}s_P^{-1/2}\prod_{i'=1}^3|\theta_{P,i'}|
\le C\mathscr E_3
\sqrt{\mathscr S_1\mathscr E_1\mathscr S_2\mathscr E_2}.
\]
\end{lemma}

\begin{proof}
If any size or energy is zero, the estimate is immediate. We may therefore assume that all sizes and energies are positive and finite. For any tree the sum on the left restricted to the tree is at most $C|T|\prod_i \mathscr S_i$, using the sizes of the collection under consideration. Indeed, split the tree according to a pair $(i,i')$ of lacunary slots and their signs, use the individual coefficient bound $|\theta_{P,i''}|\le\mathscr S_{i''}\sqrt{s_P}$ for the third slot $i''$, and apply the Cauchy--Schwarz inequality to the pair to obtain
\begin{equation}\label{v42:treebound}
\sum_P s_P^{-1/2}|\theta_{P,i}||\theta_{P,i'}|\,\mathscr S_{i''}\sqrt{s_P}\le\mathscr S_{i''}\Big(\sum_P|\theta_{P,i}|^2\Big)^{1/2}\Big(\sum_P|\theta_{P,i'}|^2\Big)^{1/2}\le|T|\,\mathscr S_1\mathscr S_2\mathscr S_3 .
\end{equation}
\par
\emph{The selection of trees.} We reduce the sizes successively from $2\lambda \mathscr E_i$ to $\lambda \mathscr E_i$, for decreasing dyadic $\lambda$, starting above all the ratios $\mathscr S_i/\mathscr E_i$. At a fixed step process the three slots and the two signs in a fixed order. For fixed $i,\nu$ select data $(T,\beta)$ for which the sum of $|\theta_{P,i}|^2$ over the remaining indices satisfying \eqref{tree} and \eqref{lac} exceeds $\lambda^2 \mathscr E_i^2|T|$. Among all such data choose one with the largest possible $\nu\beta$, and remove the entire remaining tree \eqref{tree}. Repeat until no such selection is possible. The extremum exists, since the collection is finite, there are only finitely many possible $T$, and the conditions on $\beta$ for any qualifying subcollection are closed and bounded. Subsequent removals cannot increase a size.
\par
We prove, for this fixed step, slot and sign, that the selected top intervals, counted with repetitions, satisfy
\begin{equation}\label{toplengths}
\sum_T|T|\le C\lambda^{-2}.
\end{equation}
Let $\mathcal P_*$ be the union of the selected lacunary parts and let $T(P)$ denote the top at which $P\in\mathcal P_*$ was selected. Write $\theta_P=\theta_{P,i}$ and $\phi_P=\phi_{P,i}$ for brevity. We claim that
\begin{equation}\label{gram}
\sum_{P,P'\in\mathcal P_*}|\theta_P\theta_{P'}|\,
\big|\langle\phi_P,\phi_{P'}\rangle\big|
\le C\lambda^2 \mathscr E_i^2\sum_T|T| .
\end{equation}
For equal lengths, distinct frequency indices give zero and the absolute row sums are bounded. The contribution is at most $C\sum_{\mathcal P_*}|\theta_P|^2\le C(2\lambda \mathscr E_i)^2\sum_T|T|$ by the size bound at the start of the step, since the selected lacunary parts are disjoint and each lies in a tree with top $T$.
\par
Fix $P$ of length $s_P$ and consider $P'$ of length $s_{P'}<s_P$ with intersecting frequency supports in slot $i$. Write $\beta_P$ for the frequency of the top at which $P$ was selected. Then, by \eqref{tree} and the separation of scales,
\begin{equation}\label{v42:freqcompare}
|\beta_P-\zeta_{P',i}|
\le \frac{8}{s_P}+{10\cdot10^{-5}}\Big(\frac{1}{s_P}+\frac{1}{s_{P'}}\Big)<\frac{0.03}{s_{P'}}.
\end{equation}
Indeed, multiplying by $s_{P'}$ and using $s_P/s_{P'}\ge2^{12}$, the right side before the last inequality is at most
\begin{equation}\label{v42:numericcompare}
8\cdot2^{-12}+10^{-4}(1+2^{-12})<0.002054<0.03<0.06.
\end{equation}
The same comparison for two smaller packets uses $8\cdot2^{-12}+{ 40\cdot10^{-5}}<0.03$.
By \eqref{v42:freqcompare} and \eqref{lac}, $\nu\beta_P>\nu\beta_{P'}$, since $\nu\beta_{P'}\le\nu\zeta_{P',i}-0.06/s_{P'}$. Suppose that the tree of $P'$ was selected before that of $P$. Since deleting indices cannot create a qualifying tree, the tree of $P$ would also have qualified at the time of selection of the tree of $P'$. This contradicts the choice of the largest possible value of $\nu\beta$, since $\nu\beta_P>\nu\beta_{P'}$. Hence the tree of $P$ was selected first. All three frequency inequalities in \eqref{tree} hold for $P'$ with $\beta_P$, by \eqref{centers}. Hence $J_{P'}$ lies outside $T(P)$, since otherwise $P'$ would have been removed together with that tree.

We also need mutual disjointness of the intervals $J_{P'}$ for this fixed $P$. Write $Q,Q'$ for two such smaller packets, with lengths $u,u'$ and $u'<u<s_P$. Intersection of each frequency support with that of $P$ gives
\begin{equation}\label{v42:smallcompare}
|\zeta_{Q,i}-\zeta_{Q',i}|
 \le {10\cdot10^{-5}}(2/s_P+1/u+1/u')
 \le {40\cdot10^{-5}}/u'.
\end{equation}
Combining \eqref{v42:smallcompare} with \eqref{tree}, we obtain $|\beta_Q-\zeta_{Q',i}|\le 8/u+{40\cdot10^{-5}}/u'<0.03/u'$, because $u/u'\ge 2^{12}$. The common sign in \eqref{lac} implies $\nu\beta_Q>\nu\beta_{Q'}$. Thus $Q$ was selected earlier; the two packets cannot belong to the same selected lacunary part. The frequency inequalities for $Q'$ relative to $\beta_Q$ hold in all slots, since $|\zeta_{Q',i'}-\zeta_{Q',i}|\le 2.01/u'$. If their spatial intervals intersected, dyadic nesting would give $J_{Q'}\subsetneq J_Q\subseteq T(Q)$, so $Q'$ would already have been removed when the entire tree of $Q$ was removed. At equal lengths, both normalized centers are within ${20\cdot10^{-5}}/u$ of the fixed center $\zeta_{P,i}$, whereas distinct frequency indices at that length are separated by at least $100/u$; hence the frequency index is unique, and distinct spatial intervals of that length are disjoint. This proves the required mutual disjointness.
\par
For $s_{P'}<s_P$, integration of the bounds in \eqref{packet} gives
\begin{equation}\label{v42:gramdecay}
\big|\langle\phi_P,\phi_{P'}\rangle\big|
\le C\Big(\frac{s_{P'}}{s_P}\Big)^{1/2}\Big(1+\frac{\dist(J_P,J_{P'})}{s_P}\Big)^{-5}.
\end{equation}
In \eqref{v42:gramdecay}, use $|\theta_P|\le 2\lambda \mathscr E_i\sqrt{s_P}$ and the analogous bound for $P'$. Summing over the disjoint intervals $J_{P'}$ outside $T(P)$ bounds the contribution for $P$ by
\begin{equation}\label{v42:gramfixed}
C\lambda^2 \mathscr E_i^2 s_P
\Big(1+\frac{\dist(J_P,\partial T(P))}{s_P}\Big)^{-3}.
\end{equation}
At a fixed length $s$ in a tree, the sum of the decay factors in \eqref{v42:gramfixed} is bounded by a constant, by summing from the two endpoints of the top. Thus the sum of \eqref{v42:gramfixed} at length $s$ is at most $C\lambda^2\mathscr E_i^2 s$. Summing over dyadic $s\le |T|$ gives $C\lambda^2\mathscr E_i^2|T|$; summing over $T$ gives the desired bound. This proves \eqref{gram}, including the reverse ordering of lengths by symmetry.
\par
Write $D_*=\sum_{P\in\mathcal P_*}|\theta_P|^2$. By duality and the Cauchy--Schwarz inequality in the labels,
\begin{equation}\label{v42:duality}
\lambda^2 \mathscr E_i^2\sum_T|T|\le D_*
=\sum_{\bm{a}}\Big\langle F_{i,\bm{a}},\sum_{\substack{P\in\mathcal P_*\\\bm{a}_i(P)=\bm{a}}}\theta_P\phi_P\Big\rangle
\le \mathscr E_i\Big(\sum_{\bm{a}}
\Big\|\sum_{\substack{P\in\mathcal P_*\\\bm{a}_i(P)=\bm{a}}}
\theta_P\phi_P\Big\|_2^2\Big)^{1/2}.
\end{equation}
Expanding the squares in \eqref{v42:duality}, we find that
\begin{equation}\label{v42:labelgram}
\sum_{\bm a}\bigg\|\sum_{\bm a_i(P)=\bm a}\theta_P\phi_P\bigg\|_2^2
=\sum_{\bm a_i(P)=\bm a_i(P')}\theta_P\overline{\theta_{P'}}\langle\phi_P,\phi_{P'}\rangle,
\end{equation}
where $P,P'\in\mathcal P_*$. This sum is bounded by the left side of \eqref{gram}. It is essential here that \eqref{gram} bounds the sum of the absolute values, since omitting pairs with different labels need not decrease a quadratic form with signed or complex entries. Substituting \eqref{gram} into \eqref{v42:duality} and squaring gives $\lambda^4\mathscr E_i^4(\sum_T|T|)^2\le C\lambda^2\mathscr E_i^4\sum_T|T|$, which gives \eqref{toplengths} with no dependence on the labels.
\par
\emph{Summation.} At level $\lambda$ the sizes are at most
$\min(\mathscr S_{i'},2\lambda\mathscr E_{i'})$. Sum \eqref{v42:treebound} over the selected trees using \eqref{toplengths}, and use $2\lambda\mathscr E_l$ in slot $l$. Summing over $\lambda$, we obtain the bound
\begin{equation}\label{v42:levelsum}
C\mathscr E_l\sum_{\lambda\in2^\Z}
\lambda^{-1}\min(\mathscr S_i,\lambda\mathscr E_i)
\min(\mathscr S_j,\lambda\mathscr E_j).
\end{equation}
Indices remaining at arbitrarily small levels have zero contribution, by the individual coefficient bound. Put $a_0=\mathscr S_i/\mathscr E_i$ and $b_0=\mathscr S_j/\mathscr E_j$. Factoring $\mathscr E_i\mathscr E_j$ out of \eqref{v42:levelsum}, split the remaining dyadic sum below, between, and above $a_0,b_0$. The two outer ranges are geometric series; the middle range has at most $C(1+|\log(a_0/b_0)|)$ terms, each bounded by $\min(a_0,b_0)$. Thus
\begin{equation}\label{v42:dyadicsum}
\sum_{\lambda\in2^\Z}\lambda^{-1}
\min(a_0,\lambda)\min(b_0,\lambda)
\le C\min(a_0,b_0)
\left(1+\left|\log\frac{a_0}{b_0}\right|\right)
\le C_{\lambda_0} a_0^{1-\lambda_0}b_0^{\lambda_0}.
\end{equation}
The last inequality in \eqref{v42:dyadicsum} follows from $1+\log x\le C_{\lambda_0} x^{\lambda_0}$ and
$1+\log x\le C_{\lambda_0} x^{1-\lambda_0}$ for $x\ge1$. This proves \eqref{forestineq}; monotonicity in the factors permits the use of upper bounds.
\end{proof}

\endgroup

\begingroup
\section{Estimates for the wave packet coefficients}\label{sec:project}
{Recall from Section~\ref{sec:packets_forms} that $P=(J_P,n)$, $s_P=|J_P|$, and $\phi_{P,i}$ is the packet in slot $i$ with bounds \eqref{packet}. The centers $\zeta_{P,i}$ are given by \eqref{centers}.}
\par

Fix one packet family and one class of lengths and frequencies from Section~\ref{sec:packets}. All estimates below hold for arbitrary finite subcollections. We take $R=N_*^\sigma$, where $0<\sigma<1/10$. Constants may depend on finitely many of the packet bounds in \eqref{packet}.

\subsection{A size estimate from bounded primitives}\label{sec:project_first}
The same size estimate will be used in the first and second slots. We state it using only the packing and separation properties needed in its proof.

\begin{lemma}\label{lem:size_primitive}
Fix a lacunary part of a tree $(T,\beta)$ in slot $i\in\{1,2\}$, and assign to each wave packet $P$ a label $\ell(P)$. For each label $\ell$, let $\mathcal K_\ell$ be a collection of disjoint intervals in the spatial dyadic grid, and suppose
\[
\sum_\ell\sum_{\substack{K\in\mathcal K_\ell\\K\subseteq D}}|K|
\le A_0|D|\qquad(D\text{ dyadic}),\qquad A_0\ge1.
\]
Assume that, whenever $P$ has label $\ell$ and $K\in\mathcal K_\ell$ has $k=|K|\ge s_P$, one has $\dist(K,J_P)>Rs_P$.
Fix $\mathcal M_0,\bm q_0\ge0$. Let $\mathcal G_\ell$ be supported on $\bigcup\mathcal K_\ell$, with $|\mathcal G_\ell|\le\mathcal M_0$. For every pair $K,P$ such that
\begin{equation}\label{nearproj}
\ell=\ell(P),\qquad K\in\mathcal K_\ell,\qquad
k\le s=s_P,\qquad \dist(K,J_P)\le Rs,
\end{equation}
suppose that
\begin{equation}\label{projBV}
\sup_{x\in K}\left|\int_{\inf K}^{x}
\mathcal G_\ell(y)e_{-\beta}(y)\, \rd y\right|
\le \bm q_0 k .
\end{equation}
Then, for every integer $\varrho_0\ge1$,
\begin{equation}\label{firstsize}
\left(\frac1{|T|}\sum_P
\big|\langle\mathcal G_{\ell(P)},\phi_{P,i}\rangle\big|^2\right)^{1/2}
\le C_{\varrho_0}A_0^{1/2}
\big(\bm q_0+R^{-\varrho_0}\mathcal M_0\big).
\end{equation}
\end{lemma}

\begin{proof}
Put $\psi_P=e_{-\beta}\phi_{P,i}$. Since $\kappa_i=1$ for $i=1,2$, it follows from \eqref{lac} and the Fourier support condition on $\phi_{P,i}$ that the Fourier support of $\psi_P$ avoids zero. Thus $\int\psi_P\, \rd x=0$. Moreover,
\[
\langle\mathcal G_{\ell(P)},\phi_{P,i}\rangle
=\langle\mathcal G_{\ell(P)}e_{-\beta},\psi_P\rangle .
\]
Since $|\zeta_{P,i}-\beta|\le8/s_P$, \eqref{packet} gives $|\psi_P^{(j)}(x)|\le C_{N,j}s_P^{-1/2-j}\bm w_{J_P,N}(x)$.
Split
\[
\psi_P=\psi_P^\flat+\psi_P^\sharp,\qquad
\int\psi_P^\flat \, \rd x=\int\psi_P^\sharp \, \rd x=0,
\]
where $\psi_P^\flat$ is supported on $|x-o_{J_P}|<Rs_P$, and
\[
|\psi_P^\flat|+s_P|(\psi_P^\flat)'|
+R^{\varrho_0}\big(|\psi_P^\sharp|+s_P|(\psi_P^\sharp)'|\big)
\le C_{\varrho_0}s_P^{-1/2}\bm w_{J_P,10}.
\]
To obtain this decomposition, we multiply $\psi_P$ by a smooth cutoff taking values in $[0,1]$, supported on $|x-o_{J_P}|<Rs_P$ and equal to one for $|x-o_{J_P}|\le Rs_P/2$. We then subtract a multiple of a smooth bump of integral one supported on $J_P$ to make the integral zero. The absolute value of the coefficient of this bump is bounded by the integral of $|\psi_P|$ over $|x-o_{J_P}|>Rs_P/2$, so \eqref{packet} with a larger decay order gives the displayed estimate.

Both $\{\psi_P^\flat\}$ and $\{R^{\varrho_0}\psi_P^\sharp\}$ satisfy Bessel's inequality, also on subcollections. Indeed, cancellation of the shorter function and the derivative bound for the longer give, for $s_{P'}\le s_P$,
\[
|\langle\psi_P^\flat,\psi_{P'}^\flat\rangle|
\le C_{\varrho_0}
\left(\frac{s_{P'}}{s_P}\right)^{3/2}
\left(1+\frac{|o_{J_{P'}}-o_{J_P}|}{s_P}\right)^{-4};
\]
the same bound holds for the normalized remainders $R^{\varrho_0}\psi_P^\sharp$. For a fixed packet of length $s$, the sum over centers at a shorter length $u\le s$ of the spatial decay factor is at most $C s/u$; at a longer length $u>s$ it is at most $C$. There is at most one packet over each spatial interval in the tree. Consequently the absolute row sum is bounded by a constant times
\[
\sum_{u\le s}(u/s)^{3/2}(s/u)
+\sum_{u>s}(s/u)^{3/2}
\le\sum_{j\ge0}2^{-j/2}+\sum_{j\ge1}2^{-3j/2}<\infty,
\]
where $u$ ranges over the dyadic lengths. Symmetry gives the same column bound. Schur's test proves the assertion.

\emph{The remainders $\psi_P^\sharp$.}
Since $3T$ is the union of three dyadic intervals of length $|T|$, the intervals $K\subseteq3T$ with $k\le|T|$ have total length at most $C A_0|T|$, over all labels. Apply Bessel's inequality separately to each label to bound their squared contribution by
$C_{\varrho_0}R^{-2\varrho_0}\mathcal M_0^2 A_0|T|$.
For a label actually occurring on the tree, every other supporting interval is disjoint from $T$. Indeed, a dyadic interval of length greater than $|T|$ meeting $T$ would contain $J_P$ for each packet with that label, contradicting separation. A dyadic interval of length at most $|T|$ not contained in $3T$ is disjoint from $3T$. A longer interval may meet $3T$, so we use the distance from $J_P$ to $\partial T$. Since the intervals for each label are disjoint, packet decay bounds their contribution at $P$ by
\[
C_{\varrho_0}R^{-\varrho_0}\mathcal M_0\sqrt{s_P}
\left(1+\frac{\dist(J_P,\partial T)}{s_P}\right)^{-3}.
\]
At a fixed length, sum these squared bounds from the two endpoints of $T$, and then sum the lengths. The result is at most
$C_{\varrho_0}R^{-2\varrho_0}\mathcal M_0^2|T|$.

\emph{The localized terms $\psi_P^\flat$.}
Only the pairs in \eqref{nearproj} can contribute. Fix a label $\ell$, which we suppress in the notation. For $K\in\mathcal K_\ell$ involved in at least one such pair, put
\[
\begin{gathered} Q_K(x)=\int_{\inf K}^x\mathcal G_\ell(y)e_{-\beta}(y)\, \rd y,\\ m_K=\frac{Q_K(\sup K)}k,\qquad H_K(x)=Q_K(x)-(x-\inf K)m_K.\end{gathered}
\]
Then $|m_K|\le\bm q_0$, $|H_K|\le2\bm q_0k$, and $H_K$ vanishes at both endpoints. Thus
$\mathcal G_\ell e_{-\beta}=m_K+H_K'$ on $K$.
For each $\ell$, sum $m_K\chi_K$ over these intervals $K\subseteq3T$ with $k\le|T|$. By disjointness for each label and the packing hypothesis, the sum over $\ell$ of the squared $L^2$ norms of the resulting functions is at most $C\bm q_0^2A_0|T|$. Bessel's inequality controls the sum of the squares of their coefficients by the same quantity.

For the errors from the intervals $K\subseteq3T$ of length $k\le|T|$, integrate $H_K'$ by parts. If
$b_{K,J}=1+\dist(K,J)/s$, the error from $K$ at a packet of length $s$ is at most
\[
C_{\varrho_0}\bm q_0\,s^{-1/2}k(k/s)b_{K,J}^{-6}.
\]
The contributing intervals for a fixed label are disjoint and have $k\le s$, so
$\sum_K k b_{K,J}^{-6}\le Cs$. The Cauchy--Schwarz inequality therefore bounds the squared error at $P$ by
\[
C_{\varrho_0}\bm q_0^2
\sum_K k(k/s)^2b_{K,J}^{-6}.
\]
For fixed $K$ and $s\ge k$, the sum of $b_{K,J}^{-6}$ over intervals $J$ of length $s$ is bounded. There is at most one packet over each $J$ in the tree. Sum $(k/s)^2$ over the lengths and then use the packing hypothesis. This gives
$C_{\varrho_0}\bm q_0^2 A_0|T|$.

The remaining contributing intervals are disjoint from $3T$. Integration by parts in \eqref{projBV} also gives, for any $u\in C^1(\overline K)$,
\[
\left|\int_K\mathcal G_\ell e_{-\beta}u\, \rd x\right|
\le\bm q_0k\left(\sup_K|u|+\int_K|u'|\, \rd x\right).
\]
Apply this with $u=\overline{\psi_P^\flat}$ and sum over these disjoint intervals. Each contributing $K$ has $k\le s$, so the weight $(1+\dist(K,J_P)/s)^{-6}$ is comparable to $\bm w_{J_P,6}$ throughout $K$. Since these intervals are outside $3T$, their contribution is at most
\[
 C_{\varrho_0}\bm q_0s^{-1/2}\int_{\R\setminus3T}\bm w_{J_P,6}(x)\,\rd x
 \le C_{\varrho_0}\bm q_0\sqrt s(s/|T|)^2.
\]
At length $s$ there are at most $|T|/s$ packets. Thus the sum of the squares of these contributions is at most
\[
 C_{\varrho_0}\bm q_0^2|T|\sum_{s\le |T|}(s/|T|)^4
 \le C_{\varrho_0}\bm q_0^2|T|.
\]
Combining the estimates proves \eqref{firstsize}.
\end{proof}

For the functions $F_U$ at a fixed parameter length $\Delta$, take labels $U$, supporting collections $\mathcal K(U)$, and $\delta=\min(1,\Delta)$. The hypotheses on packing and separation follow from \eqref{localcount} and \eqref{far}, with $A_0=C/\delta$. Passing to any subcollection of supporting intervals preserves these properties.

\begin{lemma}\label{crude}
For $\mathcal G_U=F_U$, the first-slot size is at most
$C_{B_*,\sigma}\sqrt\delta$, and
$\mathscr E_1^2\le C|I|\min(1,\Delta^{-1})$.
If the second and third entries $g,h$ are bounded by one and supported in $3I$, then
\[
\sum_P s_P^{-1/2}
|\langle F_{U(J_P)},\phi_{P,1}\rangle
\langle g,\phi_{P,2}\rangle
\langle h,\phi_{P,3}\rangle|
\le C_{B_*,\sigma}
\min(\Delta,\Delta^{-1})^{1/4}|I|.
\]
\end{lemma}

\begin{proof}
By \eqref{massdelta}, the primitive bound \eqref{projBV} holds with
$\bm q_0=\delta$ and $\mathcal M_0=1$. Since
$\Delta\ge\omega_0\ge N_*^{-2B_*-11}$, choose
$\varrho_0\sigma\ge2B_*+11$. Then $R^{-\varrho_0}\le\delta$, and Lemma~\ref{lem:size_primitive} gives the size bound. The energy bound is \eqref{envelope}.

A single bounded function has size at most a constant times its supremum norm: apply \eqref{bessel} on $3T$ and sum packet decay outside $3T$. Thus $\mathscr S_2\le C$ and
$\mathscr E_2,\mathscr E_3\le\sqrt{3|I|}$.
Use \eqref{forestineq} with $\lambda_0=1/2$ and $(i,j,l)=(1,2,3)$. For $\Delta\le1$ its right side is at most $C\Delta^{1/4}|I|$; for $\Delta\ge1$ it is at most $C\Delta^{-1/4}|I|$.
\end{proof}

\subsection{The localized estimate}\label{sec:project_localized}
\par
{For convenience, recall that $U(J)$ is the unique assigned parameter interval of length $\Delta$ (when it exists), $\delta=\min(1,\Delta)$, and $\mathcal K(U)$ consists of the spatial intervals $K$ whose parameter intervals $\bm C_K$ contain $\inf U$; see Section~\ref{sec:cumulative_decomposition}. The functions $F_U$ are defined in \eqref{FU}.}
\par
\begin{lemma}\label{lem:project}
Let $\Theta\ge2$, $0<\sigma<1/10$, $R=N_*^\sigma$,
$N_*^{-\Theta}\le\Delta\le N_*^\Theta$, and
$N_*^{-1}\le v\le1$.
Take a dyadic interval $\mathbf T$ and packets with $J_P\subseteq\mathbf T$, labelled by $U(J_P)$ as above.
Assume that $0\le g\le1$ and $|h|\le1$ are supported in $4R\mathbf T$ and
\begin{equation}\label{projcaps}
\av{\chi_F}{V}\le d,\qquad
\av{g}{V}\le c,\qquad
\av{|h|^2}{V}\le\omega
\qquad(V\supseteq J_P),
\end{equation}
where $N_*^{-\Theta}\le d,c,\omega\le1$.
In each $F_U$ retain any of the intervals $K\in\mathcal K(U)$ satisfying
$K\subseteq4R\mathbf T$ and $k\le|\mathbf T|$, setting $F_U$ to zero on the others.
If $B_*\ge B_{*,1}(\Theta,\sigma)$, then
\begin{equation}\label{projectbound}
\sum_P\frac{
|\langle F_{U(J_P)},\phi_{P,1}\rangle
\langle g,\phi_{P,2}\rangle
\langle h,\phi_{P,3}\rangle|}{\sqrt{s_P}}
\le C_{\Theta,\sigma,B_*}
N_*^{20\sigma}|\mathbf T|\,c\sqrt{v\, d\, \omega}.
\end{equation}
\end{lemma}

\begin{proof}
Put $\ell_1=\lceil20(\Theta+2)\rceil$ and $\ell_0=10\ell_1$. Choose the even moment order
$q=q(\ell_0,\sigma)$ from Proposition~\ref{prop:freq}, and take
$B_*\ge\max(2\ell_0,4q+10)$.
These choices define $B_{*,1}(\Theta,\sigma)$.
It suffices to consider sufficiently large $N_*$, depending on $\Theta,\sigma$.
For bounded $N_*$, Lemma~\ref{lem:size_primitive} with
 $A_0=C/\delta\le C N_*^\Theta$ (since $\delta=\min(1,\Delta)\ge N_*^{-\Theta}$), $\bm q_0=\mathcal M_0=1$, \eqref{envelope}, and 
\eqref{forestineq} with $\lambda_0=1/2$ give a bound $C_{\Theta,\sigma}|\mathbf T|$.
This implies \eqref{projectbound}, since its density factor is bounded below in that case.
Write $\mathcal L=\log(2N_*)$.

\emph{Two adjacent grids and the frequency groups.}
Choose a dyadic length
$$
R_1\in[10^5R^2|\mathbf T|,2\cdot10^5R^2|\mathbf T|) .
$$
Use the successive bisections of the two intervals of length $R_1$ centered at
$o_{\mathbf T}$ and $o_{\mathbf T}+R_1/3$.
Both tops contain $1000R^2\mathbf T$.
Every interval $V_0$ in that region, of length at most $1000R^2|\mathbf T|$,
lies in a grid interval of length at most $6|V_0|$.
Indeed, choose a dyadic length $l$ with $3|V_0|<l\le6|V_0|$.
The two endpoint lattices at this length are separated by $l/3$.
The closure of $V_0$ can meet endpoints of at most one lattice, so it lies in a grid interval of the other.

For each packet define
\[
\bm z_P=\frac1c\sup_{V,\xi}\left|\av{g e_{-\xi}}{V}\right|,
\qquad
V\supseteq(2R+3)J_P,\qquad
|\xi-\zeta_{P,2}|\le N_*^{3\ell_1}/s_P,
\]
 where $V$ is a subinterval of one of the two specified grid tops, belonging to its dyadic grid; the central region is contained in both tops.  By \eqref{projcaps}, $\bm z_P\le1$.
Let $\gamma_0$ be the smallest dyadic number at least $N_*^{-\ell_1}$, so that $N_*^{-\ell_1}\le\gamma_0<2N_*^{-\ell_1}$.
For dyadic $\gamma_0<\gamma\le1$, use the group
$\gamma/2<\bm z_P\le\gamma$; put $\bm z_P\le\gamma_0$ in the last group
and set $\gamma=\gamma_0$ there.

\emph{The second-slot size.}
We prove
\begin{equation}\label{gsmall}
\mathscr S_2\le C_{\Theta,\sigma}R^2\gamma c\,\mathcal L.
\end{equation}
Fix a nonempty lacunary part of a tree $(T,\beta)$ in this group and put
\[
r(x)=\min_P\big(s_P+\dist(x,J_P)\big),
\]
with the minimum over this part. This function is positive and has Lipschitz constant one.
Let $H$ run over the maximal dyadic intervals satisfying
$|H|\le\inf_H r/(100R)$.
They partition the line, and maximality gives
\[
100R|H|\le r(o_H)\le210R|H|.
\]
Use one label, with function $g$ and these supporting intervals.
Their packing constant is one. If $|H|\ge s_P$, then
$100R|H|\le s_P+\dist(H,J_P)$, so $\dist(H,J_P)>Rs_P$.
Thus Lemma~\ref{lem:size_primitive} applies once we control the primitives on $H$.

Consider an $H$ meeting the support of $g$, and choose $P_H$ attaining $r(o_H)$.
Write $s_H=s_{P_H}$.
Then $s_H\le210R|H|$ and $r(o_H)\le10R|\mathbf T|$.
The covering just proved gives a grid interval $V$ containing
$H\cup(2R+3)J_{P_H}$ with $|V|\le CR^2|H|$.
To see this, first cover these sets by the interval centered at $o_H$ of length
$10Rr(o_H)$; this interval lies in the prescribed central region.

Let $L$ be any subinterval of $H$ with $\inf L=\inf H$. Choose a fixed Schwartz function $\eta$ with
$\int\eta \, \rd x=1$ and $\supp\widehat\eta\subseteq[-1,1]$, and put
\[
\epsilon_H=|H|N_*^{-2\ell_1},\qquad
w_L=\chi_L*\eta_{\epsilon_H},\qquad
\eta_{\epsilon_H}(x)=\epsilon_H^{-1}\eta(x/\epsilon_H).
\]
Since $\|\chi_L(\cdot-y)-\chi_L\|_1\le2|y|$, we have
$\|\chi_L-w_L\|_1\le C\epsilon_H$.
Also
\[
\supp\widehat w_L\subseteq[-\epsilon_H^{-1},\epsilon_H^{-1}],
\qquad
\|\widehat w_L\|_1\le C_\Theta\mathcal L,
\]
because $|\widehat{\chi_L}(\xi)|\le C\min(|H|,|\xi|^{-1})$.
Since $|\beta-\zeta_{P_H,2}|\le8/s_H$ and $s_H/|H|\le210R$,
all frequencies in the pairing of $e_{-\beta}w_L$ with $g\chi_V$
lie in the window defining $\bm z_{P_H}$.
Indeed, $8/s_H+N_*^{2\ell_1}/|H|\le (8+210R N_*^{2\ell_1})/s_H\le N_*^{3\ell_1}/s_H$ for sufficiently large $N_*$, because $R=N_*^\sigma$ and $\ell_1>\sigma$. 
By Fourier inversion,
\[
\int_V g e_{-\beta}w_L\,\rd x
=\int_{\R}\widehat w_L(\xi)\int_V g e_{-(\beta-\xi)}\,\rd x\,\rd\xi.
\]
Using $0\le g\le1$ and the definition of $\bm z_{P_H}$, we therefore obtain
\begin{equation*}
\begin{split}
\left|\int_Lg e_{-\beta} \, \rd x \right|
&\le\left|\int_Vg e_{-\beta}w_L \, \rd x \right|+C\epsilon_H\\
&\le C_\Theta\gamma c|V|\mathcal L+C\epsilon_H
\le C_{\Theta,\sigma}\gamma cR^2|H|\mathcal L .
\end{split}
\end{equation*}
Here $\epsilon_H\le\gamma c|H|$, since
$\gamma c\ge N_*^{-\ell_1-\Theta}$ and $\ell_1>\Theta$.
There is no support requirement on $w_L$: the approximation error is estimated on $V$ by its full $L^1$ norm.
Intervals not meeting the support of $g$ have zero primitive.
Apply Lemma~\ref{lem:size_primitive} with
$A_0=1$, $\mathcal M_0=1$, and
$\bm q_0=C_{\Theta,\sigma}R^2\gamma c\mathcal L$.
Choose $\varrho_0\sigma\ge\ell_1+\Theta+2$ to absorb the tail.
This proves \eqref{gsmall}.

\emph{The first-slot projection.}
For $\gamma>\gamma_0$ and each retained interval $K\in\mathcal K(U)$, put
\[
\bm a_{K,n}=\av{F_Ue_{-n/k}}{K}.
\]
We suppress the dependence on $U$ in $\bm a_{K,n}$.
In each grid let $\mathcal{A}_{\mathrm{tree}}$ consist of the grid intervals containing at least one
$J_P$ from the group; this collection is closed under ancestors up to the top.
Retain $n$ on $K$ if $|\bm a_{K,n}|>N_*^{-2\ell_1}$ and there exist
$V\in\mathcal{A}_{\mathrm{tree}}$ and $\xi$ such that
\begin{equation}\label{projfreq}
V\supseteq K,\qquad
|\xi-n/k|\le N_*^{\ell_0}/k,\qquad
\left|\av{g e_{-\xi}}{V}\right|>\gamma c/2 .
\end{equation}
Set
\[
\mathcal G_U^+
=\sum_{K\in\mathcal K(U)}\chi_K
\sum_{n\ {\rm retained}}\bm a_{K,n}e_{n/k},
\qquad
\mathcal G_U^-=F_U-\mathcal G_U^+.
\]
For the last group take $\mathcal G_U^+=F_U$ and $\mathcal G_U^-=0$.
For every group,
\begin{equation}\label{largeproj}
\sum_U\|\mathcal G_U^+\|_2^2
\le C_{\Theta,\sigma,B_*}
N_*^\sigma R^2\gamma^{-2}vd|\mathbf T|.
\end{equation}
For the last group this follows from \eqref{envelope}, the density bound on
$4R\mathbf T$, and $\gamma_0^2\le4N_*^{-2\ell_1}\le v$.
For $\gamma>\gamma_0$, we list one copy of $K$ for each pair $(U,K)$ having at least one retained coefficient. For each such copy and each retained $n$,
\[
\mu_K=\av{|F_U|}{K}
\ge|\bm a_{K,n}|>N_*^{-2\ell_1}
\ge N_*^{-\ell_0}\ge N_*^{-B_*/2}.
\]
By \eqref{far}, $K\ne I$. Indeed, if $K=I$ then it contains the spatial interval $J$ to which $U$ was assigned, contradicting \eqref{far}. Thus the hereditary bound on the incoming set $\Omega_K$ holds even when $K$ is a terminal stopping interval. In view of \eqref{massdelta}, Lemma~\ref{lem:mixedmoment} applied to $\Upsilon_K=F_U\chi_K$ gives \eqref{serieshyp}.

For each retained coefficient choose a pair $(V,\xi)$ as in \eqref{projfreq} and assign the coefficient to the corresponding grid (either grid may be chosen in a tie). Then
\[
k|\bm a_{K,n}|^2\le\frac{4}{(\gamma c)^2}\,k|\bm a_{K,n}|^2
\big|\av{g e_{-\xi}}{V}\big|^2 .
\]
We apply Proposition~\ref{prop:freq} separately to the two grids with the same list of copies $(U,K)$. In each grid, every interval in $\mathcal A_{\mathrm{tree}}$ contains at least one $J_P$ from the group and hence satisfies the bounds in \eqref{projcaps}.
Copies with no retained coefficient contribute zero to the left-hand side of \eqref{largeproj}. The envelope condition follows from
$\sum_{U,K}|F_U|\chi_K\le\chi_F$.
Summing the displayed inequality over the retained coefficients and using Parseval's identity on each $K$, we bound the left side of \eqref{largeproj} by $4/(\gamma c)^2$ times the sum of the two left sides of \eqref{freq}.
The grid tops have length at most $CR^2|\mathbf T|$, which proves
\eqref{largeproj}.
Once the group is fixed, every packet with a given label $U$ uses the same
projected function.

The complementary first-slot size satisfies
\[
\mathscr S_1^-\le C_{\Theta,\sigma}N_*^{-\ell_1/2}.
\]
For $\gamma=\gamma_0$ the complementary projection vanishes. Thus we may assume that $\gamma>\gamma_0$. Fix a lacunary part $(T,\beta)$ and a pair $K,P$ as in \eqref{nearproj}. Since $\bm z_P>\gamma/2$, some pair $(V,\xi)$ in the definition of $\bm z_P$ satisfies
$|\av{g e_{-\xi}}{V}|>\gamma c/2$ and
$V\supseteq(2R+3)J_P\supseteq K$.
If $|n-k\beta|\le N_*^{2\ell_1}$, then
\[
|\xi-n/k|
\le(N_*^{3\ell_1}+8)/s_P+N_*^{2\ell_1}/k
\le N_*^{\ell_0}/k.
\]
The last inequality follows from $k\le s_P$ and $\ell_0=10\ell_1$. In fact, \eqref{far} excludes $k=s_P$ for pairs in \eqref{nearproj}, and the longer intervals are treated by decay.
Consequently all Fourier coefficients of $\mathcal G_U^-$ on $K$ in that window have
modulus at most $N_*^{-2\ell_1}$.
For convenience we collect the frequency comparisons for the two size estimates, valid for sufficiently large $N_*$.
\[
\begin{array}{c|c}
\text{window} & \text{required comparison}\\ \hline
\bm z_{P_H} &8+210R N_*^{2\ell_1}\le N_*^{3\ell_1}\\
\text{complementary coefficients}& |n-k\beta|\le N_*^{2\ell_1}\\
\text{projection test \eqref{projfreq}}&
 (N_*^{3\ell_1}+8)k/s_P+N_*^{2\ell_1}\le N_*^{\ell_0}
\end{array}
\]
For every subinterval $L$ of $K$ having the same left endpoint as $K$, we have
\[
\left|\int_L e_{n/k-\beta} \, \rd x \right|
\le\frac{Ck}{1+|n-k\beta|}.
\]
We expand $\mathcal G_U^-$ in its Fourier series on $K$ and integrate against $e_{-\beta}$ on $L$. The sum over $|n-k\beta|\le N_*^{2\ell_1}$ is bounded by $C_\Theta kN_*^{-2\ell_1}\log(2N_*)$, using the coefficient bound and the harmonic sum. Outside this window, Cauchy--Schwarz and Parseval give
\[
 Ck\bigg(\sum_{|n-k\beta|>N_*^{2\ell_1}}
 (1+|n-k\beta|)^{-2}\bigg)^{1/2}
 \le CkN_*^{-\ell_1}.
\]
Here $\sum_n|\bm a_{K,n}|^2\le1$.
This proves \eqref{projBV} for $\mathcal G_U^-$ with
$\bm q_0=C_\Theta N_*^{-\ell_1}$.
Furthermore,
\[
|\mathcal G_U^-|\le1+N_*^{2\ell_1},
\]
since
$\sum_{n\ {\rm retained}}|\bm a_{K,n}|
\le N_*^{2\ell_1}\sum_n|\bm a_{K,n}|^2$.
Use Lemma~\ref{lem:size_primitive} with
$A_0=C/\delta\le CN_*^\Theta$ and
$\varrho_0\sigma\ge4\ell_1$.
Because $\ell_1\ge2\Theta$, its conclusion gives the asserted size.

\emph{Summation.}
Use positive upper bounds throughout \eqref{forestineq}, and fix
\[
\lambda_0=\frac{\sigma}{2(\ell_1+2\Theta+1)}.
\]
For the projection $\mathcal G_U^+$ use $(i,j,l)=(2,3,1)$.
Choose the upper bounds
\[
\mathscr S_2^*=C_{\Theta,\sigma}\, R^2\, \gamma\,  c\, \mathcal L,
\qquad
\mathscr E_1^*
=\big(C_{\Theta,\sigma,B_*}N_*^\sigma
R^2\,\gamma^{-2}\,v\,d\, |\mathbf T|\big)^{1/2},
\]
and set $\mathscr E_2^*=(4\,R\, |\mathbf T|)^{1/2}$,
$\mathscr E_3^*=(4\, R\omega|\mathbf T|)^{1/2}$, and
$\mathscr S_3^*=C$.
Together with \eqref{gsmall} and \eqref{largeproj}, these bounds give
\[
\begin{split}
\mathscr S_2^*\mathscr E_3^*\mathscr E_1^*
&\le C_{\Theta,\sigma,B_*}
N_*^{\sigma/2}R^{7/2}\mathcal L\,
c\sqrt{v\, d\, \omega}\,|\mathbf T|,\\
\left(\frac{\mathscr E_2^*\mathscr S_3^*}
{\mathscr S_2^*\mathscr E_3^*}\right)^{\lambda_0}
&\le C_{\Theta,\sigma}
N_*^{\lambda_0(\ell_1+3\Theta/2)}
\le C_{\Theta,\sigma}N_*^{\sigma/2}.
\end{split}
\]
By \eqref{forestineq}, the contribution of the group is bounded by $C_{\lambda_0}$ times the product of these two quantities.
There are at most $C_\Theta\mathcal L$ groups. Since $\mathcal L^2\le C_\sigma N_*^{2\sigma}$, their total is at most
$C_{\Theta,\sigma,B_*}N_*^{8\sigma}
c\sqrt{vd\omega}\,|\mathbf T|$.

For the complementary projection $\mathcal G_U^-$ use $(i,j,l)=(1,3,2)$, take
$\mathscr S_1^*=C_{\Theta,\sigma}N_*^{-\ell_1/2}$, and set
$\mathscr E_1^*=(4R|\mathbf T|)^{1/2}$. The last bound follows from orthogonal projection
and \eqref{envelope}; the other upper bounds remain as above.
For the corresponding additional factor we have
\[
 \left(\frac{\mathscr E_1^*\mathscr S_3^*}
 {\mathscr S_1^*\mathscr E_3^*}\right)^{\lambda_0}
 \le C_{\Theta,\sigma}N_*^{\lambda_0(\ell_1/2+\Theta/2)}
 \le C_{\Theta,\sigma}N_*^{\sigma/2}.
\]
Thus each group contributes at most
$C_{\Theta,\sigma}N_*^{-\ell_1/2+\sigma/2}R|\mathbf T|$.
The sum of these bounds is absorbed by \eqref{projectbound}, because
$c\sqrt{vd\omega}\ge N_*^{-2\Theta-1}$ and
$\ell_1\ge20(\Theta+2)$.
This proves \eqref{projectbound} with the stated power
$20\sigma$.
\end{proof}

\endgroup

\begingroup
\section{The estimate for the remaining sum}\label{sec:residual}
Recall that $\widetilde f^J$ is the approximation to $f^J$ defined in \eqref{FU} and that $v$ is the threshold for the normalized convolution energy in Section~\ref{sec:selection}.
\par

We now combine the parameter decomposition with the localized wave packet estimate. The selection and its supporting intervals remain fixed on $I$. The bounds $d,c,\omega$ are the same for all the disjoint subintervals $\mathbf T$ in a given application of the proposition, but may vary from one application to the next.

\begin{proposition}\label{prop:residual}
Let $\Theta\ge2$, $0<\sigma<1/10$ and $N_*\ge2$. Use the construction of Sections~\ref{sec:selection} and~\ref{sec:cumulative} with $N_*^{-1}\le v\le1$, $B_*\ge B_{*,0}(\Theta,\sigma)$ and $R=N_*^\sigma$. Let $|g|,|h|\le1$ be supported on $3I$.  Let $\mathcal{T}_{\mathrm{top}}$ be a collection of pairwise disjoint dyadic intervals $\mathbf T\subseteq I$, and for each $\mathbf T\in\mathcal{T}_{\mathrm{top}}$ choose $\mathcal J_{\mathbf T}\subseteq\{J\in\mathcal B:J\subseteq\mathbf T\}$.  Suppose that, for every interval $V$ containing a member of any $\mathcal J_{\mathbf T}$,
\[
\av{\chi_F}{V}\le d,\qquad
\av{|g|}{V}\le c,\qquad
\av{|h|^2}{V}\le \omega,\qquad
N_*^{-\Theta}\le d,c,\omega\le1.
\]
Then
\begin{equation}\label{residual}
\sum_{\mathbf T\in\mathcal{T}_{\mathrm{top}}}
\Big|\sum_{J\in\mathcal J_{\mathbf T}}\Lambda_J(\widetilde f^J,g,h)\Big|
\le C_{\Theta,\sigma,B_*}
\Big(N_*^{22\sigma} c\, \sqrt{v\, d\, \omega}\sum_{\mathbf T\in\mathcal{T}_{\mathrm{top}}}|\mathbf T|
+N_*^{-\Theta}|I|\Big).
\end{equation}
The bound also holds for $\sum_{\mathbf T}\sum_{J\in\mathcal J_{\mathbf T}}|\Lambda_J(\widetilde f^J,g,h)|$. One may multiply all the functions $\widetilde f^J$ by the same measurable function of modulus at most one.
\end{proposition}

\begin{proof}
The last assertion follows by making the multiplication in \eqref{FU} with all the sets kept fixed. By splitting the real and imaginary parts of $g$ into their positive and negative parts we may suppose $g\ge0$; the hypotheses on the averages are preserved.
We use the decomposition by $\Delta$ of Section~\ref{sec:cumulative_decomposition}. For $\Delta<N_*^{-4\Theta}$ or $\Delta>N_*^{4\Theta}$ we apply Lemma~\ref{crude} to the union of the collections $\mathcal J_{\mathbf T}$. Each $J$ belongs to at most one collection, and the lemma estimates a sum of absolute values over packets. Since the constants for the Fourier expansions are summable by \eqref{v42:packetseries} and
\[
\sum_{\substack{\Delta<N_*^{-4\Theta}\\ \text{or }\Delta>N_*^{4\Theta}}}
\min(\Delta,\Delta^{-1})^{1/4}\le C N_*^{-\Theta},
\]
the total contribution of these dyadic lengths is at most $C_{B_*,\sigma}N_*^{-\Theta}|I|$, independently of the number of intervals $\mathbf T$.
\par
Fix one of the remaining lengths $\Delta$ and one $\mathbf T$. Work first with the spatial kernels, keeping just those $J\in\mathcal J_{\mathbf T}$ to which an interval $U(J)$ of this length is assigned. Restrict $g,h$ to $4R\mathbf T$, and retain in each $F_U$ just the intervals $K\subseteq4R\mathbf T$ of length at most $|\mathbf T|$. We show that these changes cost at most $C_{\varrho} R^{-\varrho}|\mathbf T|$ for each $\varrho\ge1$. Write $s=|J|$ and $k=|K|$. If $g$ or $h$ changes, at least one of the input variables $y,z$ in \eqref{kernel99} lies outside $4R\mathbf T$, at distance at least $R|\mathbf T|$ from $J$. Indeed, if both belong to $4R\mathbf T$, so does their midpoint. If $k\le|\mathbf T|$ and $K$ is not contained in $4R\mathbf T$, then $\dist(K,J)\ge R|\mathbf T|/2$. These errors are bounded at $J$ by $C_{\varrho} s R^{-\varrho}(s/|\mathbf T|)^2$, by integration of \eqref{kernel}. If $k>|\mathbf T|$ and $K\in\mathcal K(U(J))$, then $K$ must be disjoint from $\mathbf T$, since otherwise it contains $J$, contradicting \eqref{far}; moreover its distance from $J$ exceeds $Rs$ by \eqref{far}. Thus the total error at $J$ from these longer intervals is bounded by
\[
C_{\varrho} s R^{-\varrho}\big(1+\dist(J,\partial \mathbf T)/s\big)^{-3}.
\]
Here we used $|F_{U(J)}|\le1$ on their union. The first bound sums geometrically over the lengths after counting at most $|\mathbf T|/s$ intervals at length $s$. For the second, sum from the endpoints of $\mathbf T$ and then over the lengths. This gives the asserted cost.
\par
We can now apply Lemma~\ref{lem:project} with $4\Theta$ in place of $\Theta$, and we take $B_{*,0}(\Theta,\sigma)=B_{*,1}(4\Theta,\sigma)$. Summing the packet expansions gives $C_{\Theta,\sigma,B_*}N_*^{20\sigma}|\mathbf T|c\sqrt{v\, d\, \omega}$. There are at most $C_\Theta\log(2N_*)$ lengths still under consideration, and $\log(2N_*)\le C_\sigma N_*^{2\sigma}$. Taking $\varrho$ with $\varrho\sigma\ge \Theta+2$ and using the disjointness of the intervals $\mathbf T\subseteq I$ proves \eqref{residual}.
\par
The same bound holds for the sum of the absolute values of the individual forms, since the spatial localization errors are summed absolutely before the packet expansion and the packet estimates bound sums of absolute values of coefficient products.
\par
For clarity we record the order in which the parameters are chosen. First, $4\Theta$ and $\sigma$ determine $\ell_1$, $\ell_0$, and the interpolation parameter $\lambda_0$ in Lemma~\ref{lem:project}. The pair $(\ell_0,\sigma)$ determines the moment order $q$ in \eqref{serieshyp}, independently of $B_*$. We then require $B_*\ge\max(2\ell_0,4q+10)$. The larger decay order needed in Lemma~\ref{crude} for small $\Delta$ may depend on $B_*$, but it changes neither the frequency windows nor the moment order.
\end{proof}

\endgroup

\begingroup
\section{Iteration of the selection}\label{sec:iteration}
{Recall that for the admissible pair $(X,Y)$ producing a removed set $W$, the normalized convolution energy is $\bm e=\|\chi_X*\chi_Y\|_2^2/(|X|\,|Y|^2)$, and $W$ is the superlevel set selected in \eqref{selection}.}
\par

We apply Proposition~\ref{prop:residual} first to $F$ and then to the removed sets. Recall that $N_*$ is the large auxiliary parameter, $B_*$ the cutoff exponent, and $v$ the threshold used in the original selection; the subsequent selection uses $v^{\prime}$ and $B_*^{\prime}$. For a set $W$ removed at threshold $v$, the averaging identity \eqref{nestedidentity} yields the term $b|W|\sqrt{v'/\bm e}$ in \eqref{relative}, up to powers of $N_*^\sigma$ and $\log(2N_*)$. Since $\bm e>v$, we have $\sqrt{v'/\bm e}\le\sqrt{v'/v}$. We finish by choosing a fixed number of thresholds, depending only on $\varepsilon$, between the initial density and one.

\subsection{Two estimates for maximal averages}\label{sec:iteration_maximal}
Let $K$ be a dyadic interval of length $k$, and let $\mathcal{J}_{\mathrm{sub}}$ be a nonempty finite collection of dyadic subintervals of $K$. Denote by $\mathcal V$ the bounded intervals containing at least one member of $\mathcal{J}_{\mathrm{sub}}$, and put
\[
M_*\bm F(x)=\sup_{x\in V\in\mathcal V}\av{|\bm F|}{V}.
\]
Enlarging a member of $\mathcal V$ preserves membership. Approximation from the outside allows rational endpoints in the supremum, so $M_*\bm F$ is measurable.

\begin{lemma}\label{maxpair}
Suppose $0\le\bm F,\bm G\le1$, $\supp\bm F\subseteq3K$ up to a null set, and $0<\vartheta_0<1/2$. Put $\mathcal L_0=\log(2/\vartheta_0)$. Then
\begin{equation}\label{mp1}
\int_K M_*\bm F\,M_*\bm G\, \rd x
\le C\mathcal L_0^2\left(\int_{3K}\bm F\,M_*\bm G\, \rd x+\vartheta_0k\right).
\end{equation}
If $\bm K\ge0$ satisfies $\av{\bm K}{V}\le b$ for every $V\in\mathcal V$, then, for integrable $\bm G$ as above,
\begin{equation}\label{mp2}
\int_{3K}\bm K\,M_*\bm G\, \rd x
\le Cb\left(\mathcal L_0\|\bm G\|_1+\vartheta_0k\right).
\end{equation}
\end{lemma}

\begin{proof}
For $V\in\mathcal V$ write $m_V=\inf_V M_*\bm G$. At a point of $5V$, the averages defining $M_*\bm G$ over intervals $V'$ with $|V'|\ge|V|$ are at most $Cm_V$. Indeed, the convex hull of $V'$ and $V$ has length at most $|V'|+5|V|\le6|V'|$, belongs to $\mathcal V$ by enlargement, and contains every point of $V$. Hence its average of $\bm G$ is at most $m_V$. The shorter intervals are contained in $7V$, so the corresponding averages are bounded by $M(\bm G\chi_{7V})$ at the point in question. Since $\int_{7V}\bm G\, \rd x\le7|V|m_V$, integration of the weak-type $(1,1)$ bound from $\vartheta_0$ to one gives
\[
\int_{5V}M_*\bm G\, \rd x
\le C|V|(\vartheta_0+\mathcal L_0 \, m_V).
\]
For $\vartheta_0\le\vartheta\le1$, cover $\{M_*\bm F>\vartheta\}\cap K$ by the intervals $5V$ associated with disjoint $V\in\mathcal V$ satisfying $\av{\bm F}{V}>\vartheta$. The interval covering lemma applies because these intervals have length at most $3k/\vartheta$. Their lengths sum to at most $3k/\vartheta$, and
\[
\sum_V|V| m_V
\le\vartheta^{-1}\sum_V\int_V\bm F\, m_V\, \rd x
\le\vartheta^{-1}\int_{3K}\bm F\,M_*\bm G\, \rd x.
\]
Thus
\[
\int_{\{M_*\bm F>\vartheta\}\cap K}M_*\bm G\, \rd x
\le C\vartheta^{-1}
\left(\vartheta_0k+\mathcal L_0\int_{3K}\bm F\,M_*\bm G\, \rd x\right).
\]
Integrating in $\vartheta$ proves \eqref{mp1}; the part below $\vartheta_0$ costs at most $\vartheta_0k$.

For \eqref{mp2}, apply the same covering to $\{M_*\bm G>\vartheta\}\cap3K$. Since $5V\in\mathcal V$, we have $\int_{5V}\bm K\,\rd x\le5b|V|$. The disjoint intervals have total length at most $\|\bm G\|_1/\vartheta$, so
\[
\int_{\{M_*\bm G>\vartheta\}\cap3K}\bm K\,\rd x
\le 5b\|\bm G\|_1/\vartheta.
\]
Integrating in $\vartheta$ and using $\int_{3K}\bm K\,\rd x\le3bk$ for $\vartheta<\vartheta_0$ proves \eqref{mp2}.
\end{proof}

\subsection{The cost of a new selection on a removed set}\label{sec:iteration_cost}
Consider a set $W$ removed on $K$ by a selection with parameters $v,B_*$, and retain its data $(X,Y,W,\alpha)$. Write $k=|K|$. Thus
\[
N_*^{-B_*}k\le |Y|\le |X|,\qquad
\Xi_X=\frac{\chi_X*\chi_Y}{|Y|},\qquad
\bm e=\frac{\|\Xi_X\|_2^2}{|X|}>v,
\]
\[
\Gamma_X(y)=\frac1{|Y|}\int_Y\Xi_X(y+w)\, \rd w,
\]
and \eqref{selection} gives
\begin{equation}\label{weightedlevel}
\Gamma_X\ge\alpha\ge\bm e/2\ \text{on }W,
\qquad \alpha^2|W|\ge\bm e^2|X|/8,
\qquad |W|\ge N_*^{-B_*-6}k.
\end{equation}
 Let $\mathcal{J}_{\mathrm{sub}}=\{J\in\mathcal B:J\subseteq K\}$ be the subtree on which $W$ contributes in \eqref{splitres}, and set
\[
\mathcal V=\{V\subset\R: V\text{ is a bounded interval containing some }J\in\mathcal{J}_{\mathrm{sub}}\}.
\]  
Suppose $|f_W|\le\chi_W$, $|g|,|h|\le1$, and $\av{|g|}{V}\le b$ for $V\in\mathcal V$, where $N_*^{-1}\le b\le1$.

Perform a new selection on $W$ in this subtree, with threshold $v'\in[v,1]$ and cutoff exponent $B_*'$. Choose
\begin{equation}\label{nextorder}
0<\sigma<1/10,\qquad
\Theta\ge3B_*+20,\qquad
B_*'\ge\max\{\Theta,B_{*,0}(\Theta,\sigma)\},
\end{equation}
where $B_{*,0}$ is supplied by Proposition~\ref{prop:residual}. If $f_W^J$ is the residual input of this new selection, then
\begin{equation}\label{relative}
\begin{split}
\left|\sum_{J\in\mathcal{J}_{\mathrm{sub}}}\Lambda_J(f_W^J,g,h)\right|
\le C\left(N_*^\sigma+\log(2N_*)
+N_*^{22\sigma}\log^6(2N_*)
\sqrt{\frac{v'}{\bm e}}\, \right)b|W|.
\end{split}
\end{equation}
The constant may depend on $B_*,B_*',\Theta,\sigma$, but not on the number of spatial scales.

\medskip
\noindent\emph{Step 1.} We replace the residual inputs and localize.
Apply Lemma~\ref{mismatch} to the new selection with $F=W$, $I=K$, and $R=N_*^\sigma$. The lower bound $|W|\ge N_*^{-B_*'}k$ follows from \eqref{weightedlevel} and \eqref{nextorder}. Replacing $f_W^J$ by $\widetilde f_W^J$ costs
$C(N_*^\sigma+\log(2N_*))b|W|$.
These first two terms in \eqref{relative} arise before the averaging identity and hence do not contain the factor $\sqrt{v^{\prime}/\bm e}$.

We may also replace $g,h$ by $g_0=g\chi_{3K}$ and $h_0=h\chi_{3K}$ at cost $Cb|W|$. Indeed, $y\in W\subseteq K$ and $x=(y+z)/2$ imply that $x\notin3K$ forces $z\notin3K$. For $s=|J|$, the density bound on dilates of $J$ gives
\[
\int_{\R\setminus3K}|g(z)|\,\bm w_{J,6}(z)\, \rd z
\le C\, b\, s\, (s/k)^2.
\]
Use \eqref{kernel}, sum first over $J$ of length $s$ using
$\sum_{|J|=s}\bm w_{J,6}(y)\le C$, and then sum geometrically over $s\le k$.

\medskip
\noindent\emph{Step 2. } Next we average restrictions to translates of $Y$.
Put
\[
g_t^\sharp(z)=g_0(z)\chi_{Y+t}(z),\qquad
h_t^\sharp(x)=h_0(x)\Xi_X(2x-t).
\]
Both functions have modulus at most one. Define $v_*=\alpha/\Gamma_X$ on $W$ and zero elsewhere, so $0\le v_*\le1$. The midpoint relation gives
\begin{equation}\label{nestedidentity}
\sum_{J\in\mathcal{J}_{\mathrm{sub}}}\Lambda_J(\widetilde f_W^J,g_0,h_0)
=\frac1{\alpha |Y|}\int_{-2k}^{2k}
\sum_{J\in\mathcal{J}_{\mathrm{sub}}}
\Lambda_J(v_*\widetilde f_W^J,g_t^\sharp,h_t^\sharp)\, \rd t.
\end{equation}
In fact, when $2x=y+z$,
\[
\frac1{|Y|}\int_\R\chi_Y(z-t)\Xi_X(2x-t)\, \rd t
=\frac1{|Y|}\int_Y\Xi_X(y+w)\, \rd w
=\Gamma_X(y),
\]
and $v_*\Gamma_X=\alpha$ on $W$, where $\widetilde f_W^J$ is supported. Also, $z\in3K$ and $z-t\in Y\subseteq K$ imply $|t|\le2k$. The finite sum and the bounded, compactly supported integrands justify Fubini's theorem. The weights in this identity come from the selection that removed $W$; the functions $\widetilde f_W^J$ come from the subsequent selection on $W$.

\medskip
\noindent\emph{Step 3.} We now apply the residual estimate at fixed densities.
Fix $t$ and put $\vartheta_0=N_*^{-\Theta}$. For each of
$\bm G=\chi_W,|g_t^\sharp|,|h_t^\sharp|^2$, replace
\[
\max\left(\vartheta_0,\sup_{V\supseteq J}\av{\bm G}{V}\right)
\]
by the smallest dyadic number greater than or equal to this quantity. Group the intervals $J\in\mathcal{J}_{\mathrm{sub}}$ by the resulting triple $(d,c,\omega)$. In each group the maximal intervals $\mathbf T$ are disjoint, and each $J$ in the group is contained in a unique such $\mathbf T$. Proposition~\ref{prop:residual}, applied to the new selection on $W$ with these tops, bounds the corresponding part of the sum inside \eqref{nestedidentity} by
\[
CN_*^{22\sigma}c\sqrt{v'\, d\, \omega}\, 
\sum_{\mathbf T}|\mathbf T|+C\vartheta_0k.
\]
Here the selection on $W$ with first input $f_W$ and parameters $(N_*,v',B_*')$ is fixed on the full subtree $\mathcal{J}_{\mathrm{sub}}$ before $t$ is introduced. We take $R=N_*^\sigma$ in \eqref{cut} when assigning the parameter intervals. Both $g_t^\sharp$ and $h_t^\sharp$ are supported in $3K$ and bounded in modulus by one. The numbers $d,c,\omega$ belong to $[N_*^{-\Theta},1]$ and bound the corresponding averages over every interval containing a member of the group. Moreover, $N_*^{-1}\le v'\le1$ and \eqref{nextorder} gives the required lower bound on $B_*'$. The multiplication by $v_*$ is permitted by the last assertion of Proposition~\ref{prop:residual}, since $|v_*|\le1$ and the selection is unchanged.

For $x\in\mathbf T$, each rounded number is at most
$2(\vartheta_0+M_*\bm G(x))$ for its corresponding function: every interval containing $\mathbf T$ contains $x$ and belongs to $\mathcal V$. There are at most $C_\Theta\log^3(2N_*)$ triples. Rational endpoints in the suprema show that the quantities used here are measurable in $t$.

\medskip
\noindent\emph{Step 4.} We next integrate the maximal averages.
For $\bm G_t=\chi_W$ or $\bm G_t=|h_t^\sharp|^2$, define
\[
\mathcal I(\bm G)=\frac1{|Y|}\int_{-2k}^{2k}\int_K
(\vartheta_0+M_*|g_t^\sharp|)
(\vartheta_0+M_*\bm G_t)\, \rd x\, \rd t.
\]
We claim
\begin{equation}\label{maxmasked}
\mathcal I(\chi_W)\le Cb|W|\log^3(2N_*),\qquad
\mathcal I(|h_t^\sharp|^2)\le Cb\bm e |X|\log^3(2N_*).
\end{equation}
The terms containing $\vartheta_0$ cost at most
$C\vartheta_0k^2/|Y|\le CN_*^{B_*}\vartheta_0k$.
Applying \eqref{mp1} to $|g_t^\sharp|$ therefore gives
\[
\begin{split}
\mathcal I(\bm G)\le C\log^2(2N_*)\Bigg(
N_*^{B_*}\vartheta_0k
+\frac1{|Y|}\int_{-2k}^{2k}\int_{3K}
|g_0(z)|\chi_Y(z-t)M_*\bm G_t(z)\, \rd z\, \rd t\Bigg).
\end{split}
\]
In the double integral put $w=z-t$. For $\bm G_t=\chi_W$, which is independent of $t$, the integral over $w$ is simply the normalized average over $Y$. Apply \eqref{mp2} with $\bm K=|g_0|$.

For the other choice, if $z\in V\in\mathcal V$, then
\[
\{2x-z:x\in V\}\subseteq 3V.
\]
Since $|h_0|\le1$ and $3V\in\mathcal V$, changing variables in the average over $V$ gives
\[
M_*\bm G_{z-w}(z)
\le\frac32M_*\big(\Xi_X^2(\,\cdot+w)\big)(z).
\]
Indeed, using the change of variables $r=2x-z$, we have
\begin{align*}
\frac{1}{|V|}\int_V \Xi_X(2x-z+w)^2\,\rd x
& =
\frac{1}{2|V|}
\int_{\{2x-z:x\in V\}}\Xi_X(r+w)^2\,\rd r \\
& \le
\frac32\frac{1}{|3V|}
\int_{3V}\Xi_X(r+w)^2\,\rd r.
\end{align*}
 Apply \eqref{mp2} and use
$\|\Xi_X^2(\,\cdot+w)\|_1=\|\Xi_X\|_2^2=\bm e |X|$.
Finally, \eqref{nextorder} and \eqref{weightedlevel} imply
\[
N_*^{B_*}\vartheta_0k
\le N_*^{-2B_*-20}k
\le b\min(|W|,\bm e |X|),
\]
so all cutoff errors are absorbed. This proves \eqref{maxmasked}.

\medskip
\noindent\emph{Step 5.}
The Cauchy--Schwarz inequality in $(x,t)$, with measure
$|Y|^{-1}(\vartheta_0+M_*|g_t^\sharp|)\, \rd x\, \rd t$, gives
\[
\begin{split}
&\frac1{|Y|}\int_{-2k}^{2k}\int_K
(\vartheta_0+M_*|g_t^\sharp|)
(\vartheta_0+M_*\chi_W)^{1/2}
(\vartheta_0+M_*|h_t^\sharp|^2)^{1/2}\, \rd x\, \rd t\\
&\hspace{30mm}\le
\mathcal I(\chi_W)^{1/2}\mathcal I(|h_t^\sharp|^2)^{1/2}.
\end{split}
\]
Using the preceding inequality and the estimates in Steps 3 and 4, we bound the absolute value of the left-hand side of \eqref{nestedidentity} by
\[
\frac{C\log^3(2N_*)}{\alpha}
\left(N_*^{22\sigma}\sqrt{v'}\,b
\sqrt{|W|\bm e |X|}\log^3(2N_*)
+N_*^{B_*}\vartheta_0k\right).
\]
By \eqref{weightedlevel} we have
\[
\frac{\sqrt{|W|\bm e |X|}}{\alpha}
=|W|\sqrt{\frac{\bm e |X|}{\alpha^2|W|}}
\le\sqrt8\,\frac{|W|}{\sqrt{\bm e}}.
\]
For the error, we use $\alpha\ge\bm e/2\ge N_*^{-1}/2$, $b|W|\ge N_*^{-B_*-7}k$ and $\Theta\ge3B_*+20$ to obtain
\[
\frac{N_*^{B_*}\vartheta_0k}{\alpha}
\le 2N_*^{B_*+1-\Theta}k\le2N_*^{-2}b|W|.
\]
The remaining logarithmic factor is harmless. Including the errors from Step 1 proves \eqref{relative}.

\subsection{The local bound}\label{sec:iteration_local}

\begin{proposition}\label{localprop}
Let $\mathcal B$ be a finite tree of dyadic intervals with top $I$, containing every interval between one of its members and $I$. Suppose $f,g,h$ are supported in $I$, with $|f|\le\chi_F$ and $|g|,|h|\le1$. Assume that $0<a,b\le1$, $|F|\le a|I|$, and $\av{|g|}{V}\le b$ whenever $V$ contains an interval of $\mathcal B$. For every $\varepsilon>0$,
\begin{equation}\label{local}
\left|\sum_{J\in\mathcal B}\Lambda_J(f,g,h)\right|
\le C_\varepsilon|I|(ab)^{1-\varepsilon}.
\end{equation}
\end{proposition}

\begin{proof}
It suffices to consider $0<\varepsilon<1$. Put
\[
N_*=2+(ab)^{-1},\qquad
\sigma=\varepsilon/100,\qquad
m_*=\lceil1/\sigma\rceil.
\]
Replacing $F$ by $F\cap I$ and enlarging it within $I$ if necessary, we may assume that $F\subseteq I$ and $|F|=a|I|$. Use the fixed list of thresholds
\[
v_i=a^{\,1-i/m_*},\qquad 0\le i\le m_*.
\]
Then $v_0=a$, $v_{m_*}=1$, and
\[
N_*^{-1}\le v_i\le1,\qquad
\frac{v_i}{v_{i-1}}=a^{-1/m_*}\le N_*^{1/m_*}\le N_*^\sigma\quad  (1\le i\le m_*).
\]
The number $m_*+1$ of thresholds depends only on $\varepsilon$.

Choose the cutoff exponents in advance. Set $\Theta_0=3$ and
$B_*^{(0)}=\lceil\max(3,B_{*,0}(3,\sigma))\rceil$, and for $0\le i<m_*$ set
\[
\Theta_{i+1}=3B_*^{(i)}+20,\qquad
B_*^{(i+1)}=
\left\lceil\max\{\Theta_{i+1},B_{*,0}(\Theta_{i+1},\sigma)\}\right\rceil.
\]
All these numbers, and therefore all constants in the finitely many applications of \eqref{relative}, depend only on $\varepsilon$.

\medskip
\noindent\emph{The iteration.}
Set $\mathcal F_0=\{(I,F)\}$. For $0\le i\le m_*$ and each pair $(K,W)\in\mathcal F_i$, perform the selection on $W$ in the subtree $\{J\in\mathcal B:J\subseteq K\}$, with parameters $v_i,B_*^{(i)}$ and first input $f_W=f\chi_W$. Let $\mathcal F_{i+1}$ consist of the resulting pairs of removal intervals and removed sets. The second and third inputs remain $g,h$.

Repeated use of \eqref{splitres} gives
\begin{equation}\label{allres}
\sum_{J\in\mathcal B}\Lambda_J(f,g,h)
=\sum_{i=0}^{m_*}\ \sum_{(K,W)\in\mathcal F_i}
\ \sum_{\substack{J\in\mathcal B\\J\subseteq K}}
\Lambda_J(f_W^J,g,h).
\end{equation}
For a fixed $J$, each set removed on an interval containing $J$ is restored once in the next selection. At $i=m_*$ the threshold is one, and Young's inequality gives
$\|\chi_X*\chi_Y\|_2^2\le|X||Y|^2$, so no further set is removed and $\mathcal F_{m_*+1}=\varnothing$.

To see how the first inputs in \eqref{allres} add up, fix $J$ and a point $y\in F$ with $f(y)\ne0$. Starting with $(I,F)$, consider at each $i$ the unique pair $(K,W)\in\mathcal F_i$ with $J\subseteq K$ and $y\in W$, as long as it exists. If $y$ is removed on some $L$ with $J\subseteq L\subseteq K$, then $f_W^J(y)=0$ and exactly one pair $(L,W^\prime)\in\mathcal F_{i+1}$ satisfies $J\subseteq L$ and $y\in W^\prime$. Otherwise $f_W^J(y)=f(y)$ and there is no such pair in $\mathcal F_{i+1}$. In particular, removals on intervals not containing $J$ do not affect $f_W^J(y)$. The second alternative always holds at the final threshold, so the coefficients of $f(y)$ sum to one, including for points that reach a stopping interval. No averaging weight is passed on to the next selection.

For each fixed $i$ the sets $W$ are disjoint, so
\[
\sum_{(K,W)\in\mathcal F_i}|W|\le a|I|\qquad(0\le i\le m_*).
\]

\medskip
\noindent\emph{The initial selection.}
First use Lemma~\ref{mismatch}. To estimate the resulting residual sum, group the intervals $J$ according to the least dyadic number $d$ greater than or equal to
$\sup_{V\supseteq J}\av{\chi_F}{V}$.
This supremum is at least $a$, since $I$ is one of the admissible intervals. Thus the number of groups is $O(\log(2N_*))$ and all their density parameters exceed $N_*^{-3}$. For a fixed $d$, the maximal members of its group are disjoint and have total length at most
$C\min(1,a/d)|I|$, by the weak-type bound for $M\chi_F$.
Apply Proposition~\ref{prop:residual} to these tops with $c=b$ and $\omega=1$. The geometric sum
\[
\sum_d\sqrt d\min(1,a/d)\le C\sqrt a
\]
then bounds the contribution for $i=0$ by
\[
C_\varepsilon|I|\Big(
(N_*^\sigma+\log(2N_*))ab
+N_*^{22\sigma}b\sqrt{v_0a}
+N_*^{-3}\log(2N_*)\Big)
 \le C_\varepsilon N_*^{22\sigma}ab|I|.
\]
Here $v_0=a$ and $N_*^{-1}\le ab$.

\medskip
\noindent\emph{The subsequent selections.}
For $(K,W)\in\mathcal F_i$, $1\le i\le m_*$, the set $W$ was removed at threshold $v_{i-1}$ with $\bm e>v_{i-1}$. The new selection on $W$ has threshold $v_i$, so
\[
\frac{v_i}{\bm e}\le\frac{v_i}{v_{i-1}}\le N_*^\sigma.
\]
Estimate \eqref{relative}, with the predetermined cutoff exponents, bounds its residual contribution by
$C_\varepsilon N_*^{24\sigma}b|W|$; logarithmic factors are absorbed into the remaining power of $N_*^\sigma$.
The weights in \eqref{nestedidentity} are used only on this residual contribution.

Summing in \eqref{allres} and using the disjointness of the sets $W$ for each fixed $i$ and the fact that $m_*$ depends only on $\varepsilon$, we obtain
\[
\left|\sum_{J\in\mathcal B}\Lambda_J(f,g,h)\right|
\le C_\varepsilon N_*^{24\sigma}ab|I|.
\]
Finally $N_*\le3/(ab)$ and $24\sigma<\varepsilon$, so this is at most
$C_\varepsilon|I|(ab)^{1-\varepsilon}$. This proves \eqref{local}.
\end{proof}

\begin{corollary}\label{signedlocal}
Under the hypotheses of Proposition~\ref{localprop}, for any complex numbers $\varepsilon_J$ with $|\varepsilon_J|\le1$,
\[
\left|\sum_{J\in\mathcal B}\varepsilon_J\Lambda_J(f,g,h)\right|
\le C_\varepsilon |I|(ab)^{1-\varepsilon}.
\]
\end{corollary}
\begin{proof}
Keep the same coefficient $\varepsilon_J$ in every occurrence of the form indexed by $J$. The selection, choice of parameter intervals and density grouping are independent of these coefficients. The errors in Lemma~\ref{mismatch} and those due to spatial restriction are bounded by sums of absolute values, and the packet estimates bound sums of absolute products, so multiplication by $\varepsilon_J$ cannot increase those bounds. The averaging identity \eqref{nestedidentity} holds term by term, and the telescoping identity \eqref{allres} is likewise valid separately for each $J$. Thus the estimates in the proof of Proposition~\ref{localprop} apply with unchanged constants. Here the coefficient $\varepsilon_J$ is the same for all frequency packets associated with $J$.
\end{proof}

\endgroup

\begingroup
\section{Summation over densities and interpolation}\label{sec:end}

\subsection{Proof of Proposition~\ref{major}} \label{sec:end_major}
\begin{proof}
It suffices to consider $0<\varepsilon<1/2$, since $|A||B|\le1$. As in Section~\ref{sec:local}, we first take $A,B,E$ bounded and $|h|\le\chi_{E'}$. For $r\le4C_0$ apply Proposition~\ref{localprop} to the functions restricted to each $I$, with density bounds $\min(1,2r|A|)$ and $\min(1,2r|B|)$ given by \eqref{caps}. By \eqref{toplength_spatial} the resulting bound at this $r$ is at most
\[
C_\varepsilon r^{-1}(r^2|A||B|)^{1-\varepsilon}=C_\varepsilon r^{1-2\varepsilon}(|A||B|)^{1-\varepsilon}.
\]
The sum over dyadic $r\le4C_0$ converges since $1-2\varepsilon>0$. The localization errors and the sum over $r>4C_0$ are bounded by $C|A||B|$, by Section~\ref{sec:local_density}. This proves the assertion for \eqref{finite}, by choosing $h=\chi_{E'}\overline{\sgn H_{\bm{S}}(f,g)}$, which gives the integral of the absolute value.
\par
We give the details of the limiting argument. Use the multiplier representation of \eqref{definition}. Put $\Phi(\xi)=\sum_{j\ge0}\varphi(2^j\xi)$ for $\xi\ne0$ and $\Phi(0)=1$. This is a smooth compactly supported function, equal to one near zero. The multiplier of $H_{\bm{S}}$ is that of $H$ times
\[
\Phi\big(2^{j_0}(\xi_1-\xi_2)\big)-\Phi\big(2^{j_1+1}(\xi_1-\xi_2)\big).
\]
Multiplying the multiplier of $H$ by the function $\Phi(s(\xi_1-\xi_2))$ corresponds to integrating $H(f(\cdot-y),g(\cdot+y))$ against $\check\Phi(y/s)\, \rd y/s$. This identity follows by Fourier inversion for Schwartz functions. The classical estimate \eqref{normbound} for $p_1=p_2=2$ \cite{lacey1999calderon} and translation invariance of the norms therefore give
\[
\|H_{\bm{S}}(f,g)\|_1\le 2C_{2,2}\|\check\Phi\|_1\|f\|_2\|g\|_2
\]
uniformly in $j_0,j_1$. The identity extends by density, since each finite sum is continuous from $L^2\times L^2$ to $L^1$.
\par
For Schwartz inputs $H_{\bm{S}}(f,g)$ converges to $H(f,g)$ in $L^2$ as $j_0\to-\infty$ and $j_1\to\infty$, by dominated convergence in frequency with majorant $C|\widehat f|*|\widehat g|$. Approximation in $L^2$ of the two inputs, the uniform bound just proved and $|E'|\le1$ give convergence in $L^1(E')$ for the inputs in the proposition.
\par
For unbounded sets, put $I_R=[-R,R]$, $f_R=f\chi_{I_R}$, $g_R=g\chi_{I_R}$ and $E'_R=E'\cap I_R$. We apply the argument of Section~\ref{sec:local_density} with
\[
 \bm D_R=\frac{\chi_{A\cap I_R}}{|A|}+\frac{\chi_{B\cap I_R}}{|B|}.
\]
Indeed, $\|\bm D_R\|_1\le2$ and $M\bm D_R\le C_0$ on $E'_R$, so the preceding estimates hold with the original upper bounds $|A|,|B|$. By the $L^2\times L^2\to L^1$ bound, $H(f_R,g_R)$ converges to $H(f,g)$ in $L^1$. Thus
\[
 \int_{E'_R}|H(f,g)|\,\rd x
 \le C_\varepsilon (|A||B|)^{1-\varepsilon}
     +\|H(f,g)-H(f_R,g_R)\|_1.
\]
Letting $R\to\infty$ and using monotone convergence gives \eqref{majorbound}. The same argument applies to $H_{\bm S}$.
\end{proof}

\subsection{Restricted estimates} \label{sec:end_restricted}
For a finite set $\bm S$ of consecutive dyadic scales and coefficients $|\varepsilon_J|\le1$, let
\[
T_{\varepsilon,\bm S}(f,g)(x)=\sum_{|J|\in\bm S}\varepsilon_J\rho_J(x)H_{|J|}(f,g)(x).
\]
Under the hypotheses of Proposition~\ref{major}, the preceding proof with Corollary~\ref{signedlocal} in place of Proposition~\ref{localprop} gives
\[
 \int_{E'}|T_{\varepsilon,\bm S}(f,g)(x)|\, \rd x\le C_\varepsilon (|A||B|)^{1-\varepsilon}
\]
uniformly in the coefficients and in $\bm S$. Indeed, the large-density contributions and the errors incurred by restricting the functions to the tops were estimated in absolute value. To deduce strong-type estimates by the argument below, one would also need uniform bounds in the classical range for these spatially signed forms, in particular when the input sets have different relative sizes. Such bounds do not follow from the translation-invariant BHT theorem alone.
\par
We now return to $H$. We claim that for every $0<\upsilon_1,\upsilon_2<1$, all measurable sets $A,B$ of finite measure, all functions $f,g$ with $|f|\le\chi_A$, $|g|\le\chi_B$ and all $\vartheta>0$ we have
\begin{equation}\label{pair}
\vartheta\, \big|\{x\in\R:|H(f,g)(x)|>\vartheta\}\big|^{\upsilon_1+\upsilon_2}
\le C_{\upsilon_1,\upsilon_2}|A|^{\upsilon_1}|B|^{\upsilon_2}.
\end{equation}
It suffices to treat sets of positive finite measure. For $\upsilon_1+\upsilon_2<3/2$ this follows from the theorem of Lacey and Thiele \cite{lacey1997p, lacey1999calderon} at the exponents $p_1=1/\upsilon_1$, $p_2=1/\upsilon_2$ and Chebyshev's inequality.
\par
Otherwise let $E$ be any measurable subset of the level set in \eqref{pair} with positive finite measure.  Replace $f(x),g(x)$ by $f(|E|x),g(|E|x)$ and each set $A,B,E$ by its dilation by the factor $|E|^{-1}$, so that the new output set has measure one. The operator commutes with simultaneous dilations, first on Schwartz functions and then by $L^2$ approximation, and the inequality \eqref{pair} is invariant under such dilations. In the following four cases we use $A,B,E$ to denote the dilated sets, so that $|E|=1$; their original measures are restored after the case analysis.
\begin{enumerate}[(i)]
\item If $|A|,|B|\le1$, use Proposition~\ref{major} with $1-\varepsilon\ge\max(\upsilon_1,\upsilon_2)$. Since $|H(f,g)|>\vartheta$ on $E'\subseteq E$ and $|E'|\geq1/2$, we obtain $\vartheta/2\le C_\varepsilon(|A||B|)^{1-\varepsilon}\le C_\varepsilon |A|^{\upsilon_1}|B|^{\upsilon_2}$.
\item If $|A|\ge1\ge |B|$, use the classical estimate at reciprocal input exponents $(1/3,\upsilon_2)$, whose sum is less than $3/2$. It gives $\vartheta\le C_{\upsilon_2} |A|^{1/3}|B|^{\upsilon_2}\le C_{\upsilon_2} |A|^{\upsilon_1} |B|^{\upsilon_2}$, since $\upsilon_1>1/2$ in the present case $\upsilon_1+\upsilon_2\geq3/2$.
\item If $|B|\ge1\ge |A|$, use the reciprocal input exponents $(\upsilon_1,1/3)$ in the same way.
\item If $|A|,|B|\ge1$, use the reciprocal input exponents $(1/2,1/2)$, noting that $\upsilon_1,\upsilon_2>1/2$.
\end{enumerate}
The classical extensions agree on these inputs, by simultaneous approximation in the indicated spaces and in $L^2$.

In cases (ii)--(iv), if $1/r_1,1/r_2$ are the indicated reciprocal input exponents, Chebyshev's inequality gives $\vartheta\le C\|f\|_{r_1}\|g\|_{r_2}$ since $|E|=1$. Undoing the dilation gives $\vartheta|E|^{\upsilon_1+\upsilon_2}\le C_{\upsilon_1,\upsilon_2}|A|^{\upsilon_1}|B|^{\upsilon_2}$, and taking the supremum over $E$ proves \eqref{pair}.
\par

\subsection{Interpolation and the infinite input exponents}\label{sec:end_main}

\begin{proof}[Proof of Theorem~\ref{main}]
First suppose $p_1,p_2<\infty$, and put
$\upsilon_i=1/p_i$. Choose $\eta>0$ so small that the three points
\[
 (\upsilon_1-\eta,\upsilon_2-\eta),\qquad
 (\upsilon_1+2\eta,\upsilon_2-\eta),\qquad
 (\upsilon_1-\eta,\upsilon_2+2\eta)
\]
lie in $(0,1)^2$. Their centroid is $(\upsilon_1,\upsilon_2)$.
At each vertex, \eqref{pair} supplies a restricted weak-type estimate
whose reciprocal output exponent is the sum of the two coordinates.
The multilinear Marcinkiewicz theorem, in the form of
\cite[Corollary~1.1]{grafakos2012multilinear}, therefore gives
\eqref{normbound}. To verify the determinant conditions in that corollary, take as columns the two reciprocal input coordinates and a column of ones, with one row for each vertex. The determinant has absolute value $9\eta^2$. Replacing either input column by the reciprocal output coordinates preserves this absolute value, since the new column is the sum of the two input columns. Changing column signs also leaves the absolute value unchanged. Thus all the required determinants are nonzero. The barycentric weights are $1/3$, all input exponents are finite, and the H\"older condition holds with equality.
The result includes $p<1$ and gives the bounded extension from simple
functions to $L^{p_1}\times L^{p_2}$. On Schwartz inputs it agrees with
\eqref{definition}, by simultaneous approximation in the input spaces
and in $L^2$, using the classical $L^2\times L^2\to L^1$ bound to
identify the limit.

For completeness, suppose $p_1=\infty$ and $p_2=p=r\in(1,\infty)$.
For Schwartz functions, writing $u$ for the integration variable in \eqref{definition} and setting $y=x-u$, $t=-2u$, we obtain
\[
 \int_{\R}H(f,g)h\, \rd x=-\int_{\R}fH_{1,1/2}(g,h)\, \rd x,
 \qquad
 H_{1,1/2}(g,h)(y)=\frac1\pi\operatorname{p.v.}
 \int_{\R}g(y-t)h(y-t/2)\,\frac{\rd t}{t}.
\]
The classical theorem for this nondegenerate adjoint transform
\cite[Theorem~1]{lacey1999calderon} gives
\[
 \|H_{1,1/2}(g,h)\|_1\le C_r\|g\|_r\|h\|_{r'}.
\]
For $f\in L^\infty$, the right side of the pairing consequently defines
a bounded functional on $L^{r'}$, and hence an element of $L^r$ with
norm at most $C_r\|f\|_\infty\|g\|_r$. This defines the required
extension without an approximation assertion in $L^\infty$.
Antisymmetry gives the case $p_2=\infty$. The case of two infinite
input exponents is excluded by $p<\infty$.
\end{proof}

\endgroup

\section{Applications to ergodic theory, number theory and complex analysis}
\label{sec:applications}

We derive consequences of Theorem~\ref{main} for ergodic sums, arithmetic progressions and ordered analytic products. Throughout,
\begin{equation}\label{eq:app-range}
1<p_1,p_2\le\infty,\qquad 1/2<p<\infty,\qquad 1/p=1/p_1+1/p_2.
\end{equation}
We use counting measure on $\Z$, normalized Haar measure on
$\mathbb T^d=(\R/\Z)^d$, and the notation $e(t)=\exp(2\pi i t)$.

\subsection{Discrete estimates with sharp truncations}
\label{sec:app-discrete}

For sequences $a,b$ indexed by $\Z$ and $N\in\N$, $N\ge1$, set
\begin{equation*}
 D_N(a,b)(k)=\sum_{1\le |n|\le N}\frac{a(k-n)b(k+n)}{n}.
\end{equation*}
For finitely supported sequences we also write $D(a,b)$ for the sum over
all $n\ne0$.

\begin{proposition}\label{prop:app-discrete}
Under the exponent conditions \eqref{eq:app-range}   we have 
\begin{equation}\label{eq:app-discrete-bound}
 \sup_{N\ge1}\|D_N(a,b)\|_{\ell^p}
 \le C_{p_1,p_2}\|a\|_{\ell^{p_1}}\|b\|_{\ell^{p_2}}.
\end{equation}
The same estimate holds for $D$ on finitely supported sequences.
\end{proposition}

\begin{proof}
We first obtain the estimate for $D$. Fix $\delta=1/8$ and, initially for
finitely supported $a,b$, put
\[
 F(x)=\sum_{j\in\Z}a(j)\chi_{[j-\delta,j+\delta]}(x),\qquad
 G(x)=\sum_{j\in\Z}b(j)\chi_{[j-\delta,j+\delta]}(x).
\]
If $x=k+u$, $|u|\le\delta/2$, and $r=\delta-|u|$, direct integration gives
\begin{equation}\label{eq:app-discretization}
 \pi H(F,G)(k+u)
 =\sum_{n\ne0}a(k-n)b(k+n)
       \log\left|\frac{n+r}{n-r}\right|.
\end{equation}
The interval indices must sum to $2k$ since their sum differs from $2k$ by at most $3\delta<1$. The corresponding integration interval is $[n-r,n+r]$ and the central term vanishes by symmetry.

To see that \eqref{eq:app-discretization} holds almost everywhere for the classical $L^2\times L^2\to L^1$ extension, smooth the two step functions by compactly supported approximate identities with supports in $[-\delta/4,\delta/4]$. For $|u|\le\delta/2$, the smoothed inputs are constant on $[k+u-\delta/4,k+u+\delta/4]$, so the principal value over $|y|<\delta/4$ vanishes. Away from this interval, dominated convergence applies. The classical bound identifies the resulting limit in $L^1$.

If $p_1=\infty$, pair the transforms of the smoothed inputs with a Schwartz function $h$ as in Section~\ref{sec:end_main}. The approximations to $G$ converge also in $L^{p_2}$, so the corresponding adjoint transforms converge in $L^1$. Since the approximations to $F$ are uniformly bounded and converge almost everywhere, the pairing passes to the limit. Thus the extension defined by duality agrees here with the classical extension. The case $p_2=\infty$ follows by antisymmetry.

Uniformly for $\delta/2\le r\le\delta$ and $n\ne0$,
\[
 \frac1{2r}\log\left|\frac{n+r}{n-r}\right|
 =\frac1n+O(|n|^{-3}).
\]
The error operator is bounded by a constant times
$\sum_{n\ne0}|n|^{-3}|a(k-n)b(k+n)|$. For $p\ge1$, its $\ell^p$ bound
follows from Minkowski's and H\"older's inequalities. For $p<1$, use
the $p$-triangle inequality, H\"older in $k$, and
$\sum_{n\ne0}|n|^{-3p}<\infty$.
We now integrate in $u$ and sum in $k$. By \eqref{eq:app-discretization} and the preceding error estimate, using the $p$-triangle inequality when $p<1$, we obtain
\[
 \delta\|D(a,b)\|_{\ell^p}^p
 \le C_p\delta^{-p}\|H(F,G)\|_p^p
      +C_p\delta\|a\|_{\ell^{p_1}}^p\|b\|_{\ell^{p_2}}^p.
\]
Since the supporting intervals in the definitions of $F$ and $G$ are pairwise disjoint, we have
\[
 \|F\|_{p_1}=(2\delta)^{1/p_1}\|a\|_{\ell^{p_1}},\qquad
 \|G\|_{p_2}=(2\delta)^{1/p_2}\|b\|_{\ell^{p_2}},
\]
where $1/\infty=0$. Theorem~\ref{main} now gives
\begin{equation}\label{eq:app-discrete-full}
 \|D(a,b)\|_{\ell^p}
 \le C_{p_1,p_2}\|a\|_{\ell^{p_1}}\|b\|_{\ell^{p_2}}.
\end{equation}

We next record a bound for a single positive averaging scale. For a fixed
$c\ge1$, let
\[
 A_{N,c}(a,b)(k)=\frac1N\sum_{|n|\le cN}|a(k-n)b(k+n)|.
\]
Then
\begin{equation}\label{eq:app-single-average}
 \|A_{N,c}(a,b)\|_{\ell^p}
 \le C_{c,p_1,p_2}\|a\|_{\ell^{p_1}}\|b\|_{\ell^{p_2}},
\end{equation}
uniformly in $N\ge1$. For $p\ge1$ this follows immediately by Minkowski's
and H\"older's inequalities. Suppose $1/2<p<1$, and set $s=p/(1-p)>1$. Partition $\Z$
into consecutive $N$-point intervals $I_j$, and enlarge each to
$J_j=I_j+[-\lceil cN\rceil,\lceil cN\rceil]$. Write
$a_j=a\chi_{J_j}$ and $b_j=b\chi_{J_j}$. On $I_j$,
\[
 A_{N,c}(a,b)(k)\le N^{-1}(|a_j|*|b_j|)(2k).
\]
Since $1+1/s=1/p_1+1/p_2$ and $1/p-1/s=1$, Young's inequality gives
\[
 \|\chi_{I_j}A_{N,c}(a,b)\|_{\ell^p}
 \le N^{-1}N^{1/p-1/s}\|a_j\|_{\ell^{p_1}}\|b_j\|_{\ell^{p_2}}
 =\|a_j\|_{\ell^{p_1}}\|b_j\|_{\ell^{p_2}}.
\]
Raise this to the $p$th power and sum in $j$. H\"older with exponents
$p_1/p$ and $p_2/p$, followed by the bounded overlap of the $J_j$, proves
\eqref{eq:app-single-average}.

Finally, use the same $N$-point output intervals, now with
$J_j=I_j+[-N,N]$. For $k\in I_j$, the terms of $D_N(a,b)(k)$ are all
present in $D(a_j,b_j)(k)$, and the additional terms have
$N<|n|<2N$. Consequently
\[
 D_N(a,b)(k)=D(a_j,b_j)(k)-R_j(k),\qquad
 |R_j(k)|\le A_{N,2}(a,b)(k).
\]
Apply \eqref{eq:app-discrete-full} on each block and sum $p$th powers,
using H\"older and bounded overlap as above. If an input exponent is
infinite, take a supremum for that factor and sum the other one.
Estimate the remainder by \eqref{eq:app-single-average}. This proves
\eqref{eq:app-discrete-bound} for finitely supported inputs. For general
inputs, truncate the sequences and use Fatou's lemma.
\end{proof}

\subsection{Singular ergodic sums and quadratic weights}
\label{sec:app-ergodic}

Let $(X,\Sigma,\mu)$ be a complete probability space and let $T$ be an invertible measure-preserving transformation such that both $T$ and $T^{-1}$ are measurable. Define
\begin{equation}\label{eq:app-ergodic-def}
 \mathcal H_N^T(f,g)(x)
 =\sum_{1\le |n|\le N}\frac{f(T^{-n}x)g(T^n x)}{n}.
\end{equation}
\begin{theorem}\label{thm:app-ergodic}
For $p_1,p_2,p$ as in \eqref{eq:app-range} there is a constant $C_{p_1,p_2}$ such that for
$f\in L^{p_1}(X)$, $g\in L^{p_2}(X)$ one has
\begin{equation}\label{eq:app-ergodic-bound}
 \sup_{N\ge1}\|\mathcal H_N^T(f,g)\|_{L^p(X)}
 \le C_{p_1,p_2}\|f\|_{L^{p_1}(X)}\|g\|_{L^{p_2}(X)}.
\end{equation}
Moreover, $\mathcal H_N^T(f,g)$ converges in the $L^p$ quasi-norm as
$N\to\infty$. Its limit defines a bounded bilinear operator with the
same estimate. The constant is independent of the system.
\end{theorem}

\begin{proof}
We use Calder\'on's transference argument \cite{calderon1968ergodic}. Fix integers $N,L\ge1$ and set
\[
 a_x(j)=f(T^j x)\chi_{[-L-N,L+N]}(j),\qquad
 b_x(j)=g(T^j x)\chi_{[-L-N,L+N]}(j).
\]
For $|k|\le L$,
$D_N(a_x,b_x)(k)=\mathcal H_N^T(f,g)(T^k x)$.
For $p_1<\infty$, invariance of $\mu$ gives
\[
 \int_X \|a_x\|_{\ell^{p_1}}^{p_1}\,\rd\mu(x)
 =(2L+2N+1)\|f\|_{p_1}^{p_1},
\]
whereas for $p_1=\infty$ we have $\|a_x\|_{\ell^\infty}\le\|f\|_\infty$ almost everywhere. The analogous estimates hold for $b_x$. Applying Proposition~\ref{prop:app-discrete} to these sequences, raising to the $p$th power, integrating in $x$ and using H\"older's inequality and invariance, we obtain
\[
(2L+1)\|\mathcal H_N^T(f,g)\|_p^p
\le C^p(2L+2N+1)\|f\|_{p_1}^p\|g\|_{p_2}^p.
\]
Letting $L\to\infty$ proves \eqref{eq:app-ergodic-bound}.

For bounded functions, Demeter's theorem \cite[Theorem~1.2]{demeter2007pointwise}, applied with $T^{-1}$ to match the convention in \eqref{eq:app-ergodic-def}, gives almost-everywhere convergence. Applying the uniform bound with exponents $2r,2r$, $r>\max(p,1)$, gives uniform integrability of the $p$th powers, since
\[
 \int_{\{|u|>M\}}|u|^p\,\rd\mu\le M^{p-r}\|u\|_r^r.
\]
It follows that the sums converge in $L^p$. If $p_1,p_2<\infty$, approximate both inputs by bounded functions. If one exponent is infinite, keep the associated function fixed and approximate the other by $L^\infty$ functions. Bilinearity, the uniform bound and completeness of $L^p$ (with metric $\|u-v\|_p^p$ for $p<1$) give convergence and the bound for the limit.
\end{proof}

There is also an extension with quadratic arithmetic weights.
\begin{corollary}\label{cor:app-ergodic-quadratic}
For $\theta\in\R$, put
\[
 \mathcal H_N^{T,\theta}(f,g)(x)
 =\sum_{1\le |n|\le N}\frac{e(\theta n^2)}{n}
       f(T^{-n}x)g(T^n x).
\]
Then
\begin{equation}\label{eq:app-ergodic-quadratic-bound}
 \sup_{\theta\in\R}\sup_{N\ge1}
 \|\mathcal H_N^{T,\theta}(f,g)\|_p
 \le C_{p_1,p_2}\|f\|_{p_1}\|g\|_{p_2}.
\end{equation}
For each fixed $\theta$, the sums converge in $L^p$ and, for bounded inputs, also almost everywhere.
\end{corollary}

\begin{proof}
On $X\times\mathbb T^2$, with completed product probability measure, consider the
invertible measure-preserving skew product
\[
 S_\theta(x,u,v)=(Tx,u+\theta,v+u).
\]
For every $n\in\Z$,
\[
 S_\theta^n(x,u,v)
 =\left(T^n x,u+n\theta,v+nu+\frac{n(n-1)}2\theta\right).
\]
Take $F(x,u,v)=f(x)e(v)$ and $G(x,u,v)=g(x)e(v)$. Then
\[
 F(S_\theta^{-n}(x,u,v))G(S_\theta^n(x,u,v))
 =e(2v+\theta n^2)f(T^{-n}x)g(T^n x).
\]
Thus $\mathcal H_N^{S_\theta}(F,G)=e(2v)\mathcal H_N^{T,\theta}(f,g)$,
and the input norms and output quasi-norm are unchanged.
Theorem~\ref{thm:app-ergodic} gives the bound and convergence in $L^p$.
For bounded inputs, apply Demeter's theorem on the product system and
then use Fubini's theorem to obtain almost-everywhere convergence.
\end{proof}

The suprema in \eqref{eq:app-ergodic-bound} and
\eqref{eq:app-ergodic-quadratic-bound} are outside the $L^p$ quasi-norm.
The argument does not give a maximal or variation estimate in the new
range, or a common set of full measure on which convergence holds for
all real $\theta$.

\subsection{Weighted arithmetic progressions}
\label{sec:app-progressions}

For finite sets $A,B\subset\Z$, define
\begin{equation*}
 S_{A,B;N,\theta}(k)
 =\sum_{n=1}^N\frac{e(\theta n^2)}{n}
 \bigl[\chi_A(k-n)\chi_B(k+n)-\chi_B(k-n)\chi_A(k+n)\bigr].
\end{equation*}
\begin{corollary}\label{cor:app-progressions}
For every $p>1/2$,
\begin{align}
 \sum_{k\in\Z}|S_{A,B;N,\theta}(k)|^p
 &\le C_p\sqrt{(\#A)(\#B)},\label{eq:app-ap-moment}\\
 \#\{k:|S_{A,B;N,\theta}(k)|>\lambda\}
 &\le C_p\lambda^{-p}\sqrt{(\#A)(\#B)},\qquad \lambda>0.
 \label{eq:app-ap-distribution}
\end{align}
The constants are independent of $N$, $\theta$, and the sets.
\end{corollary}

\begin{proof}
For sequences $a,b$ indexed by $\Z$, put
\[
 D_{N,\theta}(a,b)(k)
 =\sum_{1\le|n|\le N}e(\theta n^2)\frac{a(k-n)b(k+n)}n.
\]
Writing $M_\theta a(j)=e(\theta j^2/2)a(j)$, the identity
$(k-n)^2+(k+n)^2=2k^2+2n^2$ gives
\begin{equation*}
 D_{N,\theta}(a,b)(k)
 =e(-\theta k^2)D_N(M_\theta a,M_\theta b)(k).
\end{equation*}
Multiplication by these unimodular factors preserves the sequence quasi-norms. Pairing the terms with indices $n$ and $-n$, we have $S_{A,B;N,\theta}=D_{N,\theta}(\chi_A,\chi_B)$. Apply
Proposition~\ref{prop:app-discrete} with $p_1=p_2=2p$, $a=\chi_A$,
$b=\chi_B$, and raise the result to the $p$th power to obtain
\eqref{eq:app-ap-moment}. Chebyshev's inequality gives
\eqref{eq:app-ap-distribution}.
\end{proof}

For finite sets $A,B$ the signed sums stabilize as $N\to\infty$, since a nonzero summand requires $2n=|a-b|$ for some $a\in A$, $b\in B$. Thus the estimates hold also for the full sums.

\subsection{An ordered product on the torus}
\label{sec:app-torus}
If
\[
 P(z)=\sum_{\nu\in\Z^d}a_\nu e(\nu\cdot z),\qquad
 Q(z)=\sum_{\mu\in\Z^d}b_\mu e(\mu\cdot z)
\]
are trigonometric polynomials and $v\in\R^d$, define
\begin{equation*}
 \mathcal O_v(P,Q)(z)
 =\sum_{v\cdot\nu<v\cdot\mu}a_\nu b_\mu e((\nu+\mu)\cdot z).
\end{equation*}
Pairs for which $v\cdot\nu=v\cdot\mu$ are excluded.

\begin{proposition}\label{prop:app-order}
For the exponents in \eqref{eq:app-range},
\begin{equation}\label{eq:app-order-bound}
 \|\mathcal O_v(P,Q)\|_{L^p(\mathbb T^d)}
 \le C_{p_1,p_2}
       \|P\|_{L^{p_1}(\mathbb T^d)}\|Q\|_{L^{p_2}(\mathbb T^d)}.
\end{equation}
The constant is independent of $d$, $v$, and the polynomial spectra.
In particular, no lower bound for the nonzero gaps
$|v\cdot(\nu-\mu)|$ is required.
\end{proposition}

\begin{proof}
For $\tau>0$ define on the real line
\[
 L_\tau(f,g)(x)
 =\frac12\left[f(x)g(x)-i e(-\tau x)
                   H(e(\tau\,\cdot)f,g)(x)\right].
\]
Theorem~\ref{main}, H\"older's inequality, and the quasi-triangle
inequality give an $L^{p_1}\times L^{p_2}\to L^p$ bound uniform in
$\tau$. The modulation of $f$ replaces the multiplier of $H$ by $-i\sgn(\xi+\tau-\eta)$ and the demodulation restores the output frequency $\xi+\eta$. Multiplication by $-i$ therefore gives $-\sgn(\xi+\tau-\eta)$, so the multiplier of $L_\tau$ is
\[
 \frac{1-\sgn(\xi-\eta+\tau)}2.
\]
Choose $\tau$ smaller than every nonzero gap
$|v\cdot(\nu-\mu)|$ occurring in the two finite spectra; if all gaps
vanish, any positive $\tau$ will do. The strict inequalities
$v\cdot\nu+\tau<v\cdot\mu$ and $v\cdot\nu<v\cdot\mu$ are then
equivalent, and none of the shifted gaps is zero.

Fix a nonzero Schwartz function $\phi$ with
$\supp\widehat\phi\subset[-1,1]$. Choose $\varepsilon>0$ so small that
$2\varepsilon<|v\cdot\nu-v\cdot\mu+\tau|$ for every pair in the
spectra. For $z\in\mathbb T^d$, put
\[
 f_z(x)=\phi(\varepsilon x)P(z+vx),\qquad
 g_z(x)=\phi(\varepsilon x)Q(z+vx).
\]
The multiplier of $L_\tau$ is constant on each product of the frequency
supports in these expansions. It follows that
\begin{equation*}
 L_\tau(f_z,g_z)(x)
 =\phi(\varepsilon x)^2\mathcal O_v(P,Q)(z+vx).
\end{equation*}
Apply the real-line bound, raise to the $p$th power, and integrate in $z$.
If $p_1=\infty$, we use $\|f_z\|_\infty\le\|\phi\|_\infty\|P\|_\infty$ before integrating, and similarly for $g_z$ if $p_2=\infty$. H\"older's inequality in $z$, with exponents $p_1/p,p_2/p$, and translation invariance
of Haar measure yield
\begin{align*}
 \|\phi(\varepsilon\,\cdot)^2\|_p^p
       \|\mathcal O_v(P,Q)\|_{L^p(\mathbb T^d)}^p 
 \le C_{p_1,p_2}^p
       \|\phi(\varepsilon\,\cdot)\|_{p_1}^p
       \|\phi(\varepsilon\,\cdot)\|_{p_2}^p
       \|P\|_{p_1}^p\|Q\|_{p_2}^p.
\end{align*}
The powers of $\varepsilon$ on both sides equal $-1$ and cancel.
The remaining factor
$\|\phi\|_{p_1}\|\phi\|_{p_2}/\|\phi^2\|_p$ depends only on the
exponents and the fixed function $\phi$.
This proves \eqref{eq:app-order-bound}.
\end{proof}

\subsection{The triangular Cauchy product in Hardy spaces}
\label{sec:app-hardy}

For $0<q<\infty$, the Hardy space $H^q(\mathbb D)$ has quasi-norm
\[
 \|F\|_{H^q}
 =\sup_{0<r<1}\left(\int_{\mathbb T}|F(re(t))|^q\, \rd t\right)^{1/q};
\]
$H^\infty(\mathbb D)$ has the supremum norm. For analytic polynomials
$F(w)=\sum_{j\ge0}a_jw^j$ and $G(w)=\sum_{k\ge0}b_kw^k$, define the
triangular Cauchy product
\begin{equation}\label{eq:app-hardy-def}
 \mathcal P_{\mathrm{triangle}}(F,G)(w)=\sum_{0\le j<k}a_jb_k w^{j+k}.
\end{equation}
\begin{corollary}\label{cor:app-hardy}
The operator \eqref{eq:app-hardy-def} extends to a bounded bilinear map
\[
 \mathcal P_{\mathrm{triangle}}:H^{p_1}(\mathbb D)\times H^{p_2}(\mathbb D)
 \longrightarrow H^p(\mathbb D)
\]
for all exponents in \eqref{eq:app-range}, and
\begin{equation*}
 \|\mathcal P_{\mathrm{triangle}}(F,G)\|_{H^p}
 \le C_{p_1,p_2}\|F\|_{H^{p_1}}\|G\|_{H^{p_2}}.
\end{equation*}
The Taylor coefficient of order $\ell$ is
$\sum_{j+k=\ell,\ j<k}a_jb_k$.
\end{corollary}

\begin{proof}
Apply Proposition~\ref{prop:app-order} with $d=1$, $v=1$ to boundary polynomials. For finite input exponents use polynomial density and completeness; continuity of Taylor coefficients identifies the limit. For an infinite exponent use analytic Fej\'er means, which do not increase the $H^\infty$ norm, and approximate the other input in norm by analytic polynomials. The outputs are bounded in reflexive $H^p$ ($p>1$); any weak limit has the prescribed coefficients, which determine it uniquely. Weak lower semicontinuity gives the bound and the coefficient formula gives bilinearity.
\end{proof}

\subsection{Dirichlet series and ordered divisor convolutions}
\label{sec:app-dirichlet}

For a Dirichlet polynomial $F(s)=\sum_{n=1}^{N} a_n n^{-s}$ and $0<q<\infty$,
define
\begin{equation*}
 \|F\|_{\mathcal H^q}
 =\left(\lim_{R\to\infty}\frac1{2R}
       \int_{-R}^R|F(it)|^q\, \rd t\right)^{1/q}.
\end{equation*}
The space $\mathcal H^q$ is the completion of Dirichlet polynomials in
this quasi-norm. Enumerate the primes as $q_1,q_2,\ldots$ and choose $d$ so that every prime factor of an integer $1\le n\le N$ belongs to $\{q_1,\ldots,q_d\}$. Write $n=\prod_{j=1}^dq_j^{\nu_j(n)}$ and $\nu(n)=(\nu_1(n),\ldots,\nu_d(n))$. The Bohr lift of $F$ is
\[
 \mathcal B F(z)=\sum_{n=1}^{N} a_n e(\nu(n)\cdot z).
\]
We have
\begin{equation}\label{eq:app-bohr-norm}
 \|F\|_{\mathcal H^q}
 =\|\mathcal B F\|_{L^q(\mathbb T^d)}.
\end{equation}
Indeed, unique factorization makes the logarithms of distinct primes
linearly independent over $\mathbb Q$. Equidistribution of the flow
$t\mapsto(-t\log q_j/(2\pi))_{j=1}^d$ proves
\eqref{eq:app-bohr-norm}. Equivalently, the completion is the closure of
analytic polynomials in $L^q(\mathbb T^\infty)$. For $q=\infty$ we use
bounded analytic Bohr lifts: these are functions
$U\in L^\infty(\mathbb T^\infty)$ for which $\widehat U(\kappa)=0$
whenever the finitely supported multi-index
$\kappa\in\bigoplus_{j\ge1}\Z$ has a negative component.
The norm is $\|U\|_\infty$. These are the
Hardy spaces of Dirichlet series; see \cite{bayart2002hardy} and, for the
polynomial mean quasi-norms including $q<1$, \cite{bondarenko2015hardy}.

For Dirichlet polynomials $F(s)=\sum_{m=1}^{M} a_m m^{-s}$ and
$G(s)=\sum_{n=1}^{N} b_n n^{-s}$ (with coefficients extended by zero), define
\begin{equation}\label{eq:app-dirichlet-def}
 \mathcal D_{<}(F,G)(s)
 =\sum_{\substack{1\le m\le M,\ 1\le n\le N\\m<n}}a_mb_n(mn)^{-s}
 =\sum_{k=1}^{MN}\bigg(\sum_{\substack{d\mid k\\d<\sqrt{k}}}
                a_db_{k/d}\bigg)k^{-s}.
\end{equation}
\begin{theorem}\label{thm:app-dirichlet}
For the exponents in \eqref{eq:app-range} there is a constant $C_{p_1,p_2}$ such that 
\begin{equation}\label{eq:app-dirichlet-bound}
 \|\mathcal D_{<}(F,G)\|_{\mathcal H^p}
 \le C_{p_1,p_2}\|F\|_{\mathcal H^{p_1}}\|G\|_{\mathcal H^{p_2}}.
\end{equation}
The constant is independent of the lengths of the polynomials and the
number of distinct prime factors of the indices in their supports. The operator extends
to the indicated Hardy spaces, including one infinite input exponent.
\end{theorem}

\begin{proof}
Choose $d$ so that every prime factor of an index in $F$ or $G$ belongs
to $\{q_1,\ldots,q_d\}$. Set
\[
 v=(\log q_1,\ldots,\log q_d).
\]
Then
\[
 v\cdot\nu(m)=\log m,\qquad
 v\cdot\nu(m)<v\cdot\nu(n)\quad\Longleftrightarrow\quad m<n.
\]
Consequently the Bohr lift of \eqref{eq:app-dirichlet-def} is exactly
$\mathcal O_v(\mathcal B F,\mathcal B G)$. Apply
Proposition~\ref{prop:app-order} and \eqref{eq:app-bohr-norm}.
The independence of the constant from $d$ permits passage to the
completion when the input exponents are finite.

For an infinite input exponent, take conditional expectations of its
bounded analytic Bohr lift onto the first $d$ prime variables and then
product Fej\'er means of order $d$ in each variable. As $d\to\infty$, these give analytic polynomials with no increase
in $L^\infty$ norm and with coefficientwise convergence. Approximate the
other input in its finite Hardy norm. Since $p>1$ in this case, the
outputs have weakly convergent subsequences in $L^p(\mathbb T^\infty)$.
Their limits belong to its closed analytic subspace. Each output
coefficient is the finite divisor sum in \eqref{eq:app-dirichlet-def},
so the weak limit is uniquely determined. Weak lower semicontinuity
gives \eqref{eq:app-dirichlet-bound} and the required extension.
\end{proof}

There is an equivalent interpretation in probabilistic number theory.
Let $\chi(q_j)$ be independent random variables uniformly distributed on
the unit circle, and extend $\chi$ completely multiplicatively to the
positive integers. For Dirichlet polynomials,
\eqref{eq:app-dirichlet-bound} says
\begin{equation*}
  \bigg(\mathbb E\bigg|\sum_{\substack{1\le m\le M,\ 1\le n\le N\\m<n}}a_mb_n\chi(mn)\bigg|^p\bigg)^{\frac1 p}  \le C_{p_1,p_2}
 \bigg(\mathbb E\bigg|\sum_{m=1}^{M} a_m\chi(m)\bigg|^{p_1}\bigg)^{\frac1{p_1}}
 \bigg(\mathbb E\bigg|\sum_{n=1}^{N} b_n\chi(n)\bigg|^{p_2}\bigg)^{\frac 1{p_2}},
\end{equation*}
with essential suprema at infinite exponents. Both inputs involve the
same random multiplicative function; independence of the two sums is
not assumed. This formulation follows directly from the product Haar
measure in the Bohr lift.

\subsection{Low moments of twisted divisor polynomials}
\label{sec:app-moments}

For $N\ge2$ and $\alpha,\beta\in\R$, put
\begin{equation*}
 Q_{N,\alpha,\beta}(s)
 =\sum_{1\le m<n\le N}
       \frac{m^{-i\alpha}n^{-i\beta}}{\sqrt{mn}}(mn)^{-s}.
\end{equation*}
\begin{corollary}\label{cor:app-twisted-moments}
\postdisplaypenalty=10000
For every $p>1/2$,
\begin{equation}\label{eq:app-twisted-moment-bound}
 \lim_{R\to\infty}\frac1{2R}\int_{-R}^R
       |Q_{N,\alpha,\beta}(it)|^p\, \rd t
 \le C_p(\log N)^{p^2},
\end{equation}
uniformly in $N\ge2$, $\alpha$, and $\beta$.
For $1/2<p\le1$, the exponent $p^2$ cannot be decreased in a bound
uniform in the twists: as $N\to\infty$,
\begin{equation}\label{eq:app-twisted-sharp}
 \|Q_{N,0,0}\|_{\mathcal H^p}^p\asymp_p(\log N)^{p^2}.
\end{equation}
\end{corollary}

\begin{proof}
Let $Z_N(s)=\sum_{n\le N}n^{-1/2-s}$. Applying \cite[Theorem~1]{bondarenko2015hardy} with $a(n)=1$, we obtain
\begin{equation}\label{eq:app-bhs}
 \|Z_N\|_{\mathcal H^q}\asymp_q(\log N)^{q/4},\qquad 1<q<\infty.
\end{equation}
The lower bound holds for all $q>0$. Vertical translation preserves the mean norm, and
\[
 Q_{N,\alpha,\beta}
 =\mathcal D_{<}(Z_N(\,\cdot+i\alpha),Z_N(\,\cdot+i\beta)).
\]
Apply Theorem~\ref{thm:app-dirichlet} with $p_1=p_2=2p>1$ and use
\eqref{eq:app-bhs}. This gives
$\|Q_{N,\alpha,\beta}\|_{\mathcal H^p}\le C_p(\log N)^p$,
which is \eqref{eq:app-twisted-moment-bound} after raising to the
$p$th power.

For sharpness in the stated range, write
\[
 2Q_{N,0,0}=Z_N^2-E_N,\qquad
 E_N(s)=\sum_{n\le N}n^{-1-2s}.
\]
The Bohr torus has probability measure, so for $p\le2$,
\[
 \|E_N\|_{\mathcal H^p}
 \le\|E_N\|_{\mathcal H^2}
 =\bigg(\sum_{n\le N}n^{-2}\bigg)^{1/2}
 \le\bigg(\sum_{n\ge1}n^{-2}\bigg)^{1/2}.
\]
For $p\le1$, the $p$-triangle inequality and the lower bound in
\eqref{eq:app-bhs} therefore imply
\[
 2^p\|Q_{N,0,0}\|_{\mathcal H^p}^p
 \ge\|Z_N\|_{\mathcal H^{2p}}^{2p}-\|E_N\|_{\mathcal H^p}^p
 \ge c_p(\log N)^{p^2}-C_p.
\]
Together with the upper estimate, this proves
\eqref{eq:app-twisted-sharp}.
\end{proof}

The sharpness example uses only the scalar mean-value estimate. Theorem~\ref{thm:app-dirichlet} applies to arbitrary input coefficients $a_m,b_n$. In particular, the bound in \eqref{eq:app-twisted-moment-bound} is uniform in both twists, even when they are unequal. The mean in \eqref{eq:app-twisted-moment-bound} is taken with $N$ fixed and gives no finite-height estimate for the zeta function.

\section{Concluding remarks and endpoint behavior}\label{sec:concluding}

\subsection{Other singular bilinear multipliers}
Let $T_m$ denote the bilinear operator with multiplier $m(\xi_1-\xi_2)$, where $m$ is a bounded smooth function on $\R\setminus\{0\}$ satisfying 
\[\sup_{u\ne0}|u|^j|m^{(j)}(u)|<\infty\qquad(j=0,1,2,\ldots).\] 
In \eqref{finite}, replace $\widehat\psi$ at scale $2^j$ by $\widehat\psi_j(u)=m(2^{-j}u)\varphi(u)$. Then
\[
 \widehat\psi_j(2^ju)=m(u)\varphi(2^ju).
\]
Since the functions $\widehat\psi_j$ are supported in a fixed annulus and their derivatives are bounded uniformly in $j$, the Schwartz seminorms of $\psi_j$ are uniformly bounded. The physical-space trilinear form still integrates over $y+z=2x$, as in \eqref{kernel99}. In applying the averaging identity \eqref{nestedidentity}, we retain the full kernel at each scale. The scale-dependent Fourier coefficients are introduced only when estimating the remaining contributions through the wave packet decomposition.

For a fixed Fourier index $\mathbf a$, let $b_{\mathbf a,j}$ denote the coefficient at scale $2^j$ in the expansion of Section~\ref{sec:packets_forms} and put
\[
 B_{\mathbf a}=\sup_{j\in\Z}|b_{\mathbf a,j}|.
\]
We omit the indices for which $B_{\mathbf a}=0$. Since $|b_{\mathbf a,j}/B_{\mathbf a}|\le1$, these factors may be retained in the packet sums, which are estimated by sums of absolute values of products of coefficients. By the uniform derivative bounds, $B_{\mathbf a}$ decreases faster than any power of $|\mathbf a|$. Thus \eqref{v42:packetseries} holds with $B_{\mathbf a}$ in place of $|b_{\mathbf a}|$. The estimates of Sections~\ref{sec:local}--\ref{sec:iteration} and the summation over densities in Section~\ref{sec:end_major} now give the same local and major-subset estimates for the finite truncations, with constants depending on finitely many of the above seminorms of $m$.

The classical theorem for multipliers singular along the nondegenerate diagonal \cite{muscalu2002multi} applies both to $T_m$ and to its finite truncations, whose symbol seminorms are uniformly bounded. In particular, the uniform $L^2\times L^2\to L^1$ bound and the approximation argument in Section~\ref{sec:end_major} give the major-subset estimate for $T_m$.

To obtain the restricted estimates, put $D_tf(x)=f(tx)$ for $t>0$. A change of variables in the Fourier representation gives
\[
 D_t T_m(f,g)=T_{m(\cdot/t)}(D_tf,D_tg).
\]
This identity holds first for Schwartz functions and then for $L^2$ inputs by approximation. Moreover,
\[
 \sup_{u\ne0}|u|^j\left|\left(\frac{\rd}{\rd u}\right)^j m(u/t)\right|
 =\sup_{u\ne0}|u|^j|m^{(j)}(u)|,\qquad j=0,1,2,\ldots.
\]
Thus the preceding estimates hold for $m(\cdot/t)$ with constants independent of $t$. Given a subset $E$ of the level set with $0<|E|<\infty$ as in Section~\ref{sec:end_restricted}, take $t=|E|$. We may then replace $A,B,E$ by $t^{-1}A,t^{-1}B,t^{-1}E$ and apply the estimates for $T_{m(\cdot/t)}$ with $|t^{-1}E|=1$. Undoing the dilation gives \eqref{pair} for $T_m$. Interpolation as in Section~\ref{sec:end_main}, together with the classical bounds when one input exponent is infinite, yields \eqref{normbound} for $T_m$ throughout the range of Theorem~\ref{main}, with the constant also depending on $m$.

\subsection{Other choices of the slopes}
For real numbers $\alpha,\beta$, consider
\begin{equation}\label{eq:general-slopes}
 H_{\alpha,\beta}(f,g)(x)=\frac1\pi\operatorname{p.v.}
 \int_{\R} f(x-\alpha t)g(x-\beta t)\,\frac{\rd t}{t}.
\end{equation}
The symmetric operator is $H_{1,-1}$. By the standard change of variables, if $\beta\ne0$, then $H_{\alpha,\beta}=\sgn(\beta)H_{\alpha/\beta,1}$. When exactly one of the slopes is zero, the standard product reduction gives $H_{\alpha,0}(f,g)=\sgn(\alpha)(H_{\mathrm{linear}}f)g$ and $H_{0,\beta}(f,g)=\sgn(\beta)fH_{\mathrm{linear}}g$, where $H_{\mathrm{linear}}$ is the linear Hilbert transform. The bounds follow by H\"older's inequality and the linear Hilbert transform theorem when the exponent of the function in the linear Hilbert transform belongs to $(1,\infty)$.  The estimate with an infinite exponent for that input fails: for $f=\chi_{(0,1)}$ and $g=\chi_{(0,\delta)}$, the ratio $\|(H_{\mathrm{linear}}f)g\|_r/\|g\|_r$ grows at least as $\log(1/\delta)$ for $1<r<\infty$ as $\delta\to0^+$. Interchange the inputs for the other edge. When both slopes are zero, the operator vanishes identically under symmetric truncation.
When $\alpha=\beta\ne0$, $H_{\alpha,\alpha}(f,g)=\sgn(\alpha)H_{\mathrm{linear}}(fg)$; the standard strong bounds follow for $1<p<\infty$.  

For the nondegenerate family ($\alpha\beta(\alpha-\beta)\ne0$), the selection and averaging mechanism suggests an extension of the present method to the same range, with constants allowed to depend on the slopes. In particular, the midpoint identity in Section~\ref{sec:iteration} has an exact analogue. Write
$y=x-\alpha t$, $z=x-\beta t$ and $r=\beta/\alpha$.
Then $z=ry+(1-r)x$. For a measurable pair $X,Y$ used in the selection, put $\Psi=\chi_Y/|Y|$ and $\Xi_X=\chi_X*\Psi$. The change of variables $u=z+rw$ gives
\begin{equation*}
 \Gamma_X(y)=\int_{\R}\Psi(w)\Xi_X(y+w)\, \rd w=\frac1{|r|}\int_{\R}
 \Psi\left(\frac{u-z}{r}\right)
 \Xi_X\left(\frac{u-(1-r)x}{r}\right)\, \rd u.
\end{equation*}
Thus the same change of variables allows us to recover the weight $\Gamma_X$ on the first input for these slopes. To conclude the full-range theorem for arbitrary nondegenerate slopes, however, one must also check the slope-dependent spatial localization, packet geometry and frequency projection estimates, and the estimates for the rescaled masks. These verifications are not supplied here and no uniform assertion as the slopes approach degeneracy is made.

\subsection{The boundary of the range of exponents}
Two companion papers \cite{alvesgrafakosdoublelog,alvesgrafakosmixed} give negative results on the boundary of the rhombus of reciprocal exponents. We record their conclusions here. In this subsection let $\alpha,\beta$ be fixed nondegenerate slopes and, for sets of positive finite measure, write
\[
 E_\lambda(A,B)=\{x\in\R:|H_{\alpha,\beta}(\chi_A,\chi_B)(x)|>\lambda\}.
\]

\noindent (A) The vertex $(1,1,2)$. 
In \cite[Theorem~1.1]{alvesgrafakosdoublelog} we show that there exist constants $c,\lambda_0>0$, depending only on the slopes, such that for every $0<\lambda<\lambda_0$ there are measurable sets $A,B\subseteq[0,1)$ of positive measure satisfying
\begin{equation}\label{eq:concluding-doublelog}
 \frac{\lambda |E_\lambda(A,B)|^2}{|A||B|}
 \ge c\log\log(1/\lambda).
\end{equation}
The sets can be chosen as finite unions of half-open intervals of the same, arbitrarily small length. In particular, restricted weak type $(1,1,1/2)$ fails. For general nonnegative bounded compactly supported step functions, the same paper obtains a lower bound of order $\log(1/\lambda)$ for the analogous ratio with $\|f\|_1\|g\|_1$ in the denominator. Without a height normalization on the inputs, that ratio is in fact unbounded at every fixed positive level $\lambda$. Indeed, multiplying both inputs at level $t$ by $\sqrt{\lambda/t}$ leaves the ratio unchanged at level $\lambda$, and we may let $t$ tend to zero.

\noindent (B)  The upper edges. 
In \cite{alvesgrafakosmixed} we prove that for all sufficiently small $\lambda>0$ there are sets $A,B\subseteq[0,1)$, each a finite union of dyadic intervals, with $|A|>0$ and $|B|$ equal to a positive constant depending only on the slopes, such that
\begin{equation*}
 \frac{\lambda |E_\lambda(A,B)|^{1+1/q}}{|A||B|^{1/q}}
 \ge c\log\log(1/\lambda),\qquad 1\le q\le\infty.
\end{equation*}
The same sets work for all $q$, with $1/\infty=0$. There is also an interchanged version with denominator $|A|^{1/q}|B|$, with $|A|$ fixed instead of $|B|$. Consequently, restricted weak type $(1,q,q/(q+1))$ and $(q,1,q/(q+1))$ fail for every $1\le q\le\infty$, where the output exponent is interpreted as $1$ at $q=\infty$.
The same paper constructs nonnegative $f\in L^1(\R)$ and $g\in L^1(\R)\cap L^\infty(\R)$ for which
$$
 \limsup_{\rho\to0^+}|H_{\alpha,\beta,\rho}(f,g)(x)|=\infty
 \quad\text{for almost every }x\in\R,
$$
where $H_{\alpha,\beta,\rho}$ denotes the integral in \eqref{eq:general-slopes} over $|t|>\rho$.

\noindent  (C)  The point $(0,0,0)$. 
The paper \cite{alvesgrafakosmixed} also discusses the failure of the estimate
\[
 \|H_{\alpha,\beta}(f,g)\|_{\mathrm{BMO}}
 \le C_{\alpha,\beta}\|f\|_\infty\|g\|_\infty,
\]
even on smooth compactly supported inputs. Thus the usual linear Hilbert transform substitute for the $L^\infty$ target is not available at the bottom vertex $(0,0,0)$. The two open lower edges, on the other hand, correspond to the classical strong bounds $L^\infty\times L^q\to L^q$ and $L^q\times L^\infty\to L^q$ for $1<q<\infty$, by Lacey and Thiele \cite{lacey1997p,lacey1999calderon}.

\begin{figure}[htbp]
\centering
\begin{tikzpicture}[scale=0.8, every node/.style={font=\small}]
 \coordinate (T) at (0,3); \coordinate (L) at (-3,0);
 \coordinate (R) at (3,0); \coordinate (B) at (0,-3);
 \draw[black,very thick,dashed] (L)--(T)--(R);
 \draw[blue!75!black,very thick] (L)--(B)--(R);
 \foreach \P in {T,L,R,B} {\fill[black] (\P) circle (2.5pt);}
 \node[above=4pt] at (T) {$(1,1,2)$};
 \node[left=3pt] at (L) {$(1,0,1)$};
 \node[right=3pt] at (R) {$(0,1,1)$};
 \node[below=4pt] at (B) {$(0,0,0)$};
 \node[rotate=45,above=3pt,black] at (-1.5,1.5) {RWT fails};
 \node[rotate=-45,above=3pt,black] at (1.5,1.5) {RWT fails};
 \node[rotate=-45,below=3pt,blue!75!black] at (-1.5,-1.5) {ST holds};
 \node[rotate=45,below=3pt,blue!75!black] at (1.5,-1.5) {ST holds};
 \node[right=6pt,align=left,black] at (B) {$L^\infty\times L^\infty\to\mathrm{BMO}$ fails};
\end{tikzpicture}
\caption{Boundary behavior of the nondegenerate bilinear Hilbert transforms in reciprocal coordinates $(1/p_1,1/p_2,1/p)$. Restricted weak type (RWT) fails on the two closed upper edges \cite{alvesgrafakosdoublelog,alvesgrafakosmixed}. The strong-type (ST) estimates of Lacey and Thiele hold on the two open lower edges. At the bottom vertex even the BMO estimate fails \cite{alvesgrafakosmixed}. Theorem~\ref{main} establishes the bounds in the entire interior for the symmetric transform.}
\label{fig:boundary-final}
\end{figure}
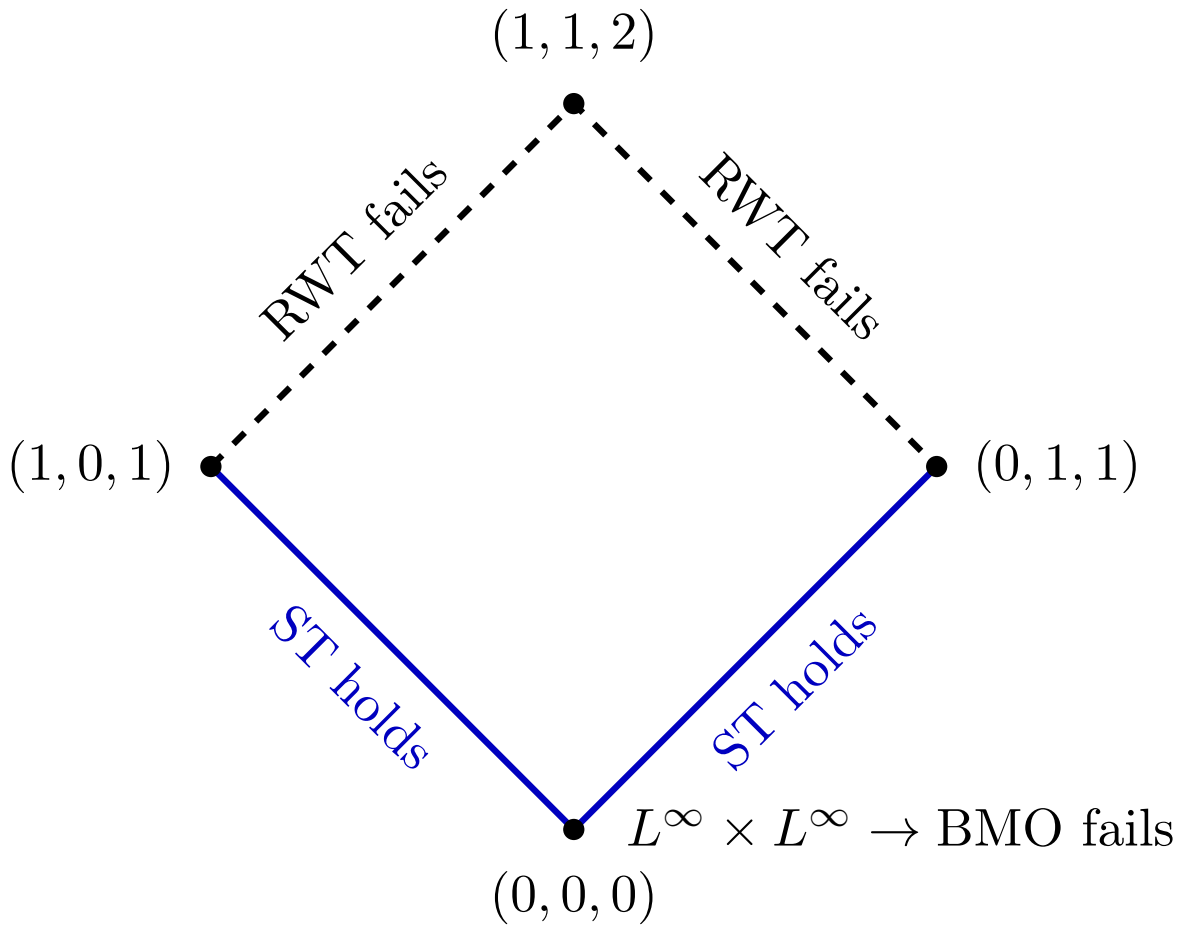

Figure~\ref{fig:boundary-final} summarizes these conclusions. Together with Theorem~\ref{main}, the companion results describe the strong-type range for the symmetric transform in the square $1\le p_1,p_2\le\infty$, subject to the H\"older relation, and the stated failures at its boundary. The boundary results themselves hold for all fixed nondegenerate slopes.

\FloatBarrier

\subsection{A quantitative question at the lower endpoint}
For the symmetric transform define, for $\lambda>0$,
\[
 \mathcal D(\lambda)=\sup_{0<|A|,|B|<\infty}
 \frac{\sqrt{\lambda}\,|\{x:|H(\chi_A,\chi_B)(x)|>\lambda\}|}{\sqrt{|A||B|}}.
\]
By \eqref{eq:concluding-doublelog}, $\mathcal D(\lambda)\ge c\sqrt{\log\log(1/\lambda)}$ for some $c>0$ and all sufficiently small $\lambda$. On the other hand, the standard application of Chebyshev's inequality to Theorem~\ref{main} with $p_1=p_2=1+2\delta$ and $p=1/2+\delta$ gives
\[
 \mathcal D(\lambda)\le C_\delta\lambda^{-\delta}\qquad(\delta>0).
\]
It is natural to ask whether there exist absolute constants $C,M>0$ such that
\[
 \mathcal D(\lambda)\le C[\log(2+1/\lambda)]^M
 \qquad(\lambda>0).
\]
Such a bound would quantify the approach to the excluded endpoint and would be compatible with the double-logarithmic obstruction. It does not follow from the qualitative bounds in Theorem~\ref{main} without additional quantitative control of the constants. In particular, the dependence of the cutoff exponents and moment orders on the small power loss in the present proof would have to be examined more closely.

\medskip
\noindent{\bf Concluding remark.} We do not believe the proof presented here is the most efficient one possible, and we are currently exploring both simplifications and alternative approaches.
\medskip

\section*{Acknowledgments}
The authors take responsibility  for the development of the proof and its correctness and acknowledge the use of AI  assistance in the preparation of this manuscript. The research of Alves was supported by King Abdullah University of Science and Technology (KAUST) under Award No.\ ORFS-CRG12-2024-6430. The research of Grafakos was supported by the Simons Foundation under Grant No.\ SFI-MPS-TSM-00012681.

\end{document}